\documentclass[12pt]{amsart}
\usepackage{txfonts}      
\usepackage{amssymb}
\usepackage{eucal}
\usepackage{amsmath}
\usepackage{amscd}
\usepackage{xcolor}
\usepackage{multicol}
\usepackage[all]{xy}           
\usepackage{graphicx}
\usepackage{color}
\usepackage{colordvi}
\usepackage{xspace}
\usepackage{tikz}
\usepackage{makecell}
\usepackage{appendix}
\usepackage{enumerate,enumitem}
\usepackage{amsthm}
\usepackage[thicklines]{cancel}
\usepackage[compress]{cite}
\usepackage{ifpdf}
\ifpdf
\usepackage[colorlinks,final,backref=page,hyperindex]{hyperref}
\else
\usepackage[colorlinks,final,backref=page,hyperindex,hypertex]{hyperref}
\fi

\usepackage[active]{srcltx} 
\newtheorem{thm}{Theorem}[section]
\newtheorem{lem}[thm]{Lemma}
\newtheorem{cor}[thm]{Corollary}
\newtheorem{pro}[thm]{Proposition}
\theoremstyle{definition}
\newtheorem{defi}[thm]{Definition}
\newtheorem{ex}[thm]{Example}
\newtheorem{rmk}[thm]{Remark}

\title[Pre-perm bialgebras and their affinization] 
{ Pre-perm bialgebras and their affinization to infinite-dimensional Leibniz-dendriform bialgebras }

\author{Qinxiu Sun}
\address{Qinxiu Sun, Department of Mathematics, Zhejiang University of Science and Technology, Hangzhou, 310023} \email{qxsun@126.com}

\author{Yichi Wang}
\address{Yichi Wang, Department of Mathematics, Zhejiang University of Science and Technology, Hangzhou, 310023} \email{2701259890@qq.com}

\begin{document}
\begin{abstract} 

We characterize pre-perm bialgebras in terms of matched pairs of
perm algebras and Manin triples of pre-perm algebras.
We show that solutions of the pre-perm Yang--Baxter equation
(PP-YBE) with invariant symmetric parts give rise to
quasi-triangular pre-perm bialgebras.
Using Rota--Baxter operators of weight $-1$, we associate to each
Manin triple of pre-perm algebras a canonical solution of the
PP-YBE whose symmetric part is invariant and non-degenerate.
We then construct completed Leibniz-dendriform bialgebras by
tensoring pre-perm bialgebras with quadratic $\mathbb Z$-graded
Lie algebras. For the loop algebra of $\mathfrak{sl}_2(\mathbb C)$,
the resulting infinite-dimensional affinization also characterizes
pre-perm bialgebras.
Moreover, solutions of the PP-YBE with invariant symmetric parts
induce completed solutions of the
Leibniz-dendriform Yang--Baxter equation (LD-YBE) with the same
property. Finally, we prove that the quasi-triangular Leibniz-dendriform
bialgebra associated with the induced solution coincides with
the affinization of the quasi-triangular pre-perm bialgebra
associated with the original solution.

\end{abstract}

\maketitle

\vspace{-1.2cm}

\tableofcontents

\vspace{-1.2cm}

\allowdisplaybreaks

\section{Introduction}

This paper aims to develop a bialgebra theory of pre-perm algebras and use 
affinization to construct infinite-dimensional Leibniz-dendriform bialgebras.

\subsection{Bialgebras and quasi-triangular bialgebras}
Bialgebra theory originated from Drinfeld's pioneering work on quantum groups \cite{Dr},
 which has become an important framework for studying the interplay between algebraic and
  coalgebraic structures. The classical Yang--Baxter equation (CYBE) plays a fundamental role in this theory, 
  particularly in the construction of coboundary Lie bialgebras. Beyond the Lie setting, these 
  constructions have been successfully extended to various algebraic frameworks,
  including associative algebras \cite{A, B2}, left-symmetric algebras \cite{B1}, Leibniz algebras \cite{TS}, 
    and Novikov algebras \cite{HBG}. 
  
  Solutions of the CYBE give rise to coboundary and quasi-triangular Lie bialgebras,
  which constitute important classes of Lie bialgebras. Among these, factorizable Lie bialgebras \cite{LS}
   are of particular interest because of their connections with factorization problems and
    their applications to integrable systems \cite{Re1, Re2}. 
    The study of these structures has also inspired analogous developments beyond Lie bialgebras,
     including antisymmetric infinitesimal bialgebras \cite{SW}, pre-Lie bialgebras \cite{WBLS}, and Leibniz bialgebras \cite{BLST}.
     Li and Wang~\cite{LW} studied pre-perm bialgebras and relative
Rota--Baxter operators in the setting of right pre-perm algebras.
In this paper, we work with left pre-perm algebras and investigate
the corresponding quasi-triangular bialgebra structures.

Leibniz algebras and their associated pre-structures have attracted considerable attention because
 of their connections with Lie theory. 
 A Leibniz-dendriform algebra \cite{TS}, also known as a pre-Leibniz algebra \cite{Da},
  decomposes a Leibniz algebra product into two compatible binary operations. 
  The corresponding bialgebra theory has been developed in \cite{SG}, extending the study 
  of bialgebraic structures beyond the Lie setting.
  
\subsection { Affinization of algebras and bialgebras} 
Affinization provides a powerful method for constructing infinite-dimensional algebras 
from finite-dimensional ones, typically by taking tensor products with a graded algebra of Laurent
polynomials $\mathbb K[t,t^{-1}]$ \cite{BN}. This approach originated in the theory of Lie algebras, 
where the affinization of a finite-dimensional Lie algebra yields an infinite-dimensional 
loop algebra, which can be extended centrally to obtain an affine Kac-Moody algebra \cite{Ka}. 
 Building upon these results, Hong, Bai 
and Guo studied the affinization of Novikov bialgebras, 
showing that the tensor product of a Novikov bialgebra and a quadratic 
$\mathbb{Z}$-graded right Novikov algebra carries a completed Lie bialgebra structure~\cite{HBG}. 
Subsequently, perm bialgebras and pre-Lie bialgebras were shown to admit affinization 
procedures that yield infinite-dimensional Lie bialgebras \cite{LZB}.
The affinization of pre-Novikov bialgebras has also been used to construct infinite-dimensional pre-Lie bialgebras \cite{LH}.
Hou and Lin~\cite{HL} constructed Lie bialgebras from
Zinbiel bialgebras and Leibniz bialgebras.
 Recently, the tensor product of a perm algebra and a Lie algebra 
was shown to admit a Leibniz algebra structure. These constructions and their affinization were further generalized to the bialgebra setting in \cite{HLi}.
   Because Leibniz algebras give rise to Leibniz-dendriform algebras, 
   and the sum of the two binary operations of a Leibniz-dendriform algebra forms a Leibniz algebra, 
   one expects a construction of Leibniz-dendriform (bi)algebras from pre-perm (bi)algebras and Lie algebras. 
   In fact, we show that the tensor product of a pre-perm algebra 
   and a Lie algebra carries a Leibniz-dendriform algebra structure.  
   Moreover, we use this construction to obtain Leibniz-dendriform bialgebras.
For a suitable loop algebra, we
also recover the pre-perm bialgebra on the first factor
from the Leibniz-dendriform bialgebra on the tensor product.

\subsection{ Outline of this paper}    

In Section 2, we study representations of pre-perm algebras and
the relation between quadratic pre-perm algebras and Frobenius
perm algebras. We use polarization to obtain left pre-Poisson
algebras as semiclassical limits of certain formal pre-perm
deformations.

In Section 3, we characterize pre-perm bialgebras via matched pairs,
double constructions of Frobenius perm algebras and Manin triples
(Theorem~\ref{Mp2}). In the coboundary case, we derive the pre-perm
Yang--Baxter equation (PP-YBE). We use $\mathcal O$-operators to
characterize its skew-symmetric solutions.
We then study solutions with invariant symmetric parts and quasi-triangular pre-perm bialgebras. In the quadratic
case, we characterize a class of these solutions using Rota--Baxter
operators of weight $-1$ on the underlying perm algebra
(Proposition~\ref{Ym}). We conclude with
polarization and depolarization of pre-perm bialgebras.

In Section 4, we combine the tensor product constructions for
algebras and coalgebras (Propositions~\ref{LDB1} and~\ref{LDB2})
to obtain the affinization of pre-perm bialgebras
(Theorem~\ref{LDB3}). We show how affinization lifts PP-YBE
solutions with invariant symmetric parts to completed solutions
of the Leibniz-dendriform Yang--Baxter equation (LD-YBE) with
the same property (Theorem~\ref{LDB4}). Both theorems admit
converses for the loop algebra in Example~\ref{Lq2}.
Finally, we prove that the quasi-triangular Leibniz-dendriform bialgebra arising from a solution of 
  the LD-YBE coincides with the one induced by the corresponding solution of the PP-YBE (Theorem~\ref{Fy}).


\subsection{ Convention and Notation} Throughout the paper, $\mathbb K$ is a field. 
 All vector spaces and algebras are over $\mathbb K$. Unless otherwise stated, algebras are finite-dimensional,
 although many results still hold in the infinite-dimensional case.
 
 \begin{enumerate}
	\item  Let $A$ be a vector space with a binary operation $\ast:A\otimes A\longrightarrow A$. Define linear maps
$L_{\ast}, R_{\ast}:A\rightarrow \hbox{End}(A)$ by
 $L_{\ast}(a)b=a\ast b, \  \ R_{\ast}(a)b=b\ast a$ for all$~a, b\in A$. If $(A,\ast)$ is not a Lie algebra, denote 
 $(L_{\ast}(a)-R_{\ast}(a))b=\mathrm{ad}(a)b=[a,b]$.
 \item Suppose that $V$ is a vector space. Let $\tau:V\otimes V\longrightarrow V\otimes V ,~\tau(w\otimes w')=w'\otimes w$ be the flip operator
 and the identity map $I:V\longrightarrow V, \ \ I(w)=w $ for all$~w, w'\in V$.
  \item For a vector space $V$, we denote by
$\hbox{End}(V)$ the associative algebra of all linear maps from $V$ to itself under composition.
 \item Let $V_1, V_2$ be two vector spaces and $\varphi:V_1\longrightarrow V_2 $ be a linear map. Denote the dual (linear)
map by $\varphi^{*}:V_{2}^{*}\longrightarrow V_{1}^{*}$ 
\begin{equation*}\langle u,\varphi^{*}(w^{*})\rangle=\langle \varphi(u),w^{*}\rangle, \ \ ~\forall~u\in V_1,w^{*}\in V_{2}^{*}.\end{equation*}
 \item Let $V$ be a vector space. For any linear map $f:A\longrightarrow \hbox{End}(V)$,
define a linear map $f^{*}:A\longrightarrow \hbox{End}(V^{*})$ by $\langle
f^{*}(x)u^{*},v\rangle=\langle u^{*},f(x)v\rangle$ for all $x\in A,
u^{*}\in V^{*}, v\in V$.
\item Let
 $r=\sum\limits_{i}a_i\otimes b_i \in A\otimes A$. Put
$ r_{12}=\sum_{i}a_i\otimes b_i\otimes 1,~r_{13}=\sum_{i}a_i\otimes 1\otimes b_i,~r_{32}=\sum_{i} 1\otimes b_i\otimes a_i$,
where $1$ is the unit if $(A,\ast)$ is unital or a symbol playing a similar role to the unit for the
non-unital cases. The operation is given in an obvious way. For example,
\begin{small}
\begin{align*}
r_{12}\ast r_{13}:=\sum_{i,j}a_i\ast a_j\otimes b_i\otimes b_j,\;r_{13}\ast r_{32}:=\sum_{i,j}a_i\otimes b_j\otimes b_i\ast a_j.
\end{align*}\end{small}
\item For any $\mathbb{Z}$-graded vector space $B=\oplus_{i\in\mathbb{Z}}B_{i}$, we assume that each component $B_{i}$
is finite-dimensional.
\end{enumerate}
 \section{Representations of pre-perm algebras and quadratic pre-perm algebras}
 Throughout this paper, all perm algebras and pre-perm
algebras are understood to be left perm algebras and
left pre-perm algebras, respectively.
 
 We begin this section by presenting representations of pre-perm algebras. 
 We then introduce the notions of quadratic pre-perm algebras and Frobenius 
 perm algebras, and characterize the relationship between them. Polarization and semiclassical limits of formal
deformations are also studied.
 
 \subsection{Representations of pre-perm algebras}
 
 A \textbf{perm algebra} $(P, \cdot)$ is a vector space $P$ with a binary operation $\cdot: P \otimes P \to P$ such that
    \begin{equation*}
        p \cdot(q \cdot r)= (p \cdot q) \cdot r = (q \cdot p) \cdot r , \;\; \forall~ p, q, r \in P.
    \end{equation*}

\begin{defi} \cite{LZB}
 A {\bf pre-perm algebra} is a vector space $A$ together with two binary operations
$\rhd,\lhd: A\otimes A \rightarrow A$ satisfying
\begin{align} \label{Pp1}
&(x\cdot y)\rhd z=x\rhd(y\rhd z)=y\rhd(x\rhd z),\\
\label{Pp2}&x\lhd(y\cdot z)=(x\lhd y)\lhd z=(y\rhd x)\lhd z=y\rhd (x\lhd z),
\end{align}
for all $x,y,z\in A$, where $x\cdot y=x\rhd y+x\lhd y$.
  $(A,\cdot)$ is a perm algebra, which is called the \textbf {sub-adjacent perm algebra} of $(A,\rhd,\lhd)$
  and $(A,\rhd,\lhd)$ is called the \textbf{compatible pre-perm algebra} on $(A,\cdot)$.
\end{defi}

Let $(A,\rhd,\lhd)$ be a pre-perm algebra. Define $x\cdot y=x\rhd y+x\lhd y, 
x\circledast y=x\rhd y-y\lhd x$ and $[x,y]=x\cdot y-y\cdot x$
for all $x,y,z\in A$. By Eqs.~\eqref{Pp1}-\eqref{Pp2}, we have
\begin{align} &\label{Pp3}[y,x\circledast z] =x\circledast (y\rhd z)-(x\circledast z)\circledast y,\\&
\label{Pp4}y\rhd(x\circledast z) =x\circledast (y\rhd z),
\\&
\label{Pp5}(y\cdot x)\circledast z =x\circledast (y\rhd z).
\end{align}

\begin{ex} \label{Ep1} Assume that $\mathbb K$ is a field of characteristic zero.
Let $A=\mathbb{K}\varepsilon_1\oplus \mathbb{K}\varepsilon_2\oplus \mathbb{K}\varepsilon_3 $. 
Define two binary operations $\rhd$ and $\lhd$ on $A$ by~(only the nonzero products are listed)
\[\varepsilon_1\rhd \varepsilon_1=\varepsilon_3,\qquad \varepsilon_1\lhd \varepsilon_2=\varepsilon_3 .\]
By direct computations, $(A,\rhd,\lhd)$ is a pre-perm algebra.
\end{ex}

\begin{defi}
Let $(A,\rhd,\lhd)$ be a pre-perm algebra, $V$ a vector space and
$l_{\rhd},r_{\rhd},l_{\lhd},r_{\lhd}:A\rightarrow \text{End}(V)$ be linear maps.
 $(V,l_{\rhd},r_{\rhd},l_{\lhd},r_{\lhd})$ is called a \textbf{representation (bimodule)} of $(A,\rhd,\lhd)$
  if the following conditions hold:
\begin{flalign}
& \label{R1}l_{\lhd}(x)l_{\cdot}( y)=l_{\lhd}(x\lhd y)=l_{\lhd}(y\rhd x)=l_{\rhd}(y)l_{\lhd}(x),\\
&\label{R2}r_{\lhd}(y\cdot z)=r_{\lhd}(z)r_{\lhd}(y)=r_{\lhd}(z)l_{\rhd}(y)=l_{\rhd}(y)r_{\lhd}(z),\\
&\label{R3} l_{\lhd}(x)r_{\cdot}( z)=r_{\lhd}(z)l_{\lhd}(x)=r_{\lhd}(z)r_{\rhd}(x)=r_{\rhd}(x\lhd z),
\\&\label{R4}l_{\rhd}(x\cdot y)=l_{\rhd}(x)l_{\rhd}(y)=l_{\rhd}(y)l_{\rhd}(x)=l_{\rhd}(y\cdot x), \\
&\label{R5}r_{\rhd}(z)l_{\cdot}(x)=l_{\rhd}(x)r_{\rhd}(z)=r_{\rhd}(x\rhd z)=r_{\rhd}(z)r_{\cdot}(x)
\end{flalign}
for all $x,y,z\in A$, where $l_{\cdot}=l_{\rhd}+l_{\lhd},  \ r_{\cdot}=r_{\rhd}+r_{\lhd}$ and
$x\cdot y=x\rhd y+x\lhd y$.
\end{defi}

The following conclusion can be readily derived.

\begin{pro}
Let $(A,\rhd,\lhd)$ be a pre-perm algebra. Assume that $ V$ is a vector space and 
$l_{\rhd},r_{\rhd},l_{\lhd},r_{\lhd}:A\longrightarrow \hbox{End}(V)$
are linear maps. Then $(V,l_{\rhd},r_{\rhd},l_{\lhd},r_{\lhd})$ is a representation of $(A,\rhd,\lhd)$ if and only
if there is a pre-perm algebra structure on the direct sum $A\oplus V$ of vector spaces given by
\begin{align*}&
        (x+a) \unrhd (y+b) = x \rhd y + l_{\rhd}(x) b + r_{\rhd}(y)a,\\&
         (x+a) \unlhd (y+b) = x \lhd y + l_{\lhd}(x) b + r_{\lhd}(y)a\ \ \ ~\forall~x,y\in A,~a,b\in V. 
    \end{align*}
We denote this pre-perm algebra simply by $A\ltimes V$, which is called the semi-direct product of 
$(A,\rhd,\lhd)$ by $(V,l_{\rhd},r_{\rhd},l_{\lhd},r_{\lhd})$.
\end{pro}

\begin{pro} \label{Dr} Let $(A,\rhd,\lhd)$ be a pre-perm algebra and $(A,\cdot)$ be its sub-adjacent
perm algebra. Assume that $(V,l_{\rhd},r_{\rhd},l_{\lhd},r_{\lhd})$ is a
representation of $(A,\rhd,\lhd)$. Then
\begin{enumerate}
	\item $(V^*,l_{\cdot}^*,r_{\rhd}^*-l_{\lhd}^*,-l_{\lhd}^*,l_{\cdot}^*-r_{\cdot}^*)$
is a representation of $(A,\rhd,\lhd)$. We call it the {\bf dual representation}.
\item Both $(V,l_{\rhd},r_{\lhd})$ and $(V,l_{\cdot},r_{\cdot})$ are representations of $(A,\cdot)$.
	\item Both $(V^{*},l_{\cdot}^*,l_{\cdot}^*-r_{\cdot}^*)
$ and $(V^{*},l_{\rhd}^*,l_{\rhd}^*-r_{\lhd}^*)$ are representations of $(A,\cdot)$,
\end{enumerate}
where $l_{\cdot}=l_{\rhd}+l_{\lhd},  \ r_{\cdot}=r_{\rhd}+r_{\lhd}$.
\end{pro}

\begin{proof} It is straightforward to obtain the statements.
\end{proof}

\begin{ex} Let $(A,\rhd,\lhd)$ be a pre-perm algebra and $(A,\cdot)$ be its sub-adjacent
perm algebra. Then
\begin{enumerate}
\item $ (A,L_{\rhd},R_{\rhd},L_{\lhd},R_{\lhd})$ is a representation of $(A,\rhd,\lhd)$,
which is called the {\bf regular representation} of $(A,\rhd,\lhd)$.
Moreover, $(A^*,L_{\cdot}^*,R_{\rhd}^*-L_{\lhd}^*,-L_{\lhd}^*,L_{\cdot}^*-R_{\cdot}^*)$
is the dual representation.
\item Both $ (A,L_{\rhd},R_{\lhd})$ and $(A^{*},L_{\rhd}^*,L_{\rhd}^*-R_{\lhd}^*)$ are representations of $(A,\cdot)$.
\end{enumerate}
\end{ex}

Two representations $(V,l_{\rhd},r_{\rhd},l_{\lhd},r_{\lhd})$ and $(V^{'},l_{\rhd}^{'},r_{\rhd}^{'},l_{\lhd}^{'},r_{\lhd}^{'})$ 
of a pre-perm
algebra $(A,\rhd,\lhd)$ are called equivalent if there exists an isomorphism $\varphi:V\longrightarrow V^{'}$
satisfying
 \begin{align*}
 & \varphi (l_{\rhd}(x)v)=l_{\rhd}^{'}(x)\varphi(v), \ \ \ \varphi (r_{\rhd}(x)v)=r_{\rhd}^{'}(x)\varphi(v),
 \\& \varphi (l_{\lhd}(x)v)=l_{\lhd}^{'}(x)\varphi(v), \ \ \ \varphi (r_{\lhd}(x)v)=r_{\lhd}^{'}(x)\varphi(v), \ \ \forall ~x\in A,v\in V.
 \end{align*}
\subsection{Quadratic pre-perm algebras}
If $(A,L_{\rhd},R_{\rhd},L_{\lhd},R_{\lhd})$ and  $(A^{*},L_{\cdot}^*,R_{\rhd}^*-L_{\lhd}^*,-L_{\lhd}^*,L_{\cdot}^*-R_{\cdot}^*)$ 
are equivalent representations of $(A,\rhd,\lhd)$, 
 there exists
  an isomorphism $\varphi:A\longrightarrow A^{*}$ such that for all $x,y\in A$,
\begin{align*}&
 \varphi(L_{\lhd}(x)y)=-L_{\lhd}^*(x)\varphi(y),\ \ \
 \varphi (R_{\lhd}(y)x)= ( L_{\cdot}^*-R_{\cdot}^*)(y)\varphi(x),\\&
 \varphi (L_{\rhd}(x)y)=L_{\cdot}^*(x)\varphi(y),\ \ \
\varphi (R_{\rhd}(y)x)=(R_{\rhd}^*-L_{\lhd}^*)(y)\varphi(x).\end{align*}
Since $\hbox{Hom}(A\otimes A,\mathbb K)\cong \hbox{Hom}(A, A^{*})$, this naturally determines a bilinear form $\omega: A\otimes A\longrightarrow \mathbb K$ 
on $A$ defined by
 $\omega(x,y)=\langle \varphi(x),y\rangle $. The above relations imply that $\omega$ satisfies 
\begin{equation*} \omega (x \lhd y, z)=-\omega(y, x \lhd z)=\omega(x, y\cdot z-z\cdot y), \ \  \ 
\omega(x \rhd y, z)=\omega(y,x\cdot z)=\omega(x, z\rhd y-y\lhd z),\end{equation*}
where $x \cdot y=x \rhd y+x \lhd y$.
The equations
\begin{equation} \label{C2}\omega (x \lhd y, z)=\omega(x, y\cdot z-z\cdot y), \ \  \ 
\omega(x \rhd y, z)=\omega(y,x\cdot z) \end{equation}
yield that  \begin{equation} \label{C22}\omega(x \lhd y, z)=-\omega( x \lhd z, y), \ \  \ 
\omega(x \rhd y, z)=\omega(z\rhd y-y\lhd z, x). \end{equation}

This leads to the following definitions.

\begin{defi} Let $(A,\rhd,\lhd)$ be a pre-perm algebra. A non-degenerate bilinear form
 $\omega$ is called \textbf{ invariant} if it satisfies the identities given in Eq.~\eqref{C2}
for all $x, y, z \in A$.
\end{defi}

\begin{defi} \label{Qpa} A \textbf{quadratic pre-perm algebra} $(A,\rhd,\lhd,\omega)$ is 
a pre-perm algebra $(A,\rhd,\lhd)$ equipped with a non-degenerate symmetric invariant bilinear form
 $\omega$ on $A$.
\end{defi}

\begin{pro} Let $(A,\rhd,\lhd)$ be a pre-perm algebra. If there is a non-degenerate
symmetric invariant bilinear form $\omega$ on $A$, then the two representations
$(A,L_{\rhd},R_{\rhd},L_{\lhd},R_{\lhd})$ and $(A^{*},L_{\cdot}^*,R_{\rhd}^*-L_{\lhd}^*,-L_{\lhd}^*,L_{\cdot}^*-R_{\cdot}^*)$ 
of the pre-perm algebra $(A,\rhd,\lhd)$ are equivalent. Conversely,
if the two representations $(A,L_{\rhd},R_{\rhd},L_{\lhd},R_{\lhd})$ and  $(A^{*},L_{\cdot}^*,R_{\rhd}^*-L_{\lhd}^*,-L_{\lhd}^*,L_{\cdot}^*-R_{\cdot}^*)$
  of $(A,\rhd,\lhd)$ are equivalent, then there is a non-degenerate invariant bilinear form $\omega$
on $A$.\end{pro}

\begin{proof} Since $\omega$ is non-degenerate, it induces a linear isomorphism $\varphi:A\longrightarrow A^{*}$
defined by 
\begin{equation*}\langle \varphi(x),y\rangle=\omega (x,y),~\forall~x,y\in A.\end{equation*}
By Eqs.~\eqref{C2} and ~\eqref{C22}, together with the symmetry of $\omega$, we have for all $x, y,z\in A$, 
\begin{align} \nonumber
\langle \varphi (L_{\lhd}(x)y),z\rangle &=\langle \varphi (x\lhd y),z\rangle=\omega (x\lhd y,z)\\&=-\omega(y, x \lhd z)=-\langle L_{\lhd}^{*}(x)\varphi(y),z\rangle\nonumber,\\
\label{C23}\langle \varphi (R_{\lhd}(y)x),z\rangle &=\langle \varphi (x\lhd y),z\rangle=\omega (x\lhd y,z)\\&=
\omega(x, y\cdot z-z\cdot y)=\langle (L_{\cdot}^{*}-R_{\cdot}^{*})(y)\varphi(x),z\rangle\nonumber,\\
\label{C24}\langle \varphi (L_{\rhd}(x)y),z\rangle &=\langle \varphi (x\rhd y),z\rangle=\omega (x\rhd y,z)\\&=
\omega(y,x\cdot z)=\langle L_{\cdot}^{*}(x)\varphi(y),z\rangle\nonumber,\\
\nonumber\langle \varphi (R_{\rhd}(y)x),z\rangle &=\langle \varphi (x\rhd y),z\rangle=\omega (x\rhd y,z)\\&=
\omega(x, z\rhd y-y\lhd z)=\langle (R_{\rhd}^{*}-L_{\lhd}^{*})(y)\varphi(x),z\rangle\nonumber.\end{align}
Thus, the two representations $(A,L_{\rhd},R_{\rhd},L_{\lhd},R_{\lhd})$ and 
$(A^{*},L_{\cdot}^*,R_{\rhd}^*-L_{\lhd}^*,-L_{\lhd}^*,L_{\cdot}^*-R_{\cdot}^*)$  of 
$(A,\rhd,\lhd)$ are equivalent. 
On the other hand, we observe that Eqs.~\eqref{C23} and \eqref{C24} hold without
 assuming the symmetry of $\omega$, which implies that the bilinear form $\omega$ on $A$ is invariant.

\end{proof}

It follows from Eq.~\eqref{C2} that
\begin{equation} \label{Qn}
\omega (x\cdot y,z)=\omega(x, y\cdot z-z\cdot y)+ \omega(y,x\cdot z),\quad ~\forall~x,y,z\in A.
\end{equation}

The above observation motivates the following definition.

 \begin{defi}
Let $(A,\cdot )$ be a perm algebra. A triple $(A,\cdot ,\omega)$ is called a \textbf{Frobenius perm algebra}
if there is a symmetric non-degenerate bilinear form $\omega $ on $A$ satisfying Eq.~\eqref{Qn}.
\end{defi}

We next characterize the relationship between quadratic pre-perm algebras and Frobenius perm algebras. 
We first recall the notion of an $\mathcal O$-operator of perm algebras.

Recall that an $\mathcal O$-operator $T$ of a perm
algebra $(A,\cdot)$ associated to a representation $(V,l,r)$ is a linear map $T:V\longrightarrow A$ satisfying
$T(u)\cdot T(v)=T (l(T(u))v+r(T(v))u)$ for all $u,v\in V$.

\begin{pro} \cite{LZB} \label{Opr}
 Let $T: V \to A$ be an $\mathcal{O}$-operator of a perm
algebra $(A, \cdot)$ associated to $(V, l, r)$.
    Then there exists a pre-perm algebra structure $(V, \rhd,\lhd)$ on $V$,
    where $\rhd$ and $\lhd$ are respectively given by
    \begin{equation} \label{Opa}
        u \rhd v = l(T(u)) v \;\; {\rm and } \;\;
        u \lhd v = r(T(v)) u, \;\;
        \forall~ u, v \in V.
    \end{equation}
\end{pro}

\begin{thm}\label{Am3} Let $(A,\cdot,\omega)$ be a Frobenius perm algebra.
 Then there exists a compatible pre-perm algebra structure $(A,\rhd,\lhd)$
 on $A$ defined by Eq.~(\ref{C2}),
such that $(A,\cdot)$ is the sub-adjacent perm algebra of $(A,\rhd,\lhd)$.
 Moreover, $(A,\rhd,\lhd,\omega)$ is a quadratic pre-perm algebra.
Conversely, assume that $(A,\rhd,\lhd,\omega)$ is a quadratic pre-perm algebra.
Then $(A,\cdot,\omega)$ is a Frobenius perm algebra.
\end{thm}

\begin{proof} Let $(A,\cdot,\omega)$ be a Frobenius perm algebra.
Define a linear map 
\begin{equation} \label{Ao11}T: A^*\rightarrow A, \ \ \  \omega(T(u),x)=\langle u,x\rangle,\ \ \ ~\forall~u\in A^*,x\in A.\end{equation}
Due to $\omega$ being non-degenerate, $T$ is
invertible.
By Eq.~\eqref{Qn}, we have for all $u,v,w\in A^{*}$, 
\begin{align*}
&\omega(T(u)\cdot T(v),T(w))-\omega( T(u),T(v)\cdot T(w)-T(w)\cdot T(v))-\omega( T(v),T(u)\cdot T(w))
\\=& \omega(T(u)\cdot T(v),T(w))-\langle u,T(v)\cdot T(w)-T(w)\cdot T(v)\rangle-\langle v,T(u)\cdot T(w)\rangle
\\=& \omega(T(u)\cdot T(v),T(w))-\langle (L_{\cdot}^{*}-R_{\cdot}^{*})(T(v))u,T(w)\rangle-\langle  L_{\cdot}^{*}(T(u))v,T(w)\rangle
\\=& \omega(T(u)\cdot T(v),T(w))-\omega(T ((L_{\cdot}^{*}-R_{\cdot}^{*})(T(v))u),T(w))-\omega(T(L_{\cdot}^{*}(T(u))v),T(w))
\\=&0,
\end{align*}
which implies that
\begin{equation*}T(u)\cdot T(v)=T (L_{\cdot}^{*}(T(u))v)+T((L_{\cdot}^{*}-R_{\cdot}^{*})(T(v))u).\end{equation*}
It follows that $T$ is an invertible $\mathcal{O}$-operator 
of $(A,\cdot )$ associated to $(A^*,L_{\cdot}^*,L_{\cdot}^*-R_{\cdot}^*)$. 
By Proposition \ref{Opr}, the dual space $A^{*}$ is endowed with a pre-perm algebra structure 
$(\rhd_{A^*},\lhd_{A^*})$ as defined in Eq.~\eqref{Opa}. More explicitly, for any $u,v\in A^{*}$, we have
\begin{align*}
u\rhd_{A^*} v=L_{\cdot}^{*}(T(u))v,\qquad
u\lhd_{A^*} v=(L_{\cdot}^{*}-R_{\cdot}^{*})(T(v))u.
\end{align*}
Consequently, the space $T(A^{*})=A$ inherits a pre-perm algebra structure $(\rhd,\lhd)$. 
In particular, for any $x,y,z\in A$, there exist $u,v,w\in A^{*}$ such that $T(u)=x, ~T(v)=y$ and $T(w)=z$. Then
\begin{align*}&
x\rhd y=T(u)\rhd T(v)
=T(u\rhd_{A^*} v)=T\big(L_{\cdot}^{*}(T(u))v\big)=T\big(L_{\cdot}^{*}(x)T^{-1}(y)\big),
\\&
x\lhd y=T(u)\lhd T(v)=T(u\lhd_{A^*} v)=T\big((L_{\cdot}^{*}-R_{\cdot}^{*})(T(v))u\big)=T\bigl((L_{\cdot}^{*}-R_{\cdot}^{*})(y)T^{-1}(x)\bigr).
\end{align*}
Moreover,
\begin{align*}
\omega(x\rhd y,z)=&\omega(T\big(L_{\cdot}^{*}(T(u))v\big),T(w))
=\langle L_{\cdot}^{*}(T(u))v,T(w)\rangle
\\=&\langle v,T(u)\cdot T(w)\rangle
=\omega (T(v),T(u)\cdot T(w))\\=&\omega (y,x\cdot z),\\
\omega(x\lhd y,z)=&\omega(T\big((L_{\cdot}^{*}-R_{\cdot}^{*})(T(v))u\big),T(w))
=\langle (L_{\cdot}^{*}-R_{\cdot}^{*})(T(v))u,T(w)\rangle
\\=&\langle u,T(v)\cdot T(w)-T(w)\cdot T(v)\rangle
=\omega (T(u),T(v)\cdot T(w)-T(w)\cdot T(v))
\\=&\omega (x,y\cdot z-z\cdot y).
\end{align*}
Thus, $(\rhd,\lhd)$ is a pre-perm algebra structure on $A$ defined by Eq.~\eqref{C2}.
Furthermore, $(A,\rhd,\lhd,\omega)$ is a quadratic pre-perm algebra.
The converse is obvious.

This completes the proof.
\end{proof}

\subsection{Polarization and semiclassical limits of formal pre-perm deformations}
\label{sec:PP-deformations}

Write $R=\mathbb K[[\hbar]]$.

\begin{defi}\label{def:formal-pre-perm-deformation}
Let $(A,\rhd_0,\lhd_0)$ be a pre-perm algebra over $\mathbb K$.
A \textbf{formal pre-perm deformation} of $(A,\rhd_0,\lhd_0)$ is a pair
of $R$-bilinear products $\rhd_\hbar,\lhd_\hbar$ on $A[[\hbar]]$
satisfying Eqs.~\eqref{Pp1}-\eqref{Pp2}. Under the identification
$A[[\hbar]]/\hbar A[[\hbar]]\cong A$, their reductions modulo
$\hbar$ are $\rhd_0$ and $\lhd_0$, respectively.
\end{defi}

For the rest of this subsection, assume that
$\operatorname{char}\mathbb K\ne 2$. Write $\cdot_\hbar=\rhd_\hbar+\lhd_\hbar$. Following the
polarization of split products in \cite[Section~4.4]{OPV}, set
\begin{align*}
 S_\hbar(x,y)&=\tfrac12(x\rhd_\hbar y+y\lhd_\hbar x),&
 D_\hbar(x,y)&=\tfrac12(x\rhd_\hbar y-y\lhd_\hbar x).
\end{align*}
The inverse formulas are
\[
 x\rhd_\hbar y=S_\hbar(x,y)+D_\hbar(x,y),\qquad
 x\lhd_\hbar y=S_\hbar(y,x)-D_\hbar(y,x).
\]
In particular, $2D_\hbar(x,y)=x\circledast_\hbar y$.

\begin{pro}\label{prop:PP-semiclassical}
Let $(A[[\hbar]],\rhd_\hbar,\lhd_\hbar)$ be a formal pre-perm deformation
whose constant terms satisfy $x\rhd_0 y=y\lhd_0 x$ for all $x,y\in A$.
Define $x*y=S_0(x,y)$ and
\begin{equation}\label{Pol1}
 Q(x,y)=\left.\frac{D_\hbar(x,y)}{\hbar}\right|_{\hbar=0}.
\end{equation}
The semiclassical limit $(A,*,Q)$ is a left pre-Poisson algebra.
It also satisfies
\begin{equation}\label{Pol2}
 \bigl(Q(x,y)-Q(y,x)\bigr)*z=0,\qquad
 z*Q(x,y)=0,\qquad x,y,z\in A.
\end{equation}
\end{pro}

\begin{proof}
It is clear that $D_0=0$. Thus the limit
retains the constant term $S_0$ of $S_\hbar$ and the coefficient
$Q$ of $\hbar$ in $D_\hbar$, as in Eq.~\eqref{Pol1}. We also have
$x\rhd_0 y=x\ast y$, $x\lhd_0 y=y\ast x$ and $x\cdot_0 y=x\ast y+y\ast x$.
Reducing Eq.~\eqref{Pp1} modulo $\hbar$ gives the left Zinbiel identity
\begin{align*}
 x\ast (y\ast z)=(x\ast y+y\ast x)\ast z.\end{align*}
For the computations in $A[[\hbar]]$, write $\rhd$, $\lhd$, and
$\cdot$ for $\rhd_\hbar$, $\lhd_\hbar$, and $\cdot_\hbar$,
respectively. Put $C(x,y)=x\rhd y-y\lhd x=2D_\hbar(x,y)$. Then
$C(x,y)-C(y,x)=[x,y]_{\cdot}$, where
$[x,y]_{\cdot}=x\cdot y-y\cdot x$.

For each $x\in A[[\hbar]]$, define the $R$-linear map
$L_C(x):A[[\hbar]]\to A[[\hbar]]$ by $L_C(x)y=C(x,y)$.
Thus $L_C(x)=L_\rhd(x)-R_\lhd(x)$, where $R_\lhd(x)y=y\lhd x$. Combining Eqs.~\eqref{R2}-~\eqref{R4}, we have
\begin{align*}
 [L_C(x),L_C(y)]
 &= [L_\rhd(x),L_\rhd(y)]+[R_\lhd(x),R_\lhd(y)]=-R_\lhd([x,y])\\
 &=L_C([x,y])
   =L_C\bigl(C(x,y)-C(y,x)\bigr).
\end{align*}
Applying this identity to $z$ yields
\[
 C(x,C(y,z))-C(y,C(x,z))
 =C\bigl(C(x,y)-C(y,x),z\bigr).
\]
For $x,y\in A$, we have
$C(x,y)\equiv 2\hbar Q(x,y)\pmod{\hbar^2 A[[\hbar]]}$.
The coefficient of $\hbar^2$ in the last identity, divided by $4$,
is the left pre-Lie identity for $Q$.

Expanding $C(a,b)=a\rhd b-b\lhd a$ yields
\begin{align*}
 C(x,y\rhd z)-y\rhd C(x,z)
 &=x\rhd(y\rhd z)-(y\rhd z)\lhd x-y\rhd(x\rhd z)+y\rhd(z\lhd x)\\
 &=(x\cdot y)\rhd z-(y\cdot x)\rhd z
   =[x,y]\rhd z,\\[2pt]
 x\rhd C(y,z)+C(x,z)\lhd y
 &=x\rhd(y\rhd z)-x\rhd(z\lhd y)+(x\rhd z)\lhd y-(z\lhd x)\lhd y\\
 &=(x\cdot y)\rhd z-z\lhd(x\cdot y)
   =C(x\cdot y,z).
\end{align*}
The mixed terms cancel by $(a\rhd b)\lhd c=a\rhd(b\lhd c)$.
The remaining terms are rewritten using Eqs.~\eqref{Pp1} and
\eqref{Pp2}, in particular $(z\lhd x)\lhd y=z\lhd(x\cdot y)$.
Comparing the coefficients of $\hbar$ and dividing by $2$ gives
\begin{align*}
 \bigl(Q(x,y)-Q(y,x)\bigr)\ast z&=Q(x,y\ast z)-y\ast Q(x,z),\\
 Q(x\ast y+y\ast x,z)&=x\ast Q(y,z)+y\ast Q(x,z).
\end{align*}
Thus, $(A,*,Q)$ is a left pre-Poisson algebra
\cite[Definition~2.1]{A0}. 

By Eq.~\eqref{Pp1}, $(x\cdot y)\rhd z=(y\cdot x)\rhd z$, so
$[x,y]_{\cdot}\rhd z=0$.
Eq.~\eqref{Pp2} gives
$C(x,y)\lhd z=(x\rhd y-y\lhd x)\lhd z=0$. Using $w\rhd_0 z=w\ast z$ and $w\lhd_0 z=z\ast w$,
 the coefficients of
$\hbar$ in $[x,y]_{\cdot}\rhd z$ and $C(x,y)\lhd z$ are
$2\bigl(Q(x,y)-Q(y,x)\bigr)\ast z$ and $2z\ast Q(x,y)$, respectively.
Both coefficients vanish. Dividing by $2$ gives Eq.~\eqref{Pol2}.
\end{proof}

\begin{ex}\label{prop:PP-polynomial-deformation}
On the vector space $A$ of Example~\ref{Ep1}, the following products
define a formal pre-perm deformation, with all other basis products
zero.
\begin{equation}\label{Pol3}
\begin{aligned}
 \varepsilon_1\rhd_\hbar\varepsilon_1&=\varepsilon_3,&
 \varepsilon_2\rhd_\hbar\varepsilon_1&=(1-\hbar)\varepsilon_3,\\
 \varepsilon_1\lhd_\hbar\varepsilon_1&=(1-\hbar)\varepsilon_3,&
 \varepsilon_1\lhd_\hbar\varepsilon_2&=\varepsilon_3.
\end{aligned}
\end{equation}
Both products take values in $R\varepsilon_3$ and vanish whenever
either argument belongs to $R\varepsilon_3$, so every iterated product
in Eqs.~\eqref{Pp1} and \eqref{Pp2} is zero. The constant terms satisfy
$x\rhd_0 y=y\lhd_0 x$. Evaluating $S_\hbar$ and $D_\hbar/\hbar$ at
$\hbar=0$ gives the semiclassical limit $(A,*,Q)$ with the following
nonzero values on basis pairs.
\[
\begin{aligned}
 \varepsilon_1*\varepsilon_1&=\varepsilon_3,&
 \varepsilon_2*\varepsilon_1&=\varepsilon_3,\\
 Q(\varepsilon_1,\varepsilon_1)&=\tfrac12\varepsilon_3,&
 Q(\varepsilon_2,\varepsilon_1)&=-\tfrac12\varepsilon_3.
\end{aligned}
\]
In particular,
$\varepsilon_1\cdot_\hbar\varepsilon_2-
\varepsilon_2\cdot_\hbar\varepsilon_1=\hbar\varepsilon_3$.
The polynomial specialization of Eq.~\eqref{Pol3} at $\hbar=1$
recovers the original products of Example~\ref{Ep1}.
\end{ex}

\section{Pre-perm bialgebras and the pre-perm Yang--Baxter equation}
In this section, we characterize pre-perm bialgebras in terms of
matched pairs of perm algebras, double constructions of Frobenius
perm algebras and Manin triples of pre-perm algebras.
We then derive the pre-perm Yang--Baxter equation (PP-YBE)
and investigate its relation to coboundary and quasi-triangular
pre-perm bialgebras. 
In particular, we establish a connection between solutions
of the PP-YBE on quadratic pre-perm algebras and
Rota--Baxter operators of weight $-1$.

\subsection{ Manin triple of pre-perm algebras}
\begin{defi}
A Manin triple of pre-perm algebras is a triple
of pre-perm algebras $(A,A_{1},A_{2})$ satisfying
\begin{enumerate}
\item $A=A_{1}\oplus A_{2}$ as vector spaces,
\item $(A,\rhd,\lhd,\omega)$ is a quadratic pre-perm algebra,
\item $A_{1},A_{2}$ are isotropic subalgebras of $A$, that is,
$\omega(x,y) =\omega(a,b) =0$ for all $x,y\in A_1$ and $a,b\in A_2$.
\end{enumerate}
\end{defi}

\begin{defi} Let $(A_{1},\cdot_1)$ be a perm algebra. Suppose that there is a perm algebra $\ast$ on the dual space
$A_{1}^{*}$. 
We call $(A,\cdot,\omega)$ a double construction of Frobenius perm algebras 
if it satisfies the following conditions:
\begin{enumerate}
\item $ A=A_1\oplus A_{1}^{*}$ as direct sum of vector spaces.
\item $A$ is a perm algebra and $A_1, A_{1}^{*}$ are subalgebras of $A$.
\item $\omega$ is the natural symmetric bilinear form on $A_1\oplus A_{1}^{*}$ given by
\begin{equation}\label{Cbo}\omega(x+a, y+b) =\langle x,b\rangle+\langle a,y\rangle, \forall~x, y\in A_1,~a, b\in A_{1}^{*}\end{equation}
and $\omega$ satisfies Eq.~(\ref{Qn}). Denote it by $(A_1\oplus A_{1}^{*},A_1, A_{1}^{*},\omega)$. 
\end{enumerate}
\end{defi}

\begin{pro} \label{Mf}
 Let $(A\oplus A^{*},A, A^{*},\omega)$ be a double construction of Frobenius perm algebras.
  Then there is a compatible pre-perm algebra structure $(\rhd,\lhd)$ on $A\oplus A^{*}$ given by Eq.~\eqref{C2}.
Moreover, $(A,\rhd_A,\lhd_A)$ and $(A^{*},\rhd_{A^{*}},\lhd_{A^{*}})$ 
are pre-perm subalgebras whose associated perm algebras are $(A,\cdot)$ and $(A^{*},\ast)$ respectively, where
$\rhd_A=\rhd|_{A\otimes A},~\lhd_A=\lhd|_{A\otimes A}$ and
 $\rhd_{A^{*}}=\rhd|_{A^{*}\otimes A^{*}},\lhd_{A^{*}}=\lhd|_{A^{*}\otimes A^{*}}$.
\end{pro}

\begin{proof} The first assertion is established in Theorem~\ref{Am3}.
 For all $x,y\in A$, since $x\rhd y\in A\oplus A^{*}$, suppose that
$x\rhd y=u+u^{*}$ with $u\in A,u^{*}\in A^{*}$. Then 
\begin{equation*} \langle u^{*}, z\rangle=\omega(x\rhd_{A}y, z)=\omega(y,x\cdot z)=0
,~\forall~ z \in A,\end{equation*}
which indicates that $u^{*}=0$, that is, $x\rhd_{A}y\in A$. Analogously,
$x\lhd_{A}y\in A$. Thus, $(A,\rhd_A,\lhd_A)$ is a subalgebra of $A\oplus A^{*}$.
By the same token, $(A^{*},\rhd_{A^{*}},\lhd_{A^{*}})$ is a subalgebra of $A\oplus A^{*}$.
It is obvious that the sub-adjacent perm algebras of 
$(A,\rhd_A,\lhd_A)$ and $(A^{*},\rhd_{A^{*}},\lhd_{A^{*}})$ 
are $(A,\cdot)$ and $(A^{*},\ast)$ respectively.
\end{proof}

In what follows, we establish the equivalence among Manin triples of pre-perm algebras, double constructions of 
Frobenius perm algebras, and matched pairs of perm algebras. We first recall matched pair of perm algebras from \cite{LZB}.

\begin{thm}\label{Mt} \cite{LZB}
    Let $(A, \cdot)$ and $(B, \circ)$ be perm algebras.
    Suppose that $(B, l_{A}, r_{A})$ and $(A, l_{B}, r_{B})$ are representations of $(A, \cdot)$ and $(B, \circ)$ respectively satisfying
    \begin{eqnarray}
        l_{A}(x) ( a \circ b) &=& (l_{A}(x) a) \circ b + l_{A}(r_{B}(a)x)b, \label{pmp1}\\
        r_{A}(x)(a\circ b) &=& a \circ (r_{A}(x)b) + r_{A}(l_{B}(b)x)a, \label{pmp2}\\
        l_{B}(a) ( x \cdot y) &=& (l_{B}(a) x) \cdot y + l_{B}(r_{A}(x)a)y, \label{pmp3}\\
        r_{B}(a)(x \cdot y) &=& x \cdot (r_{B}(a)y) + r_{B}(l_{A}(y)a)x, \label{pmp4}\\
        (r_{A}(x)a) \circ b + l_{A}(l_{B}(a)x) b &=& a \circ (l_{A}(x)b) + r_{A}(r_{B}(b)x) a, \label{pmp5}\\
        (r_{B}(a)x) \cdot y + l_{B}(l_{A}(x)a) y &=& x \cdot (l_{B}(a)y) + r_{B}(r_{A}(y)a) x, \label{pmp6}\\
        (l_{A}(x) a) \circ b + l_{A}(r_{B}(a)x)b &=& (r_{A}(x)a) \circ b + l_{A}(l_{B}(a)x)b, \label{pmp7}\\
        (l_{B}(a) x) \cdot y + l_{B}(r_{A}(x)a)y &=& (r_{B}(a)x) \cdot y + l_{B}(l_{A}(x)a)y, \label{pmp8}\\
        r_{A}(x)(a \circ b) &=& r_{A}(x)(b \circ a), \label{pmp9}\\
        r_{B}(a)(x \cdot y) &=& r_{B}(a)(y \cdot x), \label{pmp10}
    \end{eqnarray}
    for all $x,y \in A, a,b \in B$.
    Then there is a perm algebra structure $\ast$ on the direct sum $A \oplus B$ of the underlying vector spaces of $(A, \cdot)$ and $(B, \circ)$ given by
    \begin{equation}\label{pmp11}
        (x+a) \ast (y+b) =x \cdot y + l_{B}(a) y + r_{B}(b)x + a\circ b + l_{A}(x) b + r_{A}(y)a,
    \end{equation}
    for all $x,y \in A, a,b \in B$.
    The resulting perm algebra $(A \oplus B, \ast)$ is denoted by $(A\bowtie B, \ast)$, and the sextuple
     $(A,B, l_{A}, r_{A}, l_{B}, r_{B})$ satisfying the above conditions is called a \textbf{matched pair of perm algebras}.
    Conversely, every perm algebra with a decomposition into the direct sum of the 
    underlying vector spaces of two perm subalgebras can be obtained in this way.
\end{thm}

\begin{thm} \label{Mp1}
 Let $(A,\rhd_{A},\lhd_{A})$ and $(A^{*},\rhd_{A^{*}},\lhd_{A^{*}})$ be two pre-perm algebras and their sub-adjacent
 perm algebras be $(A,\cdot)$ and $(A^{*},\ast)$ respectively. Then the following conditions are equivalent:
\begin{enumerate}
\item $(A\oplus A^{*},A, A^{*},\omega)$ is a Manin triple of pre-perm algebras with
the bilinear form $\omega$ given by Eq.~(\ref{Cbo}).
\item There is a double construction $(A\oplus A^{*},A, A^{*},\omega)$ of Frobenius perm algebras
 such that the compatible pre-perm algebra $(A\oplus A^{*},\rhd,\lhd)$ defined by Eq.~\eqref{C2} contains
 $(A,\rhd_{A},\lhd_{A})$ and $(A^{*},\rhd_{A^{*}},\lhd_{A^{*}})$ as pre-perm subalgebras.
 \item $(A, A^*,L_{\rhd_{A}}^*,L_{\rhd_{A}}^*-R_{\lhd_{A}}^*,L_{\rhd_{A^{*}}}^*,L_{\rhd_{A^{*}}}^*-R_{\lhd_{A^{*}}}^*)$
 is a matched pair of perm algebras. 
 \end{enumerate}
\end{thm}
\begin{proof}
$(a)\Longleftrightarrow (b)$ It follows from Proposition~~\ref{Mf}.

$(b)\Longrightarrow (c)$ By Theorem \ref{Mt}, there are linear maps 
$l_{A},r_{A}:A\longrightarrow \hbox{End}(A^{*})$ and
$l_{A^*},r_{A^*}:A^{*}\longrightarrow \hbox{End}(A)$ such that
$(A,A^{*},l_{A},r_{A},l_{A^*},r_{A^*})$ 
is a matched pair of perm algebras and
\begin{align*}
x\cdot b=r_{A^*}(b)x+l_{A}(x)b,\ \ \ b\cdot x=l_{A^*}(b)x+r_{A}(x)b,~~x\in A,~b\in A^{*}.
\end{align*}
By Eq.~\eqref{C2}, we have
\begin{align*}
\omega(x\rhd_A y,a)=\omega(y,x\cdot a)=\omega(y,r_{A^*}(a)x+l_{A}(x)a).\end{align*}
Combining Eq.~\eqref{Cbo}, we obtain
\begin{align*}
\langle y,L_{\rhd_A}^{*}(x)a\rangle =\langle y,l_{A}(x)a\rangle, \end{align*}
which implies that
$l_{A}=L_{\rhd}^{*}$.
Analogously, $r_{A}=L_{\rhd_{A}}^*-R_{\lhd_{A}}^*,~l_{A^*}=L_{\rhd_{A^{*}}}^*,r_{A^*}=L_{\rhd_{A^{*}}}^*-R_{\lhd_{A^{*}}}^*$.
 Thus, Item (c) holds.
 
$(c)\Longrightarrow (b)$  Assume that $(A, A^*,L_{\rhd_{A}}^*,L_{\rhd_{A}}^*-R_{\lhd_{A}}^*,L_{\rhd_{A^{*}}}^*,L_{\rhd_{A^{*}}}^*-R_{\lhd_{A^{*}}}^*)$
 is a matched pair of perm algebras. Then $(A\bowtie A^{*},\cdot)$ is a perm algebra with $\cdot$ given by
\begin{equation*}x\cdot a=\big(L_{\rhd_{A^{*}}}^*-R_{\lhd_{A^{*}}}^*\big)(a)x+L_{\rhd_{A}}^*(x) a,\ \ \ 
a\cdot x=L_{\rhd_{A^{*}}}^*(a)x+(L_{\rhd_{A}}^*-R_{\lhd_{A}}^*)(x) a, \ \ \forall ~x\in A, a\in A^{*}.\end{equation*}
In view of Eq.~\eqref{Cbo}, for all $x,y\in A, a\in A^{*}$ we get
\begin{align*}&\omega(a\cdot x,y)-\omega (a,x\cdot y-y\cdot x)-\omega (x,a\cdot y)\\
=&\omega(L_{\rhd_{A^{*}}}^*(a)x+(L_{\rhd_{A}}^*-R_{\lhd_{A}}^*)(x) a,y)-\omega (a,x\cdot y-y\cdot x)
\\&-\omega(x,L_{\rhd_{A^{*}}}^*(a)y+(L_{\rhd_{A}}^*-R_{\lhd_{A}}^*)(y) a)
\\=&\langle a,x\rhd y-y\lhd x\rangle-\langle a,x\cdot y-y\cdot x\rangle
-\langle a,y\rhd x-x\lhd y\rangle
\\=&0,\end{align*}
which means that $\omega$ satisfies Eq.~\eqref{Qn}.
Therefore, $(A\oplus A^{*},A, A^{*},\omega)$ is a double construction of Frobenius perm algebras.
The proof is completed.

\end{proof}

\subsection{Pre-perm bialgebras }
\begin{defi} \label{DB1} A pre-perm coalgebra is a triple $(A,\delta_{\rhd},\delta_{\lhd})$, where
$A$ is a vector space and $\delta_{\rhd},\delta_{\lhd}:A\longrightarrow A\otimes A$ are linear maps such that
the following conditions hold:
\begin{align}&\label{Ca1}
( \delta_{\cdot}\otimes I)\delta_{\rhd}=(I\otimes\delta_{\rhd})\delta_{\rhd}=(\tau \otimes I)(I\otimes\delta_{\rhd})\delta_{\rhd},\\&
\label{Ca2}(I\otimes \delta_{\cdot})\delta_{\lhd}=(\delta_{\lhd}\otimes I)\delta_{\lhd}=
(\tau\otimes I)(\delta_{\rhd} \otimes I)\delta_{\lhd}=(\tau\otimes I)(I\otimes\delta_{\lhd})\delta_{\rhd},\end{align}
where $\delta_{\cdot}=\delta_{\lhd}+\delta_{\rhd}$.
\end{defi}

\begin{defi} \label{DB2} A pre-perm bialgebra is a quintuple $(A,\rhd,\lhd,\delta_{\rhd},\delta_{\lhd})$
such that $(A,\rhd,\lhd)$ is a pre-perm algebra, $(A,\delta_{\rhd},\delta_{\lhd})$ is
a pre-perm coalgebra and the following compatible conditions hold:
\begin{align}&\label{B1}
\delta_{\cdot}(x\rhd y)=\big(L_{\rhd}(x)\otimes I\big)\delta_{\cdot}(y)+\big(I\otimes R_{\rhd}(y)\big)\big(\delta_{\rhd}-\tau\delta_{\lhd}\big)(x),\\&
\label{B2}\delta_{\cdot}(x\circledast y)=\big(I\otimes L_{\circledast}(x)\big)\delta_{\cdot}(y)+
\big( R_{\circledast}(y)\otimes I\big)\tau\delta_{\rhd}(x),\\&
\label{B3}\delta_{\rhd}(x\cdot y)=\big(I\otimes R_{\cdot}(y)\big)\delta_{\rhd}(x)+
\big(L_{\circledast}(x)\otimes I\big)\delta_{\rhd}(y),\\&
\label{B4}(\delta_{\rhd}-\tau\delta_{\lhd})(x\cdot y)=
\big(I\otimes L_{\cdot}(x)\big)(\delta_{\rhd}-\tau\delta_{\lhd})(y)+\big(L_{\rhd}(y)\otimes I\big)\big(\delta_{\rhd}-\tau\delta_{\lhd}\big)(x)
,\\&
\label{B5} \big(L_{\circledast}(x)\otimes I-I\otimes L_{\rhd}(x)\big)\delta_{\cdot}(y)+\big(I\otimes R_{\rhd}(y)\big)\delta_{\rhd}(x)
=\big( R_{\circledast}(y)\otimes I\big)(\tau\delta_{\rhd}-\delta_{\lhd})(x),\\&
\label{B6}\big(L_{\circledast}(y)\otimes I-I\otimes R_{\cdot}(y)\big)\big(\delta_{\rhd}-\tau\delta_{\lhd}\big)(x)
=\big(L_{\rhd}(x)\otimes I-I\otimes L_{\cdot}(x)\big)\delta_{\rhd}(y),\\&
\label{B7}\big(I\otimes R_{\rhd}(y)\big)\tau\delta_{\lhd}(x)=\big(R_{\lhd}(x)\otimes I\big)\delta_{\cdot}(y),\\&
\label{B8}\big(I\otimes R_{\cdot}(y)\big)\tau\delta_{\lhd}(x)=\big(R_{\lhd}(x)\otimes I\big)\delta_{\rhd}(y),\\&
\label{B9}\delta_{\cdot}(x\circledast y)=\tau\delta_{\cdot}(x\circledast y),\\&
\label{B10}\big(\delta_{\rhd}-\tau\delta_{\lhd}\big)(x\cdot y)=\big(\delta_{\rhd}-\tau\delta_{\lhd}\big)(y\cdot x),
\end{align}
where $x\cdot y=x \rhd y+x\lhd y$ and $\delta_{\cdot}=\delta_{\rhd}+\delta_{\lhd}$.
\end{defi}

\begin{rmk}
The triple $(A, \delta_{\rhd},\delta_{\lhd})$ is a pre-perm coalgebra if and only if
$(A^{*},\rhd_{A^{*}},\lhd_{A^{*}})$ is a pre-perm algebra.
Here, $\rhd_{A^{*}}$ and $\lhd_{A^{*}}$
are the linear dual of $\delta_{\rhd}$ and $\delta_{\lhd}$ respectively defined by the following
relations for all $x \in A$ and $\zeta, \eta \in A^{*}$:
\begin{align*}\langle \delta_{\rhd}(x),\zeta\otimes \eta\rangle=\langle x,\zeta\rhd_{A^{*}} \eta\rangle, \ \ \ \ \
\langle \delta_{\lhd}(x),\zeta\otimes \eta\rangle=\langle x,\zeta\lhd_{A^{*}} \eta\rangle.
\end{align*}
Consequently, a pre-perm bialgebra $(A, \rhd,\lhd,\delta_{\rhd},\delta_{\lhd})$
can be denoted as $(A,\rhd,\lhd, A^{*},\rhd_{A^{*}}, \lhd_{A^{*}})$,
where the pre-perm algebra structure on $A^{*}$ is induced from the pre-perm coalgebra structure on
$A$ via the above equations.
\end{rmk}

\begin{thm} \label{Mp2}
Let $(A,\rhd,\lhd)$ be a pre-perm algebra and $(A,\cdot )$ be the sub-adjacent perm algebra of $(A,\rhd,\lhd)$.
Suppose that there is a pre-perm algebra $(A^{*}, \rhd_{A^{*}}, \lhd_{A^{*}})$ which is induced from
a pre-perm coalgebra $(A, \delta_{\rhd},\delta_{\lhd})$, whose sub-adjacent perm algebra is denoted by $(A^{*}, \ast)$. 
 Then the following conditions are equivalent:
\begin{enumerate}
\item $(A,\rhd,\lhd,\delta_{\rhd},\delta_{\lhd})$ is a pre-perm bialgebra.
\item $(A, A^*,L_{\rhd}^*,L_{\rhd}^*-R_{\lhd}^*,L_{\rhd_{A^{*}}}^*,L_{\rhd_{A^{*}}}^*-R_{\lhd_{A^{*}}}^*)$
 is a matched pair of perm algebras.
\item There is a double construction $(A\oplus A^{*},A, A^{*},\omega)$ of Frobenius perm algebras
 such that the compatible pre-perm algebra $(A\oplus A^{*},\rhd,\lhd)$ defined by Eq.~\eqref{C2} contains
 $(A,\rhd_{A},\lhd_{A})$ and $(A^{*},\rhd_{A^{*}},\lhd_{A^{*}})$ as pre-perm subalgebras.
\item $(A\oplus A^{*},A, A^{*},\omega)$ is a Manin triple of pre-perm algebras with
the bilinear form $\omega$ given by Eq.~(\ref{Cbo}).
 \end{enumerate}
\end{thm}

\begin{proof} In view of Theorem~\ref{Mp1}, we only need to verify that
Item (a)$\Longleftrightarrow$ Item (b).
Firstly, we prove that Eq.~(\ref{pmp1}) $\Longleftrightarrow$ Eq.~(\ref{B1})
in the case of $ l_A=L_{\rhd}^*,~r_{A}=L_{\rhd}^*-R_{\lhd}^*,~l_B=L_{\rhd_{A^{*}}}^*,~ r_B=L_{\rhd_{A^*}}^*-R_{\lhd_{A^*}}^*$.
For all $x,y\in A$ and $a,b\in A^{*}$, we have
\begin{align*}&\langle  L_{\rhd}^*(x) ( a \ast b) - (L_{\rhd}^*(x) a) \ast b - L_{\rhd}^*((L_{\rhd_{A^*}}^*-R_{\lhd_{A^*}}^*)(a)x)b,y\rangle
\\=&\langle a \ast b,x \rhd y\rangle-\langle (L_{\rhd}^*(x) a) \otimes b ,\delta_{\cdot} y\rangle
-\langle  b ,\big((L_{\rhd_{A^*}}^*-R_{\lhd_{A^*}}^*)(a)x\big)\rhd y\rangle
\\=&\langle a \otimes b,\delta_{\cdot}(x \rhd y)\rangle-\langle a \otimes b ,(L_{\rhd}(x)\otimes I)\delta_{\cdot} (y)\rangle
-\langle  a\rhd R_{\rhd}^*(y)b-R_{\rhd}^*(y)b\lhd a ,x\rangle
\\=&\langle a \otimes b,\delta_{\cdot}(x \rhd y)\rangle-\langle a \otimes b ,(L_{\rhd}(x)\otimes I)\delta_{\cdot} (y)\rangle
-\langle  a\otimes b ,(I\otimes R_{\rhd}(y))(\delta_{\rhd}-\tau \delta_{\lhd})(x)\rangle,\end{align*}
which implies that Eq.~(\ref{pmp1}) $\Longleftrightarrow$ Eq.~(\ref{B1}). Analogously,
Eq.~(\ref{pmp2}) $\Longleftrightarrow$ Eq.~(\ref{B2}), Eq.~(\ref{pmp3}) $\Longleftrightarrow$ Eq.~(\ref{B3}),
 Eq.~(\ref{pmp4}) $\Longleftrightarrow$ Eq.~(\ref{B4}),
Eq.~(\ref{pmp5}) $\Longleftrightarrow$ Eq.~(\ref{B5}), Eq.~(\ref{pmp6}) $\Longleftrightarrow$ Eq.~(\ref{B6}), 
Eq.~(\ref{pmp7}) $\Longleftrightarrow$ Eq.~(\ref{B7}), Eq.~(\ref{pmp8}) $\Longleftrightarrow$ Eq.~(\ref{B8}),
 Eq.~(\ref{pmp9}) $\Longleftrightarrow$ Eq.~(\ref{B9}), Eq.~(\ref{pmp10}) $\Longleftrightarrow$ Eq.~(\ref{B10}).
 
The proof is completed.
\end{proof}

\subsection{Coboundary pre-perm bialgebras and the pre-perm Yang-Baxter equation}
 
\begin{defi}
A pre-perm bialgebra $(A,\rhd,\lhd,\delta_{\rhd},\delta_{\lhd})$ is called coboundary
 if there is an element $r\in A\otimes A$ such that
 $\delta_{\rhd},\delta_{\lhd}$ are defined by the following equations respectively:
 \begin{align}&\label{CB1}
\delta_{\rhd}(x)=\delta_{\rhd,r}(x)=\big(L_{\circledast}(x)\otimes I-I\otimes R_{\cdot}(x)\big)\tau(r),
\\&\label{CB2}\delta_{\lhd}(x)=\delta_{\lhd,r}(x)=\big(\mathrm{ad}(x)\otimes I-I\otimes R_{\lhd}(x)\big)r,
\end{align}
 for all $x\in A$, where
$\cdot=\rhd+\lhd$.
\end{defi}

It is straightforward to show that Eqs.~\eqref{B3},~\eqref{B4},~\eqref{B6},~\eqref{B8} and \eqref{B10} hold automatically
when $\delta_{\rhd},\delta_{\lhd}$ are given by Eqs.~\eqref{CB1}-\eqref{CB2}.

\begin{pro} \label{DB4}Let $(A,\rhd,\lhd)$ be a pre-perm algebra. Assume that linear maps
$\delta_{\rhd},\delta_{\lhd}$ are defined by Eqs.~\eqref{CB1}-\eqref{CB2}, where $r=\sum_i a_i\otimes b_i\in A\otimes A$. Then
\begin{enumerate}
\item Eq.~\eqref{B1} holds if and only if the following equation holds:
\begin{align}\label{CB3}\big(I\otimes R_{\lhd}(x\rhd y)-L_{\rhd}(x)\otimes R_{\lhd}(y)+L_{\circledast}(x\lhd y)\otimes I\big)
\big(r+\tau(r)\big)=0.\end{align}
\item Eq.~\eqref{B2} holds if and only if the following equation holds:
\begin{align}\label{CB4}
\big(I\otimes R_{\lhd}(y\circledast x)+
L_{\circledast}(y)\otimes L_{\circledast}(x)-L_{\circledast}(x\circledast y)\otimes I\big)
\big(r+\tau(r)\big)=0.\end{align}
\item Eq.~\eqref{B5} holds if and only if the following equation holds:
\begin{align}\label{CB5}
\big(L_{\circledast}(x)\otimes R_{\lhd}(y)-I\otimes L_{\rhd}(x)R_{\lhd}(y)+
L_{\circledast}(y)\otimes L_{\rhd}(x)-L_{\circledast}(x\cdot y)\otimes I\big)
\big(r+\tau(r)\big)=0
.\end{align}
\item Eq.~\eqref{B7} holds if and only if the following equation holds:
\begin{align}\label{CB6}
\big(R_{\lhd}(x)\otimes R_{\lhd}(y)\big) \big(r+\tau(r)\big)=0.
 \end{align}
 \item Eq.~\eqref{B9} holds if and only if
\begin{equation}\label{CB06}
\big(L_{\rhd}(x\circledast y)\otimes I-
 I\otimes L_{\rhd}(x\circledast y)\big)(r+\tau r)=0.
\end{equation}
\item  $(\delta_{\cdot}\otimes I)\delta_{\rhd}=(I\otimes\delta_{\rhd})\delta_{\rhd}$ holds if and only if the following equation holds:
\begin{align}&\label{CB7}
\big (I\otimes I\otimes R_{\cdot}(x)\big)\big(r_{31}\cdot r_{32}-r_{21}\cdot  r_{32}+r_{31}\circledast r_{21}-
 [r_{12}, r_{31}]-r_{12}\lhd r_{32}\big)
 \\&+\sum_{i}\big(I\otimes R_{\lhd}(x\circledast b_i) \otimes I-L_{\circledast}(x\circledast b_i)\otimes I \otimes I\big)
 \big((r+\tau(r))\otimes a_i\big)\nonumber
 \\&+\big(L_{\circledast}(x)\otimes I \otimes I\big)\big(r_{21}\circledast r_{32}-r_{32}\cdot r_{31}+r_{12}\rhd r_{31}\big)\nonumber
 =0\nonumber.
 \end{align}
\item $( \delta_{\cdot}\otimes I)\delta_{\rhd}=(\tau \otimes I)(I\otimes\delta_{\rhd})\delta_{\rhd}$ holds if and only if the following equation holds:
\begin{align}&\label{CB8}
 \big(I\otimes I\otimes R_{\cdot}(x)\big)\big(r_{31}\cdot r_{32}-r_{21}\cdot  r_{32}+r_{31}\circledast r_{21}-
[ r_{12}, r_{31}]-r_{12}\lhd r_{32}\big)
 \\&+\big(I \otimes L_{\circledast}(x)\otimes  I\big)\big(r_{21}\rhd r_{32}-r_{31}\cdot r_{32}+r_{12}\rhd r_{31}
 -r_{31}\lhd r_{12}\big)\nonumber
 \\&+\sum_{i}\big(I\otimes R_{\lhd}(x\circledast b_i) \otimes I-L_{\circledast}(x\circledast b_i)\otimes I \otimes I\big)
 \big((r+\tau(r))\otimes a_i\big)=0\nonumber.
 \end{align}
 \item $(I\otimes \delta_{\cdot})\delta_{\lhd}=(\delta_{\lhd}\otimes I)\delta_{\lhd}$ holds if and only if the following equation holds:
\begin{align}&\label{CB9}\sum_{i}
\big(I\otimes I\otimes R_{\lhd}(b_i\lhd x)-I \otimes L_{\circledast}(b_i\lhd x)\otimes  I\big)\big(a_i\otimes (r+\tau(r))\big)
\\&-\big(\mathrm{ad}(x)\otimes  I\otimes  I\big)
\big(r_{32}\cdot r_{13}-r_{12}\circledast  r_{32}
+[r_{23}, r_{12}]+r_{23}\lhd r_{13}-r_{12}\cdot r_{13}\big)\nonumber
\\&+\big(I\otimes I\otimes R_{\lhd}(x))(r_{13}\lhd r_{32}-r_{12}\lhd r_{23}+[r_{13}, r_{12}]\big)
=0\nonumber.
 \end{align}
 \item $(I\otimes \delta_{\cdot})\delta_{\lhd}=(\tau\otimes I)(I\otimes\delta_{\lhd})\delta_{\rhd}$ holds if and only if the following equation holds:
\begin{align}&\label{CB10}\sum_{i}
\big(I\otimes I\otimes R_{\lhd}(b_i\lhd x)-I \otimes L_{\circledast}(b_i\lhd x)\otimes  I\big)\big(a_i\otimes (r+\tau(r))\big)\\&
-\big(\mathrm{ad}(x)\otimes  I\otimes  I\big)\big([r_{23}, r_{12}]
+r_{23}\lhd r_{13}-r_{12}\cdot r_{13}+r_{32}\cdot r_{13}-r_{12}\circledast r_{32}\big)\nonumber
\\&+
\big(I \otimes L_{\circledast}(x)\otimes  I\big)\big([r_{13},r_{12}]+r_{13}\lhd r_{32}-r_{12}\lhd r_{23}\big)
=0\nonumber.
 \end{align}
 \item $(\tau\otimes I)(\delta_{\rhd} \otimes I)\delta_{\lhd}=(\tau\otimes I)(I\otimes\delta_{\lhd})\delta_{\rhd}$ holds if 
 and only if the following equation holds:
\begin{align}&\label{CB11}
 \big(I\otimes I\otimes R_{\lhd}(x)\big)\big(r_{12}\cdot r_{13}-r_{23}\circledast r_{12}-r_{32}\rhd r_{13}\big)
 \\&+\big(I \otimes L_{\circledast}(x)\otimes  I\big)\big([r_{13},  r_{12}]-r_{12}\lhd r_{23}+r_{13}\lhd r_{32}\big)
 =0\nonumber.
 \end{align}
\end{enumerate}
where $\cdot=\rhd+\lhd$.
\end{pro}
\begin{proof} Using Eqs.~\eqref{CB1}-\eqref{CB2}, we have
\begin{align*}
&(I\otimes\delta_{\rhd})\delta_{\rhd}(x)-(\delta_{\cdot}\otimes I)\delta_{\rhd}(x)
\\=&\sum_{i,j}b_i\otimes  b_j\otimes a_j\cdot (a_i\cdot x)-b_i\otimes \big((a_i\cdot x)\circledast b_j\big)\otimes  a_j
-(x\circledast b_i)\otimes  b_j\otimes (a_j\cdot a_i)\\&+(x\circledast b_i)\otimes(a_i\circledast b_j)\otimes  a_j-
b_j\otimes (a_j\cdot b_i)\otimes (a_i\cdot x)+(b_i\circledast b_j)\otimes  a_j\otimes (a_i\cdot x)
\\&+b_j\otimes \big(a_j\cdot (x\circledast b_i)\big)\otimes  a_i-\big((x\circledast b_i)\circledast b_j\big)\otimes
a_j\otimes a_i-[a_j,b_i]\otimes b_j\otimes (a_i\cdot x)\\&-a_j\otimes (b_j\lhd b_i )\otimes (a_i\cdot x)
+[a_j,x\circledast b_i]\otimes b_j\otimes a_i+a_j\otimes \big(b_j\lhd (x\circledast b_i )\big)\otimes a_i
\\=&Y(1)+Y(2)+Y(3),
\end{align*}
where
\begin{align*}
Y(1)=&\sum_{i,j}(x\circledast b_i)\otimes(a_i\circledast b_j)\otimes  a_j
-(x\circledast b_i)\otimes  b_j\otimes (a_j\cdot a_i)\\&-\big((x\circledast b_i)\circledast b_j\big)\otimes
a_j\otimes a_i+[a_j,x\circledast b_i]\otimes b_j\otimes a_i,
\\
Y(2)=&\sum_{i,j}-b_i\otimes \big((a_i\cdot x)\circledast b_j\big)\otimes  a_j
+b_j\otimes \big(a_j\cdot (x\circledast b_i)\big)\otimes  a_i+a_j\otimes \big(b_j\lhd (x\circledast b_i )\big)\otimes a_i,
\\
Y(3)=&\sum_{i,j}b_i\otimes  b_j\otimes a_j\cdot (a_i\cdot x)
-b_j\otimes (a_j\cdot b_i)\otimes (a_i\cdot x)+(b_i\circledast b_j)\otimes  a_j\otimes (a_i\cdot x)
\\&-[a_j,b_i]\otimes b_j\otimes (a_i\cdot x)-a_j\otimes (b_j\lhd b_i )\otimes (a_i\cdot x).
\end{align*}
By Eq.~(\ref{Pp3}), we obtain
\begin{align*}
Y(1)=\big(L_{\circledast}(x)\otimes I\otimes I\big)\big(r_{21}\circledast r_{32}-r_{32}\cdot r_{31}+r_{12}\rhd r_{31}\big)
-\sum_{i}\big(L_{\circledast}(x \circledast b_i)\otimes I\otimes I\big)\big( (r+\tau(r))\otimes a_i\big).
\end{align*}
Interchanging the indices $i$ and $j$ in the first
term of $Y(2)$ and using
Eqs.~\eqref{Pp4}-\eqref{Pp5}, we obtain
\begin{align*}
Y(2)&=\sum_{i,j}b_j\otimes\big(a_j\cdot(x\circledast b_i)-(a_j\cdot x)\circledast b_i\big)\otimes a_i+\sum_{i,j}a_j\otimes
\big(b_j\lhd(x\circledast b_i)\big)\otimes a_i\\
=&\sum_{i,j}b_j\otimes\big(a_j\lhd(x\circledast b_i)\big)\otimes a_i+\sum_{i,j}a_j\otimes\big(b_j\lhd(x\circledast b_i)\big)\otimes a_i\\
=&\sum_i\big(I\otimes R_{\lhd}(x\circledast b_i)\otimes I\big)\big((r+\tau(r))\otimes a_i\big).
\end{align*}
and it is clear that
\begin{align*}
Y(3)=
\big(I\otimes I\otimes R_{\cdot}(x)\big)\big(r_{32}\cdot r_{31}-r_{21}\cdot  r_{32}+r_{31}\circledast r_{21}-
 [r_{12}, r_{31}]-r_{12}\lhd r_{32}\big).
\end{align*}
Hence, $(\delta_{\cdot}\otimes I)\delta_{\rhd}=(I\otimes\delta_{\rhd})\delta_{\rhd}$ holds if and only if Eq.~\eqref{CB7} holds.
An analogous argument proves the remaining part.
\end{proof}
 
\begin{thm} \label{Y1} Let $(A,\rhd,\lhd)$ be a pre-perm algebra.
Assume that $\delta_{\rhd},\delta_{\lhd}$ are defined by Eqs.~\eqref{CB1}-\eqref{CB2}. 
Then $(A,\rhd,\lhd,\delta_{\rhd},\delta_{\lhd})$
 is a pre-perm bialgebra if and only if Eqs.~\eqref{CB3}-\eqref{CB11} hold.\end{thm}
\begin{proof} This follows from Definition \ref{DB2} and Proposition \ref{DB4}.\end{proof}

 The compatibility conditions in Eqs.~\eqref{CB3}-\eqref{CB11} are rather involved. 
 We therefore consider the special case in which $r\in A \otimes A$ is skew-symmetric,
  yielding the following result.
 
\begin{pro} \label{Y2} Assume that $r\in A\otimes A$ is skew-symmetric. Then
\begin{enumerate}
		\item Eqs.~\eqref{B1}-\eqref{B10} hold automatically,
\item  $(\delta_{\cdot}\otimes I)\delta_{\rhd}=(I\otimes\delta_{\rhd})\delta_{\rhd}$ holds if and only if the following equation holds:
\begin{align*}
 \big(I\otimes I\otimes R_{\cdot}(x)\big)P_{1}(r)+\big(L_{\circledast}(x)\otimes I \otimes I\big)P_{2}(r)
 =0.
 \end{align*}
\item $( \delta_{\cdot}\otimes I)\delta_{\rhd}=(\tau \otimes I)(I\otimes\delta_{\rhd})\delta_{\rhd}$ holds if and only if the following equation holds:
\begin{align*}
\big (I\otimes I\otimes R_{\cdot}(x)-I \otimes L_{\circledast}(x)\otimes  I\big)P_{1}(r) =0.
 \end{align*}
 \item $(I\otimes \delta_{\cdot})\delta_{\lhd}=(\delta_{\lhd}\otimes I)\delta_{\lhd}$ holds if and only if the following equation holds:
\begin{align*}
\big(I\otimes I\otimes R_{\lhd}(x)\big)P_{4}(r)-\big(\mathrm{ad}(x)\otimes  I\otimes  I\big)P_{3}(r)=0.\end{align*}
 \item $(I\otimes \delta_{\cdot})\delta_{\lhd}=(\tau\otimes I)(I\otimes\delta_{\lhd})\delta_{\rhd}$ holds if and only if the following equation holds:
\begin{align*}
\big(I \otimes L_{\circledast}(x)\otimes  I\big)P_{4}(r)-\big(\mathrm{ad}(x)\otimes  I\otimes  I\big)P_{3}(r)
=0.\end{align*}
 \item $(\tau\otimes I)(\delta_{\rhd} \otimes I)\delta_{\lhd}=(\tau\otimes I)(I\otimes\delta_{\lhd})\delta_{\rhd}$ holds if 
 and only if the following equation holds:
\begin{align*}
\big (I \otimes L_{\circledast}(x)\otimes  I\big)P_{4}(r)-\big(I\otimes I\otimes R_{\lhd}(x)\big)P_{3}(r)
 =0,\end{align*}
\end{enumerate}
where \begin{align*}&
P_{1}(r)=r_{13}\cdot r_{23}-r_{12}\rhd r_{23}+r_{12}\circledast r_{13},\ \ \
P_{2}(r)=r_{12}\circledast r_{23}-r_{23}\cdot r_{13}-r_{12}\rhd r_{13},\\&
P_{3}(r)=r_{23}\circledast r_{12}-r_{12}\cdot r_{13}-r_{23}\rhd r_{13},\ \ \
P_{4}(r) =[r_{13}, r_{12}]-r_{13}\lhd r_{23}-r_{12}\lhd r_{23}.
\end{align*}
\end{pro}

The following statement is clear.

\begin{rmk}  Assume that $\sigma_{12},\sigma_{13}:A\otimes A\otimes A\longrightarrow A\otimes A\otimes A$
are maps defined respectively by
\begin{align*}&\sigma_{12}(x\otimes y\otimes z)=y\otimes x\otimes z, \ \ \ \sigma_{13}(x\otimes y\otimes z)=z\otimes y\otimes x,~~\forall~x,y,z\in A.
 \end{align*}
If $r$ is skew-symmetric, then
\begin{align*}P_{2}(r)=-\sigma_{12}P_{1}(r),\ \ \  P_{3}(r)=\sigma_{13}P_{2}(r), \ \ \ 
P_{4}(r)=\sigma_{13}(P_{1}(r)+P_{2}(r)).\end{align*}
\end{rmk}

\begin{defi} Let $(A,\rhd,\lhd)$ be a pre-perm algebra and
$r\in A\otimes A$. The following equation
\begin{equation} \label{YE1}P(r)=r_{13}\cdot r_{23}-r_{12}\rhd r_{23}+r_{12}\circledast r_{13}=0\end{equation}
is called the {\bf pre-perm Yang-Baxter equation} in $(A,\rhd,\lhd)$  or {\bf PP-YBE} in short.
\end{defi}

\begin{cor} \label{Y3} If $r$ is a skew-symmetric solution of the PP-YBE $P(r)=0$, then
$ P_{2}(r)=P_{3}(r)= P_{4}(r)=0.$
\end{cor}

\begin{thm} \label{BY}
Let $\delta_{\rhd, r},\delta_{\lhd, r}$ be linear maps given by Eqs.~\eqref{CB1}-\eqref{CB2} respectively, where
$r\in A\otimes A$ is skew-symmetric.
Then $(A,\rhd,\lhd,\delta_{\rhd, r},\delta_{\lhd, r})$ is a pre-perm bialgebra if
$r$ is a solution of the PP-YBE.
\end{thm}
\begin{proof}
The conclusion follows directly from Theorem~\ref{Y1},~Proposition~\ref{Y2} and
Corollary~\ref{Y3}.
\end{proof}

 \begin{ex} \label{Ep2} Let $A$ be the pre-perm algebra given in Example~\ref{Ep1}. Then 
 $r=\varepsilon_3\otimes \varepsilon_2-\varepsilon_2\otimes \varepsilon_3$ is a skew-symmetric solution of $P(r)=0$.
\end{ex}

\subsection{$\mathcal O$-operators and the pre-perm Yang-Baxter equation }
For a vector space $A$, the isomorphism $A\otimes A\simeq \mathrm{Hom} (A^{*},A)$ identifies an element $r\in A\otimes A$ with a map
$T_{r}:A^{*}\longrightarrow A$. Explicitly,
\begin{equation} \label{YE2} T_{r}:A^{*}\longrightarrow A,\ \ \  \langle T_{r}(\zeta),\eta\rangle=\langle r,\zeta\otimes\eta\rangle,
\ \ \ \forall~\zeta,\eta\in A^{*}.\end{equation}
It is clear that $T_{r}^{*}=T_{\tau(r)},~T_{r+\tau(r)}^{*}=T_{r+\tau(r)}$. If $T_{r}$ is bijective, we say that $r$ is \textbf{non-degenerate}.

\begin{pro} \label{Y4} Let $(A,\rhd,\lhd)$ be a pre-perm algebra and
$r=\sum_{i}a_i\otimes b_i\in A\otimes A$. Then the following conclusions hold:
\begin{enumerate}
\item $r$ is a solution of the PP-YBE $P(r)=r_{13}\cdot r_{23}-r_{12}\rhd r_{23}+r_{12}\circledast r_{13}=0$
if and only if
\begin{equation*}T_{r}(\theta)\cdot T_{r}(\zeta)-T_{r}(L_{\rhd}^*(T_{r}(\theta))\zeta)
+T_{r}(L_{\circledast}^*(T_{\tau(r)}(\zeta))\theta)=0.\end{equation*}
\item $r$ is a solution of the equation $P_{2}(r)=r_{12}\circledast r_{23}-r_{23}\cdot r_{13}-r_{12}\rhd r_{13}=0$
if and only if
\begin{equation*} T_{\tau(r)}(\zeta)\rhd T_{\tau(r)}(\eta)
+T_{\tau(r)}(L_{\cdot}^*(T_{r}(\zeta))\eta)-T_{\tau(r)}(R_{\circledast}^*(T_{\tau(r)}(\eta))\zeta)=0.\end{equation*}
\item $r$ is a solution of the equation $P_{2}(r)=r_{12}\circledast r_{23}-r_{23}\cdot r_{13}-r_{12}\rhd r_{13}=0$
if and only if
\begin{equation*}T_{r}(\zeta)\cdot T_{r}(\theta)-
T_{r}(L_{\circledast}^*(T_{r}(\theta))\zeta)+ T_{r}(L_{\rhd}^*(T_{\tau(r)}(\zeta))\theta)=0.\end{equation*}
\item $r$ is a solution of the equation
$P_{3}(r)=r_{23}\circledast r_{12}-r_{12}\cdot r_{13}-r_{23}\rhd r_{13}=0$
if and only if
\begin{equation*}T_{\tau(r)}(\zeta)\cdot T_{\tau(r)}(\eta)-T_{\tau(r)}(L_{\circledast}^*(T_{\tau(r)}(\eta))\zeta)
+T_{\tau(r)}(L_{\rhd}^*(T_{r}(\zeta))\eta)=0.\end{equation*}
\item $r$ is a solution of the equation
$P_{3}(r)=r_{23}\circledast r_{12}-r_{12}\cdot r_{13}-r_{23}\rhd r_{13}=0$
if and only if
\begin{equation*}T_{r}(\zeta)\rhd T_{r}(\theta)-T_{r}(R_{\circledast}^*(T_{r}(\theta))\zeta)
+T_{r}(L_{\cdot}^*(T_{\tau(r)}(\zeta))\theta)
=0.\end{equation*}
for all $\zeta,\eta,\theta\in A^{*}$.
\end{enumerate}
\end{pro}

\begin{proof} According to Eq.~\eqref{YE2}, for all $\zeta,\eta,\theta\in A^{*}$, we have
\begin{align*}\langle\theta\otimes \zeta\otimes \eta,r_{12}\circledast r_{13}\rangle
&=\sum_{i,j}\langle \theta\otimes \zeta\otimes \eta,a_i\circledast a_j\otimes b_i\otimes b_j\rangle
\\&=\sum_{i,j}\langle \theta,a_i\circledast a_j\rangle\langle \zeta,b_i\rangle \langle \eta,b_j\rangle
=\langle T_{\tau(r)}(\zeta)\circledast T_{\tau(r)}(\eta),\theta \rangle
,\\
\langle \theta\otimes \zeta\otimes \eta,r_{13}\cdot r_{23}\rangle
&=\sum_{i,j}\langle \theta\otimes \zeta\otimes \eta,a_i \otimes a_j\otimes (b_i\cdot b_j)\rangle
\\&=\sum_{i,j}\langle \zeta,a_j\rangle \langle \theta,a_i\rangle\langle \eta,b_i\cdot b_j\rangle
=\langle \eta,T_{r}(\theta) \cdot T_{r}(\zeta)\rangle
\\&=\langle R_{\cdot}^{*}(T_{r}(\zeta))\eta, T_{r}(\theta)\rangle
=\langle T_{\tau(r)}(R_{\cdot}^{*}(T_{r}(\zeta))\eta), \theta\rangle,\\
\langle \theta\otimes \zeta\otimes \eta,r_{12}\rhd r_{23}\rangle
 &=\sum_{i,j}\langle \theta\otimes \zeta\otimes \eta,a_i \otimes (b_i\rhd a_j)\otimes b_j\rangle
 \\& =\sum_{i,j}\langle \theta,a_i\rangle\langle \eta,b_j\rangle \langle \zeta,b_i\rhd a_j\rangle
 =\langle \zeta,T_{r}(\theta)\rhd T_{\tau(r)}(\eta)\rangle
  \\&=\langle R_{\rhd}^{*}(T_{\tau(r)}(\eta))\zeta,T_{r}(\theta)\rangle
 =\langle T_{\tau(r)}(R_{\rhd}^{*}(T_{\tau(r)}(\eta))\zeta),\theta\rangle.\end{align*}
 Item (a) is therefore established, and the remaining items can be proved analogously.
\end{proof}

 \begin{defi} Let $(A,\rhd,\lhd)$ be a pre-perm algebra and $(V,l_{\rhd},r_{\rhd},l_{\lhd},r_{\lhd})$ be
 its representation.
  An \textbf{$\mathcal O$-operator} $T$ of $(A,\rhd,\lhd)$ associated to $(V,l_{\rhd},r_{\rhd},l_{\lhd},r_{\lhd})$
   is a linear map $T:V\longrightarrow A$ satisfying
\begin{equation*}T(u)\rhd T(v)=T (l_{\rhd}(T(u))v+r_{\rhd}(T(v))u),\ \ \
T(u)\lhd T(v)=T (l_{\lhd}(T(u))v+r_{\lhd}(T(v))u),~~\forall~u,v\in V.\end{equation*}
\end{defi}

\begin{thm} \label{YE3} Let $(A,\rhd,\lhd)$ be a pre-perm
 algebra and $(A,\cdot)$ be the sub-adjacent perm
 algebra of $(A,\rhd,\lhd)$. Assume that
$r=\sum_{i}a_i\otimes b_i\in A\otimes A$ is skew-symmetric. Then the following conditions are equivalent:
\begin{enumerate}
		\item $r$ is a solution of the PP-YBE in $(A,\rhd,\lhd)$, that is, $P(r)=r_{13}\cdot r_{23}-r_{12}\rhd r_{23}+r_{12}\circledast r_{13}=0$.
\item $T_{r}$ is an $\mathcal O$-operator of $(A, \cdot)$ associated
to $(A^{*},L_{\rhd}^{*},L_{\circledast}^{*})$.
\item $T_{r}$ is an $\mathcal O$-operator of $(A,\rhd,\lhd)$ associated to $(A^{*},L_{\cdot}^*,R_{\circledast}^*,-L_{\lhd}^*,\mathrm{ad}^*)$ .
\end{enumerate}
\end{thm}

\begin{proof} The result follows from Corollary \ref{Y3} with Proposition \ref{Y4}.
\end{proof}

\begin{thm} \label{Bm} Let $(A,\rhd,\lhd)$ be a pre-perm algebra and $(A,\cdot)$ be its sub-adjacent perm algebra.
 Assume that $r\in A\otimes A$
 is skew-symmetric and non-degenerate. Then $r$ is a solution of the PP-YBE in $(A,\rhd,\lhd)$
if and only if the non-degenerate form
$\omega(x,y)=\langle T_r^{-1}(x),y\rangle$ satisfies
\begin{align}
\label{Qr1} \omega(y,x\rhd z)+\omega(x,y\circledast z)- \omega(x\cdot y,z)=0,~~\forall~x,y,z\in A.
\end{align}
\end{thm}

\begin{proof} Since $r\in A\otimes A$
 is non-degenerate, it follows that the map $T_{r}:A^{*}\longrightarrow A$ given by Eq.~(\ref{YE2}) is an isomorphism.
 Define a bilinear form $\omega$ on $A$ by
 \begin{align*}
\omega(x,y)=\langle T_{r}^{-1}(x),y\rangle, \ \ \ \forall~x,~y\in A.
\end{align*}
 Obviously, $\omega$ is non-degenerate. Due to $T_{r}$ being a linear isomorphism, for all $a,b,c\in A^{*}$, there are $x,y,z\in A$ such that
$T_{r}(a)=x, ~T_{r}(b)=y,~T_{r}(c)=z$. By direct calculation,
\begin{align*}
&\omega(y,x\rhd z)+\omega(x,y\circledast z)- \omega(x\cdot y,z)\\=&
\omega(T_{r}(b),T_{r}(a)\rhd T_{r}(c))+\omega(T_{r}(a),T_{r}(b)\circledast T_{r}(c))- \omega(T_{r}(a)\cdot T_{r}(b),T_{r}(c))
\\=&\langle b,T_{r}(a)\rhd T_{r}(c)\rangle+\langle a,T_{r}(b)\circledast T_{r}(c)\rangle- \omega(T_{r}(a)\cdot T_{r}(b),T_{r}(c))
\\=&\langle L_{\rhd}^{*}(T_{r}(a))b,T_{r}(c)\rangle+\langle L_{\circledast}^{*}(T_{r}(b))a, T_{r}(c)\rangle- \omega(T_{r}(a)\cdot T_{r}(b),T_{r}(c))
\\=&\omega (T_{r}(L_{\rhd}^{*}(T_{r}(a))b),T_{r}(c))+\omega (T_{r}(L_{\circledast}^{*}(T_{r}(b))a), T_{r}(c))-\omega(T_{r}(a)\cdot T_{r}(b),T_{r}(c)) .
\end{align*}
Thus, Eq.~(\ref{Qr1}) holds if and only if
\begin{align*}
T_{r}(L_{\rhd}^{*}(T_{r}(a))b+L_{\circledast}^{*}(T_{r}(b))a)=T_{r}(a)\cdot T_{r}(b),
\end{align*}
that is, $T_{r}$ is an $\mathcal O$-operator of $(A,\cdot)$ associated to the representation $(A^{*},L_{\rhd}^*,L_{\circledast}^*)$.
Combining Theorem \ref{YE3}, we deduce that $r$ is a solution of the PP-YBE in $(A,\rhd,\lhd)$ if and only if $\omega$ satisfies
Eq.~(\ref{Qr1}).
\end{proof}

As in the case of Lie algebras~\cite{B0}, we have the following result.

\begin{thm} \label{Yo}
 Let $(A,\rhd,\lhd)$ be a pre-perm algebra. Suppose that $(V,l_{\rhd},r_{\rhd},l_{\lhd},r_{\lhd})$ is 
  a representation of $(A,\rhd,\lhd)$ and 
  $(V^{*},l_{\cdot}^*,r_{\rhd}^*-l_{\lhd}^*,-l_{\lhd}^*,l_{\cdot}^*-r_{\cdot}^*
)$ is the dual representation of $A$ given by Proposition~\ref{Dr}.
Let $\hat{A}=A\ltimes V^{*}$ and
 $T:V\longrightarrow A$ be a linear map which identifies an element in $\hat{A}\otimes \hat{A}$ through
 ($\mathrm{Hom}(V,A)\simeq A\otimes V^{*}\subseteq \hat{A}\otimes \hat{A}$).
  Then $r=T-\tau(T)$ is a skew-symmetric solution
of the PP-YBE in the pre-perm algebra $\hat{A}$ if and only if $T$ is an $\mathcal O$-operator
of $(A,\rhd,\lhd)$ associated to $(V,l_{\rhd},r_{\rhd},l_{\lhd},r_{\lhd})$.
\end{thm}

\begin{ex} \label{Bo} Let $(A,\rhd,\lhd)$ be the pre-perm algebra with a basis $\{\varepsilon_1,\varepsilon_2,\varepsilon_3\}$
defined in Example~\ref{Ep1}. Define
a linear map $T:A\longrightarrow A$ by
\begin{align*}T(\varepsilon_1)=\varepsilon_1,\ \ T(\varepsilon_2)=\varepsilon_2, \ \ T(\varepsilon_3)=\frac{1}{2}\varepsilon_3. \end{align*} 
Direct calculation shows that $T$ is an $\mathcal O$-operator of $(A,\rhd,\lhd)$ associated to the regular representation
$(A,L_{\rhd},R_{\rhd},L_{\lhd},R_{\lhd})$.
Denote the dual basis of $A^{*}$ by $\{\varepsilon_1^{*}, \varepsilon_2^{*}, \varepsilon_3^{*} \}$.
The semi-direct product $A\ltimes A^{*}$ of $(A,\rhd,\lhd)$ by its representation
$(A^{*},L_{\cdot}^*,R_{\rhd}^*-L_{\lhd}^*,-L_{\lhd}^*,L_{\cdot}^*-R_{\cdot}^*)$ is a
pre-perm algebra with the binary operation $(\rhd,\lhd)$ given by~(only non-trivial operations are listed)
   \begin{flalign*}
&\varepsilon_1\rhd \varepsilon_1=\varepsilon_3,\ \ \ \varepsilon_1\lhd \varepsilon_2=\varepsilon_3,
 \ \ \ \varepsilon_1\rhd \varepsilon_{3}^{*}=\varepsilon_{1}^{*}+\varepsilon_{2}^{*}, \ \ \
 \varepsilon_{3}^{*}\rhd \varepsilon_1=\varepsilon_{1}^{*}-\varepsilon_{2}^{*},\\&
 \varepsilon_1\lhd \varepsilon_{3}^{*}=-\varepsilon_{2}^{*},\ \ \ 
 \varepsilon_{3}^{*}\lhd \varepsilon_1=\varepsilon_{2}^{*}, \ \ \
 \varepsilon_{3}^{*}\lhd \varepsilon_2=-\varepsilon_{1}^{*}.
\end{flalign*}
According to Theorem \ref{Yo},
 \begin{align*}r=\sum_{i=1}^{3}\big(T(\varepsilon_i)\otimes \varepsilon_i^{*}-\varepsilon_i^{*}\otimes T(\varepsilon_i)\big)
 \end{align*}
 is a skew-symmetric solution of the PP-YBE in the pre-perm algebra $(A\ltimes A^{*},\rhd,\lhd)$. By Theorem~\ref{BY},
$ (A\ltimes A^{*},\rhd,\lhd,\Delta_{\rhd},\Delta_{\lhd})$ is a pre-perm bialgebra with the linear maps
$\Delta_{\rhd},\Delta_{\lhd}:A\ltimes A^{*}\longrightarrow (A\ltimes A^{*})\otimes (A\ltimes A^{*})$ defined respectively by
 Eqs.~(\ref{CB1})-(\ref{CB2}).
\end{ex}

\subsection{Quasi-triangular pre-perm bialgebras }

In light of Theorem \ref{BY}, a skew-symmetric solution of the PP-YBE yields a
 pre-perm bialgebra. Here, we explore how solutions without skew-symmetry can also induce such bialgebras,
prompting the introduction of quasi-triangular bialgebras.

\begin{defi} \label{In1}
 Let $(A,\rhd,\lhd)$ be a pre-perm algebra and $r\in A\otimes A$. Then $r$ is called {\bf invariant} if
 \begin{align}&\label{Iv1}
(L_{\circledast}(x)\otimes I-I\otimes R_{\cdot}(x))\tau(r)=0,
\\&\label{Iv2}(\mathrm{ad}(x)\otimes I-I\otimes R_{\lhd}(x))r=0.
\end{align}
\end{defi}

 \begin{lem} \label{In2}
 Let $(A,\rhd,\lhd)$ be a pre-perm algebra  and $r\in A\otimes A$. Then $r$ is invariant if and only if
 \begin{align}&\label{Iv3}
L_{\circledast}(x) T_{r}(\eta)=T_{r}(R_{\cdot}^{*}(x)\eta),
\\&\label{Iv4}R_{\lhd}(x) T_{r}(\eta)=T_{r}(\mathrm{ad}^{*}(x)\eta),~~\forall~x\in A,\eta\in A^{*}.
\end{align}
Moreover, Eqs.~(\ref{Iv3})-(\ref{Iv4}) hold if and only if the following equations hold:
\begin{align}&\label{Iv5}
R_{\circledast}^{*} (T_{r}(\zeta))\eta=L_{\cdot}^{*}(T_{\tau(r)}(\eta))\zeta,
\\&\label{Iv6}L_{\lhd}^{*} (T_{r}(\zeta))\eta=-\mathrm{ad}^{*}(T_{\tau(r)}(\eta))\zeta,~~\forall~\zeta,\eta\in A^{*}.
\end{align}
\end{lem}

\begin{proof}
For all $~x\in A,\zeta,\eta\in A^{*}$, we have
\begin{align*}&\langle (I\otimes R_{\cdot}(x)-L_{\circledast}(x)\otimes I)\tau(r),\zeta\otimes \eta\rangle
=\langle r,R_{\cdot}^{*}(x)\eta\otimes \zeta\rangle-\langle r,\eta\otimes L_{\circledast}^{*}(x)\zeta\rangle
\\=&\langle T_{r}(R_{\cdot}^{*}(x)\eta),\zeta\rangle-\langle L_{\circledast}(x)T_{r}(\eta),\zeta\rangle
=\langle T_{r}(R_{\cdot}^{*}(x)\eta)-L_{\circledast}(x)T_{r}(\eta), \zeta\rangle,\end{align*}
which implies that Eq.~(\ref{Iv1})$\Longleftrightarrow$ (\ref{Iv3}). Analogously, Eq.~(\ref{Iv2})$\Longleftrightarrow$ (\ref{Iv4}),
Eq.~(\ref{Iv3})$\Longleftrightarrow$ (\ref{Iv5}), Eq.~(\ref{Iv4})$\Longleftrightarrow$ (\ref{Iv6}).
\end{proof}

\begin{pro} \label{In3}
 Let $(A,\rhd,\lhd)$ be a pre-perm algebra and $r\in A\otimes A$. Then the following
 conditions are equivalent:
  \begin{enumerate}
\item $r+\tau(r)$ is invariant.
\item The following equations hold:
\begin{align}&\label{Iv7}
L_{\circledast}(x) T_{r+\tau(r)}(\eta)=T_{r+\tau(r)}(R_{\cdot}^{*}(x)\eta),\ \ \
R_{\lhd}(x) T_{r+\tau(r)}(\eta)=T_{r+\tau(r)}(\mathrm{ad}^{*}(x)\eta).\end{align}
\item The following equations hold:
\begin{align}&\label{Iv8}
R_{\circledast}^{*} (T_{r+\tau(r)}(\zeta))\eta=L_{\cdot}^{*}(T_{r+\tau(r)}(\eta))\zeta,
\ \ \ L_{\lhd}^{*} (T_{r+\tau(r)}(\zeta))\eta=-\mathrm{ad}^{*}(T_{r+\tau(r)}(\eta))\zeta.\end{align}
\end{enumerate}
for all $x\in A,~\zeta,\eta\in A^{*}$.
 \end{pro}
 \begin{proof} The claim is a direct consequence of Lemma \ref{In2}.
\end{proof}
By Eqs.~(\ref{Iv7})-(\ref{Iv8}), we get for all~$x\in A,~\zeta,\eta\in A^{*}$,
\begin{align}&\label{Iv9}L_{\rhd}(x) T_{r+\tau(r)}(\zeta)=T_{r+\tau(r)}(L_{\cdot}^{*}(x)\zeta),\ \ \
R_{\rhd}(x) T_{r+\tau(r)}(\zeta)=T_{r+\tau(r)}(R_{\circledast}^{*}(x)\zeta),
\\&\label{Iv10}R_{\rhd}^{*} (T_{r+\tau(r)}(\zeta))\eta=R_{\cdot}^{*}(T_{r+\tau(r)}(\eta))\zeta, \ \ \
L_{\rhd}^{*} (T_{r+\tau(r)}(\zeta))\eta=L_{\circledast}^{*}(T_{r+\tau(r)}(\eta))\zeta.
\end{align}

\begin{thm}\label{YLD} Let $(A,\rhd,\lhd)$ be a pre-perm algebra
and $r=\sum_{i}a_i\otimes b_i\in A\otimes A$.
Assume that $r+\tau(r)$ is invariant. Then the following conditions are equivalent:
\begin{enumerate}
		\item $r$ is a solution of the PP-YBE $P(r)=0$.
\item $r$ is a solution of the equation $P_2(r)=0$.
\item $r$ is a solution of the equation $P_3(r)=0$.
\item $r$ is a solution of the equation $P(\tau(r))=0$.
\end{enumerate}
where the notations $P_i(r)~(i=2,3)$ are as defined in Proposition~\ref{Y4}.
\end{thm}

\begin{proof}
Since $r+\tau(r)$ is invariant, it follows that 
\begin{align*}&\big(I\otimes R_{\circledast}(x)-R_{\rhd}(x)\otimes I\big)\big(r+\tau(r)\big)=0,\\&
\big(I\otimes L_{\circledast}(x)-R_{\cdot}(x)\otimes I\big)\big(r+\tau(r)\big)=0.\end{align*}
Note that
\begin{align*}
P_{2}(r)=&r_{12}\circledast r_{23}-r_{23}\cdot r_{13}-r_{12}\rhd r_{13}
\\=&-\sigma_{12}P(r)+(r_{12}+r_{21})\circledast r_{23}-(r_{12}+r_{21})\rhd r_{13}
\\=&-\sigma_{12}P(r)+\sum_{i}\big(I\otimes R_{\circledast}(a_i)-R_{\rhd}(a_i)\otimes I\big)\big(r+\tau(r)\big)\otimes b_i,
\\
P_{3}(r) =&r_{23}\circledast r_{12}-r_{12}\cdot r_{13}-r_{23}\rhd r_{13}
\\=&-\sigma_{123}P(r)+ r_{23}\circledast(r_{12}+r_{21})-r_{23}\rhd(r_{13}+r_{31})+r_{21}\cdot(r_{13}+r_{31})-(r_{12}+r_{21})\cdot r_{13}
\\=&-\sigma_{123}P(r)+\sum_{i}\big(I\otimes L_{\circledast}(a_i)-R_{\cdot}(a_i)\otimes I\big)\big(r+\tau(r)\big)\otimes b_i
\\&-\sum_{i}\big(I\otimes I\otimes L_{\rhd}(b_i)-L_{\cdot}(b_i)\otimes I\otimes I\big)(\tau\otimes I)\big(a_i\otimes (r+\tau(r))\big),
\\P(\tau(r))=&r_{31}\cdot r_{32}-r_{21}\rhd r_{32}+r_{21}\circledast r_{31}
\\=&-\sigma_{132}P_{3}(r)+(r_{12}+r_{21})\circledast r_{31}-(r_{12}+r_{21})\rhd r_{32}
\\=&-\sigma_{132}P_{3}(r)+\sum_{i}\big(R_{\circledast}(b_i)\otimes I-I\otimes R_{\rhd}(b_i)\big)\big(r+\tau(r)\big)\otimes a_i
\end{align*}
Thus, if $r+\tau(r)$ is invariant, then
Item (a) $\Longleftrightarrow$ Item (b) $\Longleftrightarrow$ Item (c) $\Longleftrightarrow$ Item (d).
\end{proof}

\begin{pro} \label{Da1}
Let $(A,\rhd,\lhd,\delta_{\rhd, r},\delta_{\lhd, r})$ be a pre-perm bialgebra and $r\in A\otimes A$,
where the comultiplications
$\delta_{\rhd, r},\delta_{\lhd, r}$ are given by Eqs.~(\ref{CB1})-(\ref{CB2}).
 Then the pre-perm algebra structure $(\rhd_r,\lhd_r)$ on $A^{*}$ is
given by
\begin{align}&\label{CE1}\zeta\rhd_{r}\eta=R_{\circledast}^{*}(T_{r}(\eta))\zeta-L_{\cdot}^{*}(T_{\tau(r)}(\zeta))\eta,
\\&\label{CE2}\zeta\lhd_{r}\eta=-L_{\lhd}^{*}(T_{r}(\zeta))\eta-\mathrm{ad}^{*}(T_{\tau(r)}(\eta))\zeta,
\end{align}

\end{pro}
\begin{proof} For all $\zeta,\eta\in A^{*}$ and $x\in A$,
\begin{align*}\langle \zeta\rhd_{r}\eta,x\rangle
&=\langle \zeta\otimes\eta,\delta_{\rhd,r}(x)\rangle
=\langle \zeta\otimes\eta,(L_{\circledast}(x)\otimes I-I\otimes R_{\cdot}(x))\tau(r)
\rangle
\\&=\langle L_{\circledast}^{*}(x)\zeta\otimes\eta, \tau(r)\rangle-\langle \zeta\otimes R_{\cdot}^{*}(x)\eta,\tau(r)\rangle
\\&=\langle x\circledast T_{r}(\eta),\zeta\rangle-\langle T_{\tau(r)}(\zeta)\cdot x,\eta\rangle
\\&=\langle R_{\circledast}^{*}(T_{r}(\eta))\zeta-L_{\cdot}^{*}(T_{\tau(r)}(\zeta))\eta,x\rangle.
\end{align*}
It yields that Eq.~(\ref{CE1}) holds. Similarly, Eq.~(\ref{CE2}) follows.
\end{proof}

\begin{thm} \label{PPB} Let $(A,\rhd,\lhd)$ be a pre-perm algebra and $r=\sum_{i}a_i\otimes b_i\in A\otimes A$.
 Assume that
$\delta_{\rhd, r},\delta_{\lhd, r}$ are given by Eqs.~(\ref{CB1})-(\ref{CB2}). If $r$ is a solution of the
PP-YBE in $(A,\rhd,\lhd)$ and $r+\tau(r)$ is invariant,
then $(A,\rhd,\lhd,\delta_{\rhd, r},\delta_{\lhd, r})$ is a pre-perm bialgebra.
\end{thm}
\begin{proof}
Since $r$ is a solution of the
PP-YBE $P(r)=0$ in $(A,\rhd,\lhd)$ and $r+\tau(r)$ is invariant, it follows that
\begin{align*}&
 (r_{21}\circledast r_{32}-r_{32}\cdot r_{31}+r_{12}\rhd r_{31})
 \\=&-\sigma_{12}P(r)+r_{21}\circledast (r_{32}+r_{23})- (r_{32}+r_{23})\cdot r_{31}
 +r_{23}\cdot(r_{13}+r_{31})\\&-r_{21}\rhd (r_{13}+r_{31})+(r_{12}+r_{21})\rhd r_{31}
 \\=&\sum_{i} b_i\otimes \big(L_{\circledast}(a_i)\otimes I-I\otimes R_{\cdot}(a_i)\big)\big(r+\tau(r)\big)+
 \big(I\otimes I \otimes L_{\cdot}(b_i)-L_{\rhd}(b_i)\otimes I \otimes I\big)(\tau\otimes I)\big(a_i\otimes (r+\tau(r))\big)\\&
 +\big(R_{\rhd}(b_i)\otimes I\big) \big(r+\tau(r)\big)\otimes a_i
  \\=&\sum_{i}\big(R_{\rhd}(b_i)\otimes I\big) \big(r+\tau(r)\big)\otimes a_i,
\\&
r_{31}\cdot r_{32}-r_{21}\cdot  r_{32}+r_{31}\circledast r_{21}- [r_{12}, r_{31}]-r_{12}\lhd r_{32}
\\=&-P(r)+(r_{13}+r_{31})\cdot r_{32}-r_{13}\cdot(r_{32}+r_{23})+r_{12}\rhd (r_{32}+r_{23})
\\&+r_{31}\circledast (r_{12}+r_{21})-r_{12}\circledast (r_{13}+r_{31})-(r_{12}+r_{21})\cdot r_{32}
\\=&\sum_{i}  \big(L_{\circledast}(b_i)\otimes I \otimes I-I \otimes R_{\cdot}(b_i) \otimes I \big) \big((r+\tau(r))\otimes a_i\big)
- \big(L_{\circledast}(a_i)\otimes I \otimes I\\&-I \otimes I\otimes R_{\cdot}(a_i) \big)(\tau\otimes I)\big(b_i\otimes (r+\tau(r))\big)
+ \big(I\otimes L_{\rhd}(b_i) \otimes I- I\otimes I\otimes L_{\cdot}(b_i) \big)\big(a_i\otimes (r+\tau(r))\big)\\=&0,
 \end{align*}
 and
\begin{align*}&
  \big(I\otimes R_{\lhd}(x\circledast b_i) \otimes I-L_{\circledast}(x\circledast b_i)\otimes I \otimes I \big)
 \big((r+\tau(r))\otimes a_i\big)
\\=&- \big(R_{\circledast}(x\circledast b_i)\otimes I \otimes I \big)
 \big((r+\tau(r))\otimes a_i\big).
 \end{align*}
Combining Eqs.~(\ref{R1}), ~(\ref{R3}) and ~(\ref{R5}),
\begin{align*}& \big(I\otimes I\otimes R_{\cdot}(x) \big) \big(r_{31}\cdot r_{32}-r_{21}\cdot  r_{32}+r_{31}\circledast r_{21}-
 [r_{12}, r_{31}]-r_{12}\lhd r_{32} \big)\\&+\sum_{i}
\big(I\otimes R_{\lhd}(x\circledast b_i) \otimes I-L_{\circledast}(x\circledast b_i)\otimes I \otimes I \big)
 \big((r+\tau(r))\otimes a_i\big)
\\& + \big(L_{\circledast}(x)\otimes I \otimes I \big) \big(r_{21}\circledast r_{32}-r_{32}\cdot r_{31}+r_{12}\rhd r_{31} \big)
\\=& \sum_{i}\big(L_{\circledast}(x)R_{\rhd}( b_i)\otimes I \otimes I-R_{\circledast}(x\circledast b_i)\otimes I \otimes I \big)
 \big((r+\tau(r))\otimes a_i\big)\\=&0,
 \end{align*}
that is, Eq.~(\ref{CB7}) holds. Analogously, Eqs.~\eqref{CB8}-\eqref{CB11} hold.
Moreover, by the invariance of $r+\tau(r)$ and Eqs.~\eqref{Pp1}-\eqref{Pp2}, one obtains
Eqs.~\eqref{CB3}-\eqref{CB06}. The conclusion then follows from Theorem~\ref{Y1}.
\end{proof}

\begin{defi} \label{Qt1}
 Let $(A,\rhd,\lhd)$ be a pre-perm algebra and $r\in A\otimes A$. If $r$ is a solution of the PP-YBE in $(A,\rhd,\lhd)$
 and $r+\tau(r)$ is invariant, then the pre-perm
  bialgebra $(A,\rhd,\lhd,\delta_{\rhd, r},\delta_{\lhd, r})$ induced by $r$ is called a {\bf quasi-triangular} pre-perm
 bialgebra. In particular, $(A,\rhd,\lhd,\delta_{\rhd, r},\delta_{\lhd, r})$ 
is called a {\bf triangular} pre-perm bialgebra if $r$ is skew-symmetric, where $\delta_{\rhd, r}$ and $\delta_{\lhd, r}$
are given by Eqs.~(\ref{CB1})-(\ref{CB2}) respectively.
\end{defi}

\begin{pro}\label{Ym}
Let $(A,\rhd,\lhd,\omega)$ be a finite-dimensional quadratic pre-perm
algebra. Let $c_\omega=\sum_i d_i\otimes d^i$, where $\{d_i\}$ and
$\{d^i\}$ are dual bases with respect to $\omega$. Let $R\in\hbox{End}(A)$ and set $r_R=(I\otimes R)c_\omega$. By non-degeneracy
of $\omega$, there is a unique linear map $R^\dagger\in\hbox{End}(A)$ such that
$\omega(Rx,y)=\omega(x,R^\dagger y)$ for all $x,y\in A.$
We call $R^\dagger$ the adjoint of $R$ with respect to $\omega$.
Then $c_\omega$ is invariant and
\begin{equation*}
 r_R+\tau(r_R)=c_\omega\quad\Longleftrightarrow\quad R+R^\dagger=I.
\end{equation*}
Under this condition, $r_R$ is a solution of the PP-YBE if and only if $R$ is
a Rota--Baxter operator of weight $-1$ on the perm algebra $(A,\cdot)$, that is, for all $x,y\in A$,
\begin{equation*}
 Rx\cdot Ry=R(Rx\cdot y+x\cdot Ry-x\cdot y).
\end{equation*}
\end{pro}

\begin{proof}
Non-degeneracy yields the isomorphism $f:A\to A^*$,
$x\mapsto f_x=\omega(x,-)$. By Eq.~\eqref{YE2}, the assignment
$t\mapsto\Phi_t=T_t f$ is injective. For $t=\sum_i a_i\otimes b_i$,
$\Phi_t(x)=\sum_i\omega(x,a_i)b_i$. Thus, for any $S\in\hbox{End}(A)$, we have
\begin{equation*}
 \Phi_{(S\otimes I)t}=\Phi_t S^\dagger,\quad
 \Phi_{(I\otimes S)t}=S\Phi_t,\quad
 \Phi_{\tau(t)}=\Phi_t^\dagger,
\end{equation*}
where the last identity follows from
$\omega(\Phi_{\tau(t)}x,y)=\omega(x,\Phi_t y)$.
The dual basis expansion $x=\sum_i\omega(x,d_i)d^i$ gives
$\Phi_{c_\omega}=I$. Hence $c_\omega$ is independent of the dual
bases and $\tau(c_\omega)=c_\omega$. Since $\Phi_{r_R}=R$ and
$\Phi_{\tau(r_R)}=R^\dagger$, we have
\begin{equation*}
 \Phi_{r_R+\tau(r_R)-c_\omega}=R+R^\dagger-I.
\end{equation*}
Therefore, by the injectivity of $t\mapsto\Phi_t$,
\begin{equation*}
 r_R+\tau(r_R)=c_\omega\quad\Longleftrightarrow\quad R+R^\dagger=I.
\end{equation*}
For $S,T\in\operatorname{End}(A)$,
$\Phi_{(S\otimes I-I\otimes T)c_\omega}=S^\dagger-T$. Therefore
\begin{equation*}
 (S\otimes I-I\otimes T)c_\omega=0\quad\Longleftrightarrow\quad S^\dagger=T.
\end{equation*}
By Eq.~\eqref{C2} and symmetry,
\begin{align*}
 \omega(a\circledast b,c)
 &=\omega(b,a\cdot c)-\omega(b,a\cdot c-c\cdot a)=\omega(b,c\cdot a),\\
 \omega([a,b],c)&=\omega(c\lhd a,b)=\omega(b,c\lhd a),
\end{align*}
which implies that $L_{\circledast}(a)^\dagger=R_\cdot(a)$ and
$\mathrm{ad}(a)^\dagger=R_\lhd(a)$. Thus, 
 $c_\omega$ is invariant.

Now put $Q=R^\dagger=I-R$. We have
$T_{r_R}f_x=Rx$ and $T_{\tau(r_R)}f_y=Qy$.
By Eq.~\eqref{C2} and the identity
$L_{\circledast}(a)^\dagger=R_{\cdot}(a)$, we have
\begin{equation*}
 L_\rhd^*(Rx)f_y=f_{Rx\cdot y},\qquad
 L_{\circledast}^*(Qy)f_x=f_{x\cdot Qy}.
\end{equation*}
Applying Proposition~\ref{Y4} Item (a) with $\theta=f_x$ and $\zeta=f_y$
shows that $P(r_R)=0$ is equivalent to
\begin{equation*}
 Rx\cdot Ry=R(Rx\cdot y-x\cdot Qy)
           =R(Rx\cdot y+x\cdot Ry-x\cdot y)
\end{equation*}
for all $x,y$, since $f$ is surjective.
\end{proof}

\begin{cor}
Let $(D,U,V,\omega)$ be a finite-dimensional Manin triple of
pre-perm algebras, and let $\{u_i\}$ and $\{v_i\}$ be bases of
$U$ and $V$, respectively, dual with respect to $\omega$.
Then $ r=\sum_i u_i\otimes v_i$
is independent of the choice of dual bases and $r$ is a solution of the PP-YBE
in $D$. Moreover, $r+\tau(r)=c_\omega$ is invariant and
non-degenerate.
\end{cor}

\begin{proof}
Since $D=U\oplus V$ and both summands are isotropic, the
non-degeneracy of $\omega$ gives a non-degenerate pairing between
$U$ and $V$. Let $R$ be the projection onto $V$ along $U$.
For $x=x_U+x_V$ and $y=y_U+y_V$, isotropy gives
\[
 \omega(Rx,y)=\omega(x_V,y_U)=\omega(x,(I-R)y).
\]
Hence $R^\dagger=I-R$. Since $U$ and $V$ are subalgebras of
the underlying perm algebra, we have
\begin{align*}
 R\bigl(Rx\cdot y+x\cdot Ry-x\cdot y\bigr)
 =R(x_V\cdot y_V-x_U\cdot y_U)=x_V\cdot y_V=Rx\cdot Ry.
\end{align*}
Thus $R$ is a Rota-Baxter operator of weight $-1$.

Since $U$ and $V$ are isotropic and $\omega(u_i,v_j)=\delta_{ij}$,
the ordered bases $(u_1,\ldots,u_n,v_1,\ldots,v_n)$ and
$(v_1,\ldots,v_n,u_1,\ldots,u_n)$ of $D$ are dual. Hence
\begin{align*}
 c_\omega=\sum_i(u_i\otimes v_i+v_i\otimes u_i),
 \qquad
 (I\otimes R)c_\omega=\sum_i u_i\otimes v_i=r.
\end{align*}
This expression for $r$ is independent of the choice of dual bases.
By Proposition~\ref{Ym}, $P(r)=0$ and
$r+\tau(r)=c_\omega$ is invariant. Define the isomorphism $f:D\to D^*$ by
$f(x)=f_x=\omega(x,-)$. Then
\begin{align*}
 T_{c_\omega}(f_x)
 =\sum_i\bigl(\omega(x,u_i)v_i+\omega(x,v_i)u_i\bigr)=x.
\end{align*}
Thus $T_{c_\omega}=f^{-1}$, so $c_\omega$ is non-degenerate.
\end{proof}

\begin{pro} \label{Qt2} Assume that $(A,\rhd,\lhd,\delta_{\rhd, r},\delta_{\lhd, r})$ is a quasi-triangular
pre-perm bialgebra. Then $(A, \rhd,\lhd,\delta_{\rhd,\tau(r)}, \delta_{\lhd,\tau(r)})$
 is also a quasi-triangular
pre-perm bialgebra.\end{pro}

\begin{proof}
It follows from Definition~\ref{Qt1} and Theorem~\ref{YLD}.
\end{proof}

\begin{thm}\label{QB0}  Let $(A,\rhd,\lhd)$ be a pre-perm algebra and
$r\in A\otimes A$. Suppose that $r+\tau(r)$ is invariant. Define the products on $A^*$ by
Eqs.~\eqref{CE1} and ~\eqref{CE2} and $\cdot_r=\rhd_r+\lhd_r$.
Then the following conditions are equivalent:
 \begin{enumerate}
\item $r$ is a solution of the PP-YBE in $(A,\rhd,\lhd)$ such that $(A,\rhd,\lhd,\delta_{\rhd, r},\delta_{\lhd, r})$  is
 a quasi-triangular pre-perm bialgebra.
 \item $(A^{*},\cdot_r)$ is a perm algebra and 
$T_{r},-T_{\tau(r)}$ both are perm algebra
 homomorphisms from $(A^{*},\cdot_r)$ to $(A,\cdot)$.
 \item $(A^{*},\rhd_r,\lhd_r)$ is a pre-perm algebra and 
$T_{r},-T_{\tau(r)}$ both are pre-perm algebra
 homomorphisms from $(A^{*},\rhd_r,\lhd_r)$ to $(A,\rhd,\lhd)$.
 \end{enumerate}
\end{thm}
\begin{proof} The invariance of $r + \tau(r)$
implies that Eqs.~\eqref{Iv8}-\eqref{Iv10} are satisfied.
Then, from Eqs.~(\ref{CE1})-(\ref{CE2}) and (\ref{Iv8}), we derive
\begin{align*}\zeta\rhd_{r}\eta &=R_{\circledast}^{*}(T_{r}(\eta))\zeta-L_{\cdot}^{*}(T_{\tau(r)}(\zeta))\eta
\\&= R_{\circledast}^{*}(T_{r+\tau(r)}(\eta))\zeta-L_{\cdot}^{*}(T_{\tau(r)+r}(\zeta))\eta 
-R_{\circledast}^{*}(T_{\tau(r)}(\eta))\zeta+L_{\cdot}^{*}(T_{r}(\zeta))\eta
\\&=L_{\cdot}^{*}(T_{r}(\zeta))\eta-R_{\circledast}^{*}(T_{\tau(r)}(\eta))\zeta,
\\\zeta\lhd_{r}\eta &=-L_{\lhd}^{*}(T_{r}(\zeta))\eta-\mathrm{ad}^{*}(T_{\tau(r)}(\eta))\zeta,
\\&=-L_{\lhd}^{*}(T_{r+\tau(r)}(\zeta))\eta-\mathrm{ad}^{*}(T_{\tau(r)+r}(\eta))\zeta
+L_{\lhd}^{*}(T_{\tau(r)}(\zeta))\eta+\mathrm{ad}^{*}(T_{r}(\eta))\zeta
\\&=L_{\lhd}^{*}(T_{\tau(r)}(\zeta))\eta+\mathrm{ad}^{*}(T_{r}(\eta))\zeta,
\end{align*}
which implies that
\begin{align*}
\zeta\cdot_{r}\eta
&=\zeta\rhd_{r}\eta+\zeta\lhd_{r}\eta
=L_{\rhd}^{*}(T_{r}(\zeta))\eta
-L_{\circledast}^{*}(T_{\tau(r)}(\eta))\zeta\\
&=L_{\circledast}^{*}(T_{r}(\eta))\zeta
-L_{\rhd}^{*}(T_{\tau(r)}(\zeta))\eta.
\end{align*}
By Item (a) and Item (d) of Proposition~\ref{Y4} and Theorem ~\ref{YLD}, Item (a) $\Longleftrightarrow$ Item (b).
By Items (b)-(e) of Proposition~\ref{Y4} and Theorem ~\ref{YLD}, Item (a) $\Longleftrightarrow$ Item (c).

The proof is completed.
\end{proof}

\begin{cor} \label{QB} Let $(A,\rhd,\lhd,\delta_{\rhd, r},\delta_{\lhd, r})$ be a quasi-triangular pre-perm  bialgebra.
 Then \begin{enumerate}
\item Both $T_{r}$ and $-T_{\tau(r)}$ are perm algebra
 homomorphisms from $(A^{*},\cdot_r)$ to $(A,\cdot)$.
 \item Both $T_{r}$ and $-T_{\tau(r)}$ are pre-perm algebra
 homomorphisms from $(A^{*},\rhd_r,\lhd_r)$ to $(A,\rhd,\lhd)$.
 \end{enumerate}
\end{cor}

\begin{proof}
It follows by Theorem \ref{QB0} and Definition \ref{Qt1}.
\end{proof}


\subsection{Polarization and depolarization of pre-perm bialgebras}
Assume that $\operatorname{char}\mathbb K\ne 2$ and that $A$ is
finite-dimensional. For a bilinear map $M$, write
$M^{\mathrm{op}}(a,b)=M(b,a)$. We polarize the products as in
Subsection~\ref{sec:PP-deformations} and the comultiplications using
the tensor flip. This gives
\begin{equation}\label{Pob1}
\begin{aligned}
 S&=\tfrac12(\rhd+\lhd^{\mathrm{op}}),&
 D&=\tfrac12(\rhd-\lhd^{\mathrm{op}}),\\
 \delta_S&=\tfrac12(\delta_\rhd+\tau\delta_\lhd),&
 \delta_D&=\tfrac12(\delta_\rhd-\tau\delta_\lhd).
\end{aligned}
\end{equation}
The depolarization formulas are
\begin{equation}\label{Pob2}
\begin{aligned}
 \rhd&=S+D,& \lhd&=(S-D)^{\mathrm{op}},\\
 \delta_\rhd&=\delta_S+\delta_D,&
 \delta_\lhd&=\tau(\delta_S-\delta_D).
\end{aligned}
\end{equation}
We call $(A,S,D,\delta_S,\delta_D)$ a polarized pre-perm bialgebra
when the depolarized operations in Eq.~\eqref{Pob2}
satisfy Eqs.~\eqref{Pp1}-\eqref{Pp2} and \eqref{Ca1}-\eqref{B10}.

\begin{pro}\label{prop:PP-bialgebra-pol}
Polarization and depolarization are inverse changes of coordinates
between pre-perm bialgebras and polarized pre-perm bialgebras. For
the pre-perm algebra on $A^*$ induced by $(\delta_\rhd,\delta_\lhd)$,
the polarized products are $S_{A^*}=\delta_S^*$ and
$D_{A^*}=\delta_D^*$.
\end{pro}

\begin{proof}
The formulas are mutually inverse because $\tau^2=I$ and
$(M^{\mathrm{op}})^{\mathrm{op}}=M$. For $\alpha,\beta\in A^*$
and $a\in A$, we have
\[
 \langle\tau\delta_\lhd(a),\alpha\otimes\beta\rangle
 =\langle\delta_\lhd(a),\beta\otimes\alpha\rangle
 =\langle a,\beta\lhd_{A^*}\alpha\rangle.
\]
Thus $(\tau\delta_\lhd)^*=(\delta_\lhd^*)^{\mathrm{op}}$. Taking
the half sum and half difference with $\delta_\rhd^*$ gives the
two polarized products on $A^*$.
\end{proof}

\begin{cor}\label{cor:PP-polarized-coboundary}
Let $(A,\rhd,\lhd,\delta_{\rhd,r},\delta_{\lhd,r})$ be a coboundary
pre-perm bialgebra, and put $\mu=S+D+(S-D)^{\mathrm{op}}$. Its
polarized comultiplications are
\begin{align*}
 2\delta_{S,r}(a)
 &=\bigl((3L_D(a)-L_S(a))\otimes I
   +I\otimes(L_\mu(a)-2R_\mu(a))\bigr)\tau(r),\\
 2\delta_{D,r}(a)
 &=\bigl((L_S(a)+L_D(a))\otimes I-I\otimes L_\mu(a)\bigr)\tau(r).
\end{align*}
\end{cor}

\begin{proof}
Substitute $L_{\circledast}=2L_D$, $R_\lhd=L_S-L_D$ and
$\mathrm{ad}=L_\mu-R_\mu$ into Eqs.~\eqref{CB1}--\eqref{CB2}.
After applying $\tau$ to Eq.~\eqref{CB2}, the two formulas become
\begin{align*}
 \delta_{\rhd,r}(a)
 &=\bigl(2L_D(a)\otimes I-I\otimes R_\mu(a)\bigr)\tau(r),\\
 \tau\delta_{\lhd,r}(a)
 &=\bigl(I\otimes(L_\mu(a)-R_\mu(a))
         -(L_S(a)-L_D(a))\otimes I\bigr)\tau(r).
\end{align*}
Their sum and difference give the stated formulas.
\end{proof}

Corollary~\ref{cor:PP-pol-aff-bialg} describes how the polarized
operations transform under affinization.


 \section{Infinite-dimensional Leibniz-dendriform bialgebras from pre-perm bialgebras and quadratic $\mathbb{Z}$-graded Lie algebras}
  In this section, we show that the tensor product of a pre-perm algebra and a Lie algebra carries 
  a Leibniz-dendriform algebra structure. We further establish that a pre-perm algebra can be recovered 
  from the induced Leibniz-dendriform algebra obtained by tensoring it with a suitable Lie algebra on the space 
  of Laurent polynomials. This construction is referred to as the affinization of a pre-perm algebra.
We then extend these constructions to the bialgebra setting, showing that the tensor product of a pre-perm bialgebra 
and a quadratic $\mathbb{Z}$-graded Lie algebra admits a completed Leibniz-dendriform bialgebra structure. 
Moreover, we establish a characterization of pre-perm bialgebras in terms of completed Leibniz-dendriform 
bialgebras obtained via affinization with a suitable quadratic $\mathbb{Z}$-graded Lie algebra.
Finally, solutions of the PP-YBE with invariant symmetric parts give rise
 to completed solutions of the LD-YBE with invariant symmetric parts in the induced Leibniz-dendriform algebras.

  \subsection{Leibniz-dendriform algebras from pre-perm algebras and Lie algebras}
We first review some fundamental results concerning Leibniz-dendriform algebras. 
 
 A Leibniz algebra is a vector space $A$ equipped with a binary operation $\circ$ satisfying
\begin{equation*}x\circ(y\circ z)=(x\circ y)\circ z+y\circ(x\circ z), \ \ ~\forall~x,y,z\in A.\end{equation*}

\begin{defi} \cite{TS}
 A {\bf Leibniz-dendriform algebra} is a vector space $\mathfrak{g}$ together with two binary operations
$\succ,\prec: \mathfrak{g}\otimes \mathfrak{g} \rightarrow \mathfrak{g}$ satisfying
\begin{align} \label{Ld1}
&(x\circ y)\succ z=x\succ(y\succ z)-y\succ(x\succ z),\\
\label{Ld2}&y\prec(x\circ z)+(x\succ y)\prec z=x\succ (y\prec z),\\
\label{Ld3}&x\prec(y\circ z)=(x\prec y)\prec z+y\succ(x\prec z),
\end{align}
for all $x,y,z\in \mathfrak{g}$, where $x\circ y=x\succ y+x\prec y$.
  $(\mathfrak{g},\circ)$ is a Leibniz algebra, which is called the \textbf{sub-adjacent Leibniz algebra} of $(\mathfrak{g},\succ,\prec)$
  and $(\mathfrak{g},\succ,\prec)$ is called the \textbf{compatible Leibniz-dendriform algebra} on $(\mathfrak{g},\circ)$.
\end{defi}

A \textbf{$\mathbb{Z}$-graded algebra} is an algebra $(Q, \ast)$ with 
a linear decomposition $Q=\oplus_{i\in\mathbb{Z}}Q_{i}$ 
such that $Q_{i}\ast Q_{j}\subseteq Q_{i+j}$ for all $i, j\in\mathbb{Z} $.

\begin{ex} \label{Lq0}
Let $B_0=\mathfrak{sl}_2(\mathbb{C})=\langle e,f,h\rangle_{\mathbb{C}}$ be a finite-dimensional Lie algebra
with the Lie bracket determined by the generating relations
\[
[h,e]=2e,\qquad [h,f]=-2f,\qquad [e,f]=h.
\]
Affinize \(B_0\) by taking the loop algebra
\[B=B_0\otimes \mathbb{C}[t,t^{-1}]=
\mathfrak{sl}_2(\mathbb{C})\otimes \mathbb{C}[t,t^{-1}].\]
Define the bracket by
\[[x\otimes t^m,\;y\otimes t^n]=[x,y]_{B_0}\otimes t^{m+n},\qquad~\forall~ x,y\in B_0,\ m,n\in\mathbb{Z}.\]
Then
$B$ has a \(\mathbb{Z}\)-graded decomposition
\[B=\bigoplus_{n\in\mathbb{Z}}B_n,\qquad
B_n=B_0\otimes t^n
=\operatorname{span}_{\mathbb{C}}\{e_n,f_n,h_n\},\]
where
\[e_n=e\otimes t^n,\qquad f_n=f\otimes t^n,\qquad h_n=h\otimes t^n, \qquad n\in\mathbb{Z}.\]
\end{ex}

\begin{pro}\label{LDB1}
Let $A$ be a vector space equipped with two bilinear products
$\rhd,\lhd$, and let $(B,[\, ,\, ])$ be a Lie algebra. Define
$\succ,\prec$ on $A\otimes B$ by
\begin{align}
(a\otimes x)\succ(b\otimes y)
 &= (a\rhd b)\otimes[x,y], \label{Af1}\\
(a\otimes x)\prec(b\otimes y)
 &= (a\lhd b)\otimes[x,y], \label{Af2}
\end{align}
for all $a,b\in A$ and $x,y\in B$.
If $(A,\rhd,\lhd)$ is a pre-perm algebra, then
$(A\otimes B,\succ,\prec)$ is a Leibniz-dendriform algebra.
We call it the {\bf Leibniz-dendriform algebra induced from
$(A,\rhd,\lhd)$ by $B$}. The converse holds when $B$ is the
 $\mathbb{Z}$-graded Lie algebra given in
Example \ref{Lq0}.
\end{pro}

\begin{proof} Assume that $(A,\rhd,\lhd)$ is a pre-perm algebra.
For $a,b,c\in A$ and $x,y,z\in B$ put
$X=a\otimes x$, $Y=b\otimes y$, $Z=c\otimes z$,
$U=[x,[y,z]]$ and $V=[y,[x,z]]$. By Jacobi, $[[x,y],z]=U-V$.
Using Eqs.~\eqref{Af1}-\eqref{Af2}, we obtain
\begin{align*}
 &(X\circ Y)\succ Z-X\succ(Y\succ Z)+Y\succ(X\succ Z)\\
 =&((a\cdot b)\rhd c-a\rhd(b\rhd c))\otimes U
       +(b\rhd(a\rhd c)-(a\cdot b)\rhd c)\otimes V,\\
 &Y\prec(X\circ Z)+(X\succ Y)\prec Z-X\succ(Y\prec Z)\\
  =&((a\rhd b)\lhd c-a\rhd(b\lhd c))\otimes U
       +(b\lhd(a\cdot c)-(a\rhd b)\lhd c)\otimes V,\\
 &X\prec(Y\circ Z)-(X\prec Y)\prec Z-Y\succ(X\prec Z)\\
  =&(a\lhd(b\cdot c)-(a\lhd b)\lhd c)\otimes U
       +((a\lhd b)\lhd c-b\rhd(a\lhd c))\otimes V.
\end{align*}
All three differences vanish by Eqs.~\eqref{Pp1}-\eqref{Pp2}.

On the other hand, suppose that $(A\otimes B, \succ,\prec)$ is a $\mathbb{Z}$-graded Leibniz-dendriform algebra with
$(B=\oplus_{i\in\mathbb{Z}}B_{i}, [ \ , \ ])$ being the $\mathbb{Z}$-graded Lie algebra given in
Example \ref{Lq0}. Write $N=n+m+k$ and take
$(x,y,z)=(e_n,f_m,e_k)$ and $(e_n,f_m,f_k)$ in turn.
The respective values of $(U,V)$ are $(2e_N,0)$ and $(0,2f_N)$.
Thus each coefficient in the three displayed formulas vanishes.
The first difference implies Eq.~\eqref{Pp1}. The third gives
$a\lhd(b\cdot c)=(a\lhd b)\lhd c=b\rhd(a\lhd c).$
Interchanging $a,b$ in the coefficient of $V$ in the second
difference gives $a\lhd(b\cdot c)=(b\rhd a)\lhd c$, that is,
Eq.~\eqref{Pp2} holds. Both products respect the grading
$(A\otimes B)_i=A\otimes B_i$ by the grading of the bracket.
\end{proof}

\subsection{Leibniz-dendriform coalgebras from pre-perm coalgebras and completed Lie coalgebras}

This subsection is devoted to establishing the dual analogue of Proposition~\ref{LDB1}. 
We begin with a review of completed tensor products based  following~\cite{Ta}.

Let $U=\oplus_{i\in\mathbb{Z}}U_{i}$ and $V=\oplus_{j\in\mathbb{Z}}V_{j}$ be $\mathbb{Z}$-graded vector spaces.
$U\,\hat{\otimes}\,V=\prod_{i,j\in\mathbb{Z}}U_{i}\otimes V_{j}$ is called the {\bf completed tensor product}
 of $U$ and $V$ to be the vector space.
If $U$ and $V$ are finite-dimensional, then $U\,\hat{\otimes}\,V$ coincides with the usual tensor product
 $U\otimes V$. In general, an element of $U\hat{\otimes}V$ is an infinite formal sum $\sum_{i,j\in\mathbb{Z}} X_{ij}$ 
 with $X_{ij}\in U_{i}\otimes V_{j}$. Consequently, each $X_{ij}$ can be expressed as
  $\sum_{\alpha} u_{i,\alpha}\otimes v_{j,\alpha}$, where $u_{i,\alpha}\otimes v_{j,\alpha}\in U_{i}\otimes V_{j}$ 
  are pure tensors and the index set for $\alpha$ is finite.
  With these notations, for linear
maps $\varphi: U\rightarrow U'$ and $\psi: V\rightarrow V'$, we define
\begin{small}\begin{align*}
\varphi\hat{\otimes}\,\psi: U\,\hat{\otimes}\,V\rightarrow U'\,\hat{\otimes}\,V',
\qquad \sum_{i,j,\alpha}u_{i,\alpha}\otimes v_{j, \alpha}\mapsto
\sum_{i,j,\alpha} \varphi(u_{i, \alpha})\otimes \psi(v_{j, \alpha}).
\end{align*}\end{small}
The flip operator $\tau$ can be extended to a completed operator
$\hat{\tau}: V \hat{\otimes} V \rightarrow V \hat{\otimes}V$ given by
$\sum_{i,j,\alpha}u_{i, \alpha}\otimes v_{j, \alpha}\mapsto
\sum_{i,j,\alpha}v_{j, \alpha}\otimes u_{i, \alpha}$.

\begin{defi} \cite{HBG}
    A \textbf{completed Lie coalgebra} is a pair $(B, \eta)$ where $B = \oplus_{i \in \mathbb{Z}} B_i$ is a $\mathbb{Z}$-graded 
    vector space with all $B_i$ finite-dimensional and $\eta: B \to B \hat{\otimes} B$ is a linear map such that
    \begin{align}& \label{La1}
        \eta(a) + \hat{\tau}\eta(a) = 0,  \\&
        \label{La2}(I \hat{\otimes} \eta)\eta(a) - (\hat{\tau} \hat{\otimes} I)(I \hat{\otimes} \eta)\eta(a) 
        - (\eta \hat{\otimes} I)\eta(a)=0, \;\; \forall a \in B. 
    \end{align}
    When $B$ is finite dimensional, $(B, \eta)$ is just a Lie coalgebra.
\end{defi}

\begin{ex}\label{Lq1}
Let $B$ be the $\mathbb Z$-graded Lie algebra given in Example~\ref{Lq0}. Define a
comultiplication $\eta:B\longrightarrow B\hat{\otimes}B$ by
\begin{align*}
\eta(e_m)
&=\sum_{p+q=m}(e_p\otimes h_q-h_p\otimes e_q),\\[2mm]
\eta(f_m)
&=\sum_{p+q=m}(h_p\otimes f_q-f_p\otimes h_q),\\[2mm]
\eta(h_m)
&=2\sum_{p+q=m}(f_p\otimes e_q-e_p\otimes f_q).
\end{align*}
A direct computation shows that $( B,\eta)$ is a completed Lie coalgebra.
\end{ex}

\begin{defi} \label{DBB1} A completed Leibniz-dendriform coalgebra is a triple $(\mathfrak{g},\Delta_{\succ},\Delta_{\prec})$, where
$\mathfrak{g}=\oplus_{i\in\mathbb{Z}}\mathfrak{g}_{i}$ is a $\mathbb Z$-graded vector space and
 $\Delta_{\succ},\Delta_{\prec}:\mathfrak{g}\longrightarrow \mathfrak{g}\hat{\otimes} \mathfrak{g}$ are linear maps such that
the following conditions hold:
\begin{align}&\label{Caa1}
( \Delta\hat{\otimes} I)\Delta_{\succ}=(I\hat{\otimes}\Delta_{\succ})\Delta_{\succ}
-(\hat{\tau} \hat{\otimes} I)(I\hat{\otimes}\Delta_{\succ})\Delta_{\succ},\\&
\label{Caa2}(I\hat{\otimes} \Delta_{\prec})\Delta_{\succ}-(\Delta_{\succ}\hat{\otimes} I)\Delta_{\prec}=
(\hat{\tau}\hat{\otimes}I)(I \hat{\otimes} \Delta)\Delta_{\prec},\\&
\label{Caa3}( I\hat{\otimes} \Delta)\Delta_{\prec}=( \Delta_{\prec}\hat{\otimes} I)\Delta_{\prec}
+(\hat{\tau}\hat{\otimes} I)(I \hat{\otimes} \Delta_{\prec})\Delta_{\succ},\end{align}
where $\Delta=\Delta_{\succ}+\Delta_{\prec}$. When $\mathfrak{g}$ is finite dimensional, 
$(\mathfrak{g},\Delta_{\succ},\Delta_{\prec})$ is simply called a Leibniz-dendriform coalgebra \cite{SG}.
\end{defi}

The following result provides the dual analogue of Proposition~\ref{LDB1}.

\begin{pro}\label{LDB2}
Let $A$ be a vector space equipped with two linear maps
$\delta_{\rhd},\delta_{\lhd}:A\to A\otimes A$, and let
$(B,\eta)$ be a completed Lie coalgebra. Define
$\Delta_{\succ},\Delta_{\prec}:A\otimes B\to
(A\otimes B)\hat\otimes(A\otimes B)$ by
\begin{small}\begin{align}\label{PL1}
\Delta_{\succ}(a\otimes x)&=\delta_{\rhd}(a)\bullet \eta(x)
  =\sum_{(a)}\sum_{i,j,\alpha}(a_{1}\otimes x_{1,i,\alpha}) 
\otimes(a_{2}\otimes x_{2,j,\alpha}),  
\\ \label{PL2}
\Delta_{\prec}(a\otimes x)&=
\delta_{\lhd}(a)\bullet \eta(x)
=\sum_{(a)}\sum_{i,j,\alpha}(a_{(1)}\otimes x_{1,i,\alpha})
\otimes(a_{(2)}\otimes x_{2,j,\alpha})
\end{align}\end{small}
for any $a,b\in A$ and $x,y\in B$, where
 $\delta_{\rhd}(a)=\sum_{(a)}a_{1}\otimes a_{2},~\delta_{\lhd}(a)=\sum_{(a)}a_{(1)}\otimes a_{(2)}$
 and $\eta(x)=\sum_{i,j,\alpha}x_{1,i,\alpha}\otimes x_{2,j,\alpha}$.
If $(A,\delta_{\rhd},\delta_{\lhd})$ is a pre-perm coalgebra, then
$(A\otimes B,\Delta_{\succ},\Delta_{\prec})$ is a completed
Leibniz-dendriform coalgebra. We call it the completed
Leibniz-dendriform coalgebra induced from
$(A,\delta_{\rhd},\delta_{\lhd})$ by $(B,\eta)$.
The converse holds when $(B,\eta)$ is the completed Lie
coalgebra in Example~\ref{Lq1}.
\end{pro}

\begin{proof} Suppose that $(A,\delta_{\rhd},\delta_{\lhd})$ is a pre-perm coalgebra.
By Eqs.~\eqref{PL1}, ~\eqref{PL2} and ~\eqref{La2}, we have
\begin{align*}&
( \Delta\hat{\otimes} I)\Delta_{\succ}(a\otimes x)-(I\hat{\otimes}\Delta_{\succ})\Delta_{\succ}(a\otimes x)
+(\hat{\tau} \hat{\otimes} I)(I\hat{\otimes}\Delta_{\succ})\Delta_{\succ}(a\otimes x)
\\=&\big( \Delta\hat{\otimes} I-I\hat{\otimes}\Delta_{\succ}
+(\hat{\tau} \hat{\otimes} I)(I\hat{\otimes}\Delta_{\succ})\big)\big(\delta_{\rhd}(a)\bullet \eta(x)\big)
\\=&(\delta_{\cdot}\otimes I)\delta_{\rhd}(a)\bullet (\eta\hat{\otimes} I)\eta(x)-(I\otimes \delta_{\rhd})\delta_{\rhd}(a)\bullet (I\hat{\otimes}  \eta)\eta(x)
+(\tau \otimes I)(I\otimes \delta_{\rhd})\delta_{\rhd}(a)\bullet (\hat{\tau}\otimes I)(I\hat{\otimes}  \eta)\eta(x)
\\=&\big((\delta_{\cdot}\otimes I)\delta_{\rhd}(a)\big)\bullet \big((I\hat{\otimes} \eta)\eta(x)
-(\hat{\tau} \hat{\otimes}  I)(I\hat{\otimes}  \eta)\eta(x)\big)
-\big((I\otimes \delta_{\rhd})\delta_{\rhd}(a)\big)\bullet \big((I\hat{\otimes}  \eta)\eta(x)\big)
\\&+\big((\tau \otimes I)(I\otimes \delta_{\rhd})\delta_{\rhd}(a)\big)\bullet \big( (\hat{\tau} \hat{\otimes}  I)(I\hat{\otimes}  \eta)\eta(x)\big),\end{align*}
which indicates that Eq.~\eqref{Caa1} holds.
By the same token, Eqs.~\eqref{Caa2} and ~\eqref{Caa3} hold.

Conversely, assume that $(A\otimes B,  \Delta_{\succ},\Delta_{\prec})$ is a completed Leibniz-dendriform coalgebra with 
$(B=\oplus_{i\in\mathbb{Z}}B_{i}, \eta)$ being the completed Lie coalgebra given in
Example~\ref{Lq1}.
Comparing the coefficients of $e_l\otimes h_k\otimes h_q$ and $h_k\otimes e_l\otimes h_q$ respectively in the following expansions
\begin{align*}
( \Delta\otimes I)\Delta_{\succ}(a\otimes e_m)-(I\otimes\Delta_{\succ})\Delta_{\succ}(a\otimes e_m)
+(\hat{\tau} \otimes I)(I\otimes\Delta_{\succ})\Delta_{\succ}(a\otimes e_m)=0,\end{align*}
we obtain that 
\begin{align*}
( \delta_{\cdot}\otimes I )\delta_{\rhd}=(I\otimes\delta_{\rhd})\delta_{\rhd}=(\tau \otimes I)(I\otimes\delta_{\rhd})\delta_{\rhd},\end{align*}
 that is, Eq.~\eqref{Ca1} holds.
Comparing the coefficients of $e_l\otimes f_k\otimes e_p$ and $e_k\otimes e_l\otimes f_q$ respectively in the following expansion
\begin{align*}
(I\otimes \Delta_{\prec})\Delta_{\succ}(a\otimes e_m)-(\Delta_{\succ}\otimes I)\Delta_{\prec}(a\otimes e_m)=
(\tau\otimes I)(I \otimes \Delta)\Delta_{\prec}(a\otimes e_m),\end{align*}
we obtain that 
\begin{align*}
(I\otimes \delta_{\cdot})\delta_{\lhd}=
(\tau\otimes I)(\delta_{\rhd} \otimes I)\delta_{\lhd}=(\tau\otimes I)(I\otimes\delta_{\lhd})\delta_{\rhd},\end{align*}
Comparing the coefficients of $e_l\otimes f_k\otimes e_p$ in the following expansion
\begin{align*}
( I\otimes \Delta)\Delta_{\prec}(a\otimes e_m)=( \Delta_{\prec}\otimes I)\Delta_{\prec}(a\otimes e_m)+(\tau\otimes I)(I \otimes \Delta_{\prec})\Delta_{\succ}(a\otimes e_m),\end{align*}
we obtain that 
\begin{align*}
(I\otimes \delta_{\cdot})\delta_{\lhd}=(\delta_{\lhd}\otimes I)\delta_{\lhd},\end{align*}
where $\delta_{\cdot}=\delta_{\rhd}+\delta_{\lhd}$.
Thus, Eqs.~\eqref{Ca1}-\eqref{Ca2} hold, that is, $(A,\delta_\rhd,\delta_{\lhd})$ is a pre-perm coalgebra.

The proof is completed.
\end{proof}

\subsection{Leibniz-dendriform bialgebras from pre-perm bialgebras and quadratic $\mathbb{Z}$-graded Lie algebras}

 Propositions~\ref{LDB1} and \ref{LDB2} establish Leibniz-dendriform (co)algebra structures on 
 the tensor products of pre-perm (co)algebras and Lie (co)algebras, respectively. 
 We now turn to the construction of (completed) Leibniz-dendriform bialgebras from pre-perm bialgebras 
 and Lie algebras, which is the main subject of this subsection.

\begin{defi} A completed Leibniz-dendriform bialgebra is a quintuple $(\mathfrak{g},\succ,\prec,\Delta_{\succ},\Delta_{\prec})$
such that $(\mathfrak{g},\succ,\prec)$ is a $\mathbb{Z}$-graded Leibniz-dendriform algebra, $(\mathfrak{g},\Delta_{\succ},\Delta_{\prec})$ is
a completed Leibniz-dendriform coalgebra and the following compatible conditions hold:
\begin{small}
\begin{align}&\label{BB1}
\Delta(x\odot y)-(I\hat{\otimes} L_{\odot}(x))\Delta(y)+\hat{\tau}(I\hat{\otimes} L_{\odot}(x))\Delta(y)+
\hat{\tau} (I\hat{\otimes} R_{\odot}(y))\Delta_{\succ}(x)-(I\hat{\otimes} R_{\odot}(y))\Delta_{\succ}(x)=0,\\&
\label{BB2}\Delta(x\succ y)-(L_{\succ}(x)\hat{\otimes} I+I\hat{\otimes} L_{\succ}(x))\Delta (y)-(I\hat{\otimes} R_{\succ}(y))\Delta_{\odot}(x)
+\hat{\tau}(I\hat{\otimes} R_{\odot}(y))\Delta_{\odot}(x)=0,\\&
\label{BB3}(I\hat{\otimes} R_{\succ}(y))\hat{\tau}\Delta_{\prec}(x)-(R_{\prec}(x)\hat{\otimes} I)\Delta(y)=0,\\&
\label{BB4}(\Delta_{\succ} +\hat{\tau}\Delta_{\prec})(x\circ y)-(I\hat{\otimes} L_{\circ}(x)+L_{\succ}(x)\hat{\otimes} I)\Delta_{\odot}(y)
+(I\hat{\otimes} L_{\circ}(y)+L_{\succ}(y)\hat{\otimes} I)\Delta_{\odot}(x)=0,\\&
\label{BB5}\Delta_{\succ}(x\circ y)-(I\hat{\otimes} R_{\circ}(y))\Delta_{\succ}(x)-(I\hat{\otimes} L_{\circ}(x)+L_{\odot}(x)\hat{\otimes} I)\Delta_{\succ}(y)
+(L_{\odot}(y)\hat{\otimes }I)\Delta_{\odot}(x)=0,\\&
\label{BB6}(I\hat{\otimes} R_{\circ}(y))\hat{\tau}\Delta_{\prec}(x)
-(R_{\prec}(x)\hat{\otimes} I)\Delta_{\succ}(y)=0,
\end{align}
\end{small}
where $x\circ y=x \succ y+x\prec y,~x\odot y=x\succ y+y\prec x,~\Delta=\Delta_{\succ}+\Delta_{\prec},
 ~\Delta_{\odot}=\Delta_{\succ}+\hat{\tau}\Delta_{\prec}
$ and $R_{\circ}=R_{\prec}+R_{\succ},
~L_{\circ}=L_{\prec}+L_{\succ},~L_{\odot}=R_{\prec}+L_{\succ},~R_{\odot}=L_{\prec}+R_{\succ}$.
\end{defi}

If $\mathfrak{g}$ is finite-dimensional, $(\mathfrak{g},\succ,\prec,\Delta_{\succ},\Delta_{\prec})$ is just the usual Leibniz-dendriform bialgebra \cite {SG}.
 
\begin{defi}\cite{TXS}
A quadratic Leibniz-dendriform algebra is a
Leibniz-dendriform algebra $(\mathfrak{g},\succ,\prec)$ equipped with a non-degenerate symmetric bilinear
form on $\mathfrak{g}$ such that the following
invariant conditions hold for all $x, y, z \in \mathfrak{g}$,
\begin{equation} \label{Cc1}\varpi (x \prec y, z)=\varpi(x, y\circ z+z\circ y), \ \  \
\varpi(x \succ y, z)=-\varpi( y,x\circ z),\end{equation}
where $x \circ y=x \succ y+x \prec y$.
\end{defi}

\begin{defi}\cite{TXS}
A Manin triple of Leibniz-dendriform algebras is a triple
of Leibniz-dendriform algebras $(\mathfrak{g},\mathfrak{g}_{1},\mathfrak{g}_{2})$ satisfying
\begin{enumerate}
\item $\mathfrak{g}=\mathfrak{g}_{1}\oplus \mathfrak{g}_{2}$ as vector spaces,
\item $(\mathfrak{g},\succ,\prec,\varpi)$ is a quadratic Leibniz-dendriform algebra,
\item $\mathfrak{g}_{1},\mathfrak{g}_{2}$ are isotropic subalgebras of $\mathfrak{g}$, that is,
$\varpi(x,y) =\varpi(a,b) =0$ for all $x,y\in \mathfrak{g}_1$ and $a,b\in \mathfrak{g}_2$.
\end{enumerate}
\end{defi}

\begin{thm} \cite{SG} \label{Be}
Let $(\mathfrak{g},\succ,\prec)$ be a Leibniz-dendriform algebra and $(\mathfrak{g},\circ )$ the sub-adjacent
 Leibniz algebra of $(\mathfrak{g},\succ,\prec)$.
Suppose that there is a Leibniz-dendriform algebra $(\mathfrak{g}^{*}, \succ_{\mathfrak{g}^*},\prec_{\mathfrak{g}^*})$ which is induced from
a Leibniz-dendriform coalgebra $(\mathfrak{g}, \Delta_{\succ}, \Delta_{\prec})$. Then
$(\mathfrak{g},\succ,\prec,\Delta_{\succ},\Delta_{\prec})$ is a Leibniz-dendriform bialgebra if and only if
 $(\mathfrak{g}\oplus \mathfrak{g}^{*},\mathfrak{g}, \mathfrak{g}^{*},\varpi)$ is a Manin triple of Leibniz-dendriform algebras with
the bilinear form $\varpi$ given by:
  \begin{equation}\label{CC2}\varpi(x+\zeta, y+\eta) =\langle x,\eta\rangle+\langle \zeta,y\rangle,  
  \ \ ~\forall~x, y\in \mathfrak{g},~\zeta,\eta\in \mathfrak{g}^{*}.\end{equation}
\end{thm}

 Building on the above works, we study the following proposition, which is vital.
 
\begin{pro}\label{Spq}
Let $(A, \rhd,\lhd,\omega)$ be a quadratic pre-perm algebra, $(B, [ \ , \ ])$ be 
a Lie algebra with a non-degenerate bilinear form $\nu$, and $(A\otimes B, \succ,\prec)$ be the induced Leibniz-dendriform algebra from
$(A, \rhd,\lhd,\omega)$ by $(B, [ \ , \ ])$. Then $(A\otimes B, \succ, \prec, \varpi)$ is a quadratic Leibniz-dendriform algebra 
 if $\nu$ is non-degenerate symmetric and the following equality holds:
\begin{align}\label{Cbl1}
\nu(x,[y,z])=\nu([x,y],z), \ \ \ \forall~x,y,z\in B,\end{align}
 where $\varpi$ is defined by
\begin{align}\label{Cbl2}
\varpi(a\otimes x,b\otimes y)=\omega(a,b)\nu(x, y),\;\;\;~\forall~a, b\in A,\;\;x, y\in B,
\end{align}
\end{pro}
\begin{proof} By Eqs.~\eqref{C2} and \eqref{Cbl2}, we have for all $a, b,c\in A,\;x, y,z\in B$,
\begin{align*}
	&\varpi((a\otimes x)\prec (b\otimes y),c\otimes z)-\varpi(a\otimes x,(b\otimes y)\circ (c\otimes z)+(c\otimes z)\circ (b\otimes y))
\\=&\varpi(a\lhd b\otimes [x,y],c\otimes z)-\varpi(a\otimes x,b\cdot c\otimes [y,z])-\varpi(a\otimes x,c\cdot b\otimes [z,y])
\\=&\omega(a\lhd b,c)\nu([x,y],z)-\omega(a, b\cdot c-c\cdot b)\nu(x,[y,z])
\\=&\omega(a\lhd b,c)\big(\nu([x,y],z)-\nu(x,[y,z])\big),\\
&\varpi((a\otimes x)\succ (b\otimes y),c\otimes z)+\varpi(b\otimes y,(a\otimes x)\circ (c\otimes z))
\\=&\varpi(a\rhd b\otimes [x,y],c\otimes z)+\varpi(b\otimes y,a\cdot c\otimes [x,z])
\\=&\omega(a\rhd b,c)\nu( [x,y], z)+\omega(b,a\cdot c)\nu(y, [x,z])
\\=&\omega(a\rhd b,c)\big(\nu(y,[x,z])-\nu([y,x],z)\big).
\end{align*}
Thus, Eq.~\eqref{Cc1} holds if Eq.~\eqref{Cbl1} holds.
This finishes the proof.
\end{proof}

A {\bf quadratic Lie algebra} \cite{HLi} $(B, [ \ , \ ], \nu)$ is a Lie algebra $(B, [ \ , \ ])$ together with a symmetric
invariant non-degenerate bilinear form $\nu$ satisfying Eq.~\eqref{Cbl1}.

In view of Proposition~\ref{Spq}, we focus on constructing 
Leibniz-dendriform bialgebras from the tensor product of pre-perm bialgebras and quadratic Lie algebras.

\begin{defi}\cite{HLi} 
Let $(B=\oplus_{i\in\mathbb{Z}}B_{i}, [ \ , \ ])$ be a $\mathbb{Z}$-graded Lie algebra. A bilinear form $\nu$ on $B$
 is called {\bf graded}, if there exists some $m\in\mathbb{Z}$ such that $\nu(B_{i}, B_{j})=0$ when $i+j+m\neq0$.
A {\bf quadratic $\mathbb{Z}$-graded Lie algebra}, denoted by $(B = \bigoplus_{i \in \mathbb{Z}} B_i, [ \ , \ ],\nu)$, 
is a $\mathbb{Z}$-graded Lie algebra equipped with a non-degenerate symmetric,
invariant and graded bilinear form $\nu$. In the special case where $B = B_0$, it reduces to a quadratic Lie algebra.
\end{defi}

Given a quadratic $\mathbb{Z}$-graded Lie algebra $(B=\oplus_{i\in\mathbb{Z}}B_{i}, [ \ , \ ],\nu)$. 
The bilinear form
$\nu$ can naturally expand to 
\begin{small}\begin{align*}\hat{\nu}:
(\underbrace{B\,\hat{\otimes}\,B\,\hat{\otimes}\,\cdots\,\hat{\otimes}\,
B}_{n\text{-fold}})\otimes(\underbrace{B\otimes B\otimes\cdots
\otimes B}_{n\text{-fold}})\longrightarrow \mathbb K,
\end{align*}\end{small}
for all $n\geq2$ by
\begin{small}\begin{align*}
\hat{\nu}\Big(\sum_{i_{1},\cdots,i_{n},\alpha} x_{1, i_{1}, \alpha}
\otimes\cdots\otimes x_{n, i_{n}, \alpha},\ \ y_{1}\otimes\cdots\otimes y_{n}\Big)
=\sum_{i_{1},\cdots,i_{n},\alpha}\prod_{j=1}^{n}
\nu(x_{j, i_{j}, \alpha},\; y_{j}).
\end{align*}\end{small}
It is easy to prove that $\hat{\nu}$ is left non-degenerate, that is, if
\begin{small}\begin{align*}
\hat{\nu}\Big(\sum_{i_{1}, \cdots, i_{n},\alpha}x_{1, i_{1}, \alpha}
\otimes\cdots\otimes x_{n, i_{n}, \alpha},\ \ y_{1}\otimes\cdots\otimes y_{n}\Big)
=\hat{\nu}\Big(\sum_{i_{1},\cdots,i_{n},\alpha} z_{1, i_{1}, \alpha}
\otimes\cdots\otimes z_{n, i_{n}, \alpha},\ \ y_{1}\otimes\cdots\otimes y_{n}\Big),
\end{align*}\end{small}
for all homogeneous elements $y_{1}, y_{2},\cdots, y_{n}\in B$, then
\begin{align*}
\sum_{i_{1},\cdots,i_{n},\alpha} x_{1, i_{1}, \alpha}
\otimes\cdots\otimes x_{n, i_{n}, \alpha}
=\sum_{i_{1},\cdots,i_{n},\alpha} z_{1, i_{1}, \alpha}
\otimes\cdots\otimes z_{n, i_{n}, \alpha}.
\end{align*}

\begin{lem}\cite{HLi} Let $(B=\oplus_{i\in\mathbb{Z}}B_{i}, [ \ , \ ], \nu)$ be a quadratic $\mathbb{Z}$-graded
 Lie algebra. Define a linear map $\eta_{\nu}: B\rightarrow B\hat{\otimes} B$ by $\hat{\nu}(\eta_{\nu}(b_{1}),\;
b_{2}\otimes b_{3})=\nu(b_{1},\; [b_{2}, b_{3}])$ for any $b_{1}, b_{2}, b_{3}\in B$.
Then $(B, \eta_{\nu})$ is a completed Lie coalgebra.
\end{lem}

\begin{ex}\label{Lq2}
Let $B_0$ be the Lie algebra and $B$
be the $\mathbb Z$-graded Lie algebra given in Example~\ref{Lq0}. Define a symmetric bilinear form $\nu_{0}$ on $B_0$ by
\begin{align*}&\nu_{0}(e,e)=\nu_{0}(f,f)=\nu_{0}(e,h)=\nu_{0}(f,h)=0,\\&
\nu_{0}(e,f)=\nu_{0}(f,e)=1,\qquad \nu_{0}(h,h)=2.
\end{align*}
Moreover, give a bilinear form $\nu$ on $B$ by
\begin{align*}\nu(x\otimes t^m,y\otimes t^n)=\nu_{0}(x,y)\delta_{m+n,0}.\end{align*}
 Then $(B, [ \ , \ ], \nu)$
is a quadratic $\mathbb Z$-graded Lie algebra. The Lie coalgebra given in Example~\ref{Lq1}
is precisely the one whose comultiplication is induced by $\nu$. Denote this 
 Lie coalgebra by $(B,\eta_{\nu})$.
\end{ex}

Assume that $(B=\oplus_{i\in\mathbb{Z}}B_{i}, [ \ , \ ],\nu)$ is a quadratic $\mathbb{Z}$-graded Lie algebra.
Since $\hat{\nu}$ is left non-degenerate, it follows that
\begin{align}
&\label{Bg1}(I\hat{\otimes} \mathrm{ad}(y))\eta_{\nu}(x)=-(I\hat{\otimes} \mathrm{ad}(y))\hat{\tau}\eta_{\nu}(x),
\\&\label{Bg2}\eta_{\nu}([x,y])=(I\hat{\otimes} \mathrm{ad}(x))\eta_{\nu}(y)-(I\hat{\otimes} \mathrm{ad}(y))\eta_{\nu}(x),\\&
\label{Bg3}(\mathrm{ad}(y)\hat{\otimes} I)\eta_{\nu}(x)=-(\mathrm{ad}(y)\hat{\otimes} I)\hat{\tau}\eta_{\nu}(x)
=-(I\hat{\otimes} \mathrm{ad}(x))\eta_{\nu}(y).
\end{align}
One can show that the above equations hold. Alternatively, the proof is given in \cite{HLi}.

We extend Proposition~\ref{LDB1} and Proposition~\ref{LDB2} to the setting of bialgebras.

\begin{thm}\label{LDB3}
Let $A$ be a vector space equipped with two bilinear products
$\rhd,\lhd$ and two linear maps
$\delta_{\rhd},\delta_{\lhd}:A\to A\otimes A$.
Let $(B=\bigoplus_{i\in\mathbb Z}B_i,[\, ,\, ],\nu)$ be a
quadratic $\mathbb Z$-graded Lie algebra.
Define $\succ,\prec$ on $A\otimes B$ by Eqs.~\eqref{Af1}-\eqref{Af2}
and $\Delta_{\succ},\Delta_{\prec}$ by Eqs.~\eqref{PL1}-\eqref{PL2}
with $\eta=\eta_\nu$.
If $(A,\rhd,\lhd,\delta_{\rhd},\delta_{\lhd})$ is a pre-perm
bialgebra, then $(A\otimes B,\succ,\prec,\Delta_{\succ},\Delta_{\prec})$
is a completed Leibniz-dendriform bialgebra.
The converse holds when $B$ is the quadratic  $\mathbb{Z}$-graded
Lie algebra given in Example~\ref{Lq2}.
\end{thm}

\begin{proof} Assume that $(A,\rhd,\lhd,\delta_{\rhd},\delta_{\lhd})$
is a pre-perm bialgebra.
In view of Proposition~\ref{LDB1} and Proposition~\ref{LDB2}, the proof that
 $(A\otimes B,\succ,\prec,\Delta_{\succ}, \Delta_{\prec})$ is a completed Leibniz-dendriform bialgebra
 reduces to verifying Eqs.~\eqref{BB1}-\eqref{BB6} hold. In fact,
by Eqs.~\eqref{B2},~\eqref{B9} and Eqs.~\eqref{Bg1}-\eqref{Bg3}, we have for all $a\otimes x,b\otimes y\in A\otimes B$, 
 \begin{align*}&
\Delta\big((a\otimes x)\odot (b\otimes y)\big)-(I\hat{\otimes} L_{\odot}(a\otimes x))\Delta(b\otimes y)
+\hat{\tau}\big(I\hat{\otimes} L_{\odot}(a\otimes x)\big)\Delta(b\otimes y)\\&+
\hat{\tau} \big(I\hat{\otimes} R_{\odot}(b\otimes y)\big)\Delta_{\succ}(a\otimes x)
-\big(I\hat{\otimes} R_{\odot}(b\otimes y)\big)\Delta_{\succ}(a\otimes x)
\\=&\delta_{\cdot} (a\circledast b)\bullet \eta_{\nu} ([x,y])-\big(I\otimes L_{\circledast}(a)\big)\delta_{\cdot} (b)
\bullet \big(I\hat{\otimes} \mathrm{ad}(x)\big)\eta_{\nu}(y)
 +\tau\big(I\otimes L_{\circledast}(a)\big)\delta_{\cdot} (b)\bullet \hat{\tau}\big(I\hat{\otimes} \mathrm{ad}(x)\big)\eta_{\nu}(y)
 \\&-\tau\big(I\otimes R_{\circledast}(b)\big)\delta_{\rhd} (a)\bullet \hat{\tau}\big(I\hat{\otimes} \mathrm{ad}(y)\big)\eta_{\nu}(x)
 +\big(I\otimes R_{\circledast}(b)\big)\delta_{\rhd} (a)\bullet \big(I\hat{\otimes} \mathrm{ad}(y)\big)\eta_{\nu}(x)
 \\=&\delta_{\cdot} (a\circledast b)\bullet \bigl((I\hat\otimes\mathrm{ad}(x))\eta_\nu(y)-(I\hat\otimes\mathrm{ad}(y))\eta_\nu(x)\bigr)
 -\big(I\otimes L_{\circledast}(a)\big)\delta_{\cdot} (b)\bullet \big(I\hat{\otimes} \mathrm{ad}(x)\big)\eta_{\nu}(y)
 \\&+\tau\big(I\otimes L_{\circledast}(a)\big)\delta_{\cdot} (b)\bullet \big(I\hat{\otimes} \mathrm{ad}(y)\big)\eta_{\nu}(x)
 -\tau\big(I\otimes R_{\circledast}(b)\big)\delta_{\rhd} (a)\bullet \big(I\hat{\otimes} \mathrm{ad}(x)\big)\eta_{\nu}(y)
 \\&+\big(I\otimes R_{\circledast}(b)\big)\delta_{\rhd} (a)\bullet \big(I\hat{\otimes} \mathrm{ad}(y)\big)\eta_{\nu}(x)
 \\=&\big(\delta_{\cdot} (a\circledast b)-\big(I\otimes L_{\circledast}(a)\big)\delta_{\cdot} (b)
 -\tau\big(I\otimes R_{\circledast}(b)\big)\delta_{\rhd} (a)\big)
 \bullet   \big((I\hat{\otimes} \mathrm{ad}(x))\eta_{\nu}(y)\big)
 \\&-\big(\delta_{\cdot} (a\circledast b)-\tau(I\otimes L_{\circledast}(a))\delta_{\cdot} (b)
 -(I\otimes R_{\circledast}(b))\delta_{\rhd} (a)\big)\bullet \big((I\hat{\otimes} \mathrm{ad}(y))\eta_{\nu}(x)\big)
 \\=&0,
 \end{align*}
 that is, Eq.~\eqref{BB1} holds.
 Similarly, Eqs.~\eqref{BB2}-\eqref{BB6} hold.
 
 Conversely, assume that $(A\otimes B,\succ,\prec,\Delta_{\succ}, \Delta_{\prec})$ is a completed Leibniz-dendriform bialgebra
with $(B=\oplus_{i\in\mathbb{Z}}B_{i},[ \ , \ ], \nu)$ being the quadratic $\mathbb{Z}$-graded
Lie algebra given in Example \ref{Lq2}.
 Comparing the coefficients of $f_k\otimes e_l$ and $e_k\otimes f_l$~($k+l=m+n$)
 respectively in the expansion
 \begin{align*}&\Delta\big((a\otimes e_m)\odot (b\otimes f_n)\big)-\big(I\hat{\otimes} L_{\odot}(a\otimes e_m)\big)\Delta(b\otimes f_n)
+\hat{\tau}\big(I\hat{\otimes} L_{\odot}(a\otimes e_m)\big)\Delta(b\otimes f_n)\\&+
\hat{\tau} \big(I\hat{\otimes} R_{\odot}(b\otimes f_n)\big)\Delta_{\succ}(a\otimes e_m)-\big(I\hat{\otimes} R_{\odot}(b\otimes f_n)\big)\Delta_{\succ}(a\otimes e_m)=0,
  \end{align*}
  we get that Eqs.~\eqref{B2} and \eqref{B9} hold. Taking the same procedure, one can prove that 
  Eqs.~\eqref{B1}, \eqref{B3}-\eqref{B8} and \eqref{B10} hold.
  Combining Proposition~\ref{LDB1} and Proposition~\ref{LDB2}, 
  $(A,\rhd,\lhd,\delta_{\rhd}, \delta_{\lhd})$ is a pre-perm bialgebra.
  \end{proof}
 
 \begin{cor}\label{cor:PP-pol-aff-bialg}
Assume $\operatorname{char}\mathbb K\ne 2$. Let
$(A,S,D,\delta_S,\delta_D)$ be the polarization of a pre-perm
bialgebra as in Eq.~\eqref{Pob1}. For its affinization
$\mathfrak g=A\otimes B$ in Theorem~\ref{LDB3}, with
$\eta=\eta_\nu$ in Eqs.~\eqref{PL1}-\eqref{PL2}, set
\[
\begin{aligned}
 S_{\mathfrak g}&=\tfrac12(\succ+\prec^{\mathrm{op}}),&
 D_{\mathfrak g}&=\tfrac12(\succ-\prec^{\mathrm{op}}),\\
 \Delta_S&=\tfrac12(\Delta_\succ+\hat\tau\Delta_\prec),&
 \Delta_D&=\tfrac12(\Delta_\succ-\hat\tau\Delta_\prec).
\end{aligned}
\]
Then for $a,b\in A$ and $x,y\in B$,
\begin{align*}
 S_{\mathfrak g}(a\otimes x,b\otimes y)&=D(a,b)\otimes[x,y],&
 D_{\mathfrak g}(a\otimes x,b\otimes y)&=S(a,b)\otimes[x,y],\\
 \Delta_S(a\otimes x)&=\delta_D(a)\bullet\eta_\nu(x),&
 \Delta_D(a\otimes x)&=\delta_S(a)\bullet\eta_\nu(x).
\end{align*}
\end{cor}

\begin{proof} Using Eqs.~\eqref{Af1}-\eqref{Af2}, for all $a,b\in A$ and $x,y\in B$, we have
\begin{align*}
 (a\otimes x)\succ (b\otimes y)=(a\rhd b)\otimes[x,y],\qquad
 (b\otimes y)\prec (a\otimes x)=-(b\lhd a)\otimes[x,y].
\end{align*}
By Eqs.~\eqref{PL1}-\eqref{PL2},
\begin{align*}\Delta_\succ(a\otimes x)=\delta_\rhd(a)\bullet\eta_\nu(x),\qquad
 \hat\tau\Delta_\prec(a\otimes x)
 =\tau\delta_\lhd(a)\bullet\hat\tau\eta_\nu(x)
 =-\tau\delta_\lhd(a)\bullet\eta_\nu(x).
\end{align*}
Consequently,
\begin{align*}
S_{\mathfrak g}(a\otimes x,b\otimes y)
 =&\tfrac12(a\rhd b-b\lhd a)\otimes[x,y]=D(a,b)\otimes[x,y],\\
D_{\mathfrak g}(a\otimes x,b\otimes y)
 =&\tfrac12(a\rhd b+b\lhd a)\otimes[x,y]=S(a,b)\otimes[x,y],\\
\Delta_S(a\otimes x)=&\tfrac12(\delta_\rhd(a)-\tau\delta_\lhd(a))\bullet\eta_\nu(x)
 =\delta_D(a)\bullet\eta_\nu(x),\\
\Delta_D(a\otimes x)=&\tfrac12(\delta_\rhd(a)+\tau\delta_\lhd(a))\bullet\eta_\nu(x)
 =\delta_S(a)\bullet\eta_\nu(x).
\end{align*}
This completes the proof.
\end{proof}

  
 \subsection{Infinite dimensional Leibniz-dendriform bialgebras from the pre-perm Yang-Baxter equation}

Infinite dimensional Leibniz-dendriform bialgebras can be obtained via affinization of
pre-perm bialgebras. It is therefore natural to ask whether the solutions
 of the PP-YBE with invariant symmetric parts
induce solutions of the LD-YBE with invariant symmetric parts in the resulting Leibniz-dendriform algebra. 
 This is precisely the question we address in what follows.

\begin{defi} Let $(\mathfrak{g}=\oplus_{i\in \mathbb{Z}}\mathfrak{g}_i,\succ,\prec)$ be a $\mathbb{Z}$-graded Leibniz-dendriform algebra. If 
$\hat{r}\in \mathfrak{g}\hat{\otimes} \mathfrak{g}$ satisfies the {\bf LD-YBE }
\begin{equation*} D(\hat{r})=\hat{r}_{23}\circ \hat{r}_{13}-\hat{r}_{12}\odot \hat{r}_{23}-\hat{r}_{12}\succ \hat{r}_{13}=0.\end{equation*}
Then $\hat{r}$ is called a {\bf completed solution of the LD-YBE} in $\mathfrak{g}$. 
 If $\mathfrak{g}$ is finite dimensional, then $\hat{r}$ reduces to the solution of the LD-YBE \cite{SG}.
\end{defi}

\begin{defi} 
 Let $(\mathfrak{g}=\oplus_{i\in \mathbb{Z}}\mathfrak{g}_i,\succ,\prec)$ be a $\mathbb{Z}$-graded Leibniz-dendriform algebra
 and $\hat{r}\in \mathfrak{g}\hat{\otimes} \mathfrak{g}$. Then $\hat{r}$ is called {\bf invariant} in $\mathfrak{g}$
 if
 \begin{align}&\label{Ivv1}
(L_{\odot}(x)\hat{\otimes} I-I\hat{\otimes} R_{\circ}(x))\hat{r}=0,
\\&\label{Ivv2}(L_{\star}(x)\hat{\otimes} I-I\hat{\otimes} R_{\prec}(x))\hat{\tau}(\hat{r})=0,
\end{align}
 for all $x\in \mathfrak{g}$, where
$R_{\circ}=R_{\succ}+R_{\prec},~
 L_{\star}=L_{\circ}+R_{\circ},~L_{\odot}=L_{\succ}+R_{\prec}$.
\end{defi}

\begin{thm} \label{QLD} Let $(\mathfrak{g}=\oplus_{i\in \mathbb{Z}}\mathfrak{g}_i,\succ,\prec)$ be a $\mathbb{Z}$-graded
Leibniz-dendriform algebra and $\hat{r}=\sum_{i}a_i\otimes b_i\in \mathfrak{g}\hat{\otimes} \mathfrak{g}$.
 Assume that $\Delta_{\succ,\hat{r}},\Delta_{\prec,\hat{r}}$ are given by 
 the following equations:
\begin{align}&\label{CBB1}
\Delta_{\succ}(x)=\Delta_{\succ,\hat{r}}(x)=(L_{\odot}(x)\hat{\otimes} I-I\hat{\otimes} R_{\circ}(x))\hat{r},
\\&\label{CBB2}\Delta_{\prec}(x)=\Delta_{\prec,\hat{r}}(x)=(L_{\star}(x)\hat{\otimes }I-I\hat{\otimes} R_{\prec}(x))\hat{\tau}(\hat{r}),
\end{align}
 for all $x\in \mathfrak{g}$, where
$\circ=\succ+\prec,~
 L_{\star}=L_{\circ}+R_{\circ},~L_{\odot}=L_{\succ}+R_{\prec}$. 
If $\hat{r}$ is a completed solution of the
LD-YBE in $(\mathfrak{g},\succ,\prec)$ and $\hat{r}+\hat{\tau}(\hat{r})$ is invariant,
then $(\mathfrak{g},\succ,\prec,\Delta_{\succ,\hat{r}},\Delta_{\prec,\hat{r}})$ is a completed Leibniz-dendriform bialgebra.
\end{thm}

\begin{proof}
The proof follows by the same argument as Theorem 4.6 in \cite{SG}.
\end{proof}

\begin{defi} 
 Let $(\mathfrak{g}=\oplus_{i\in \mathbb{Z}}\mathfrak{g}_i,\succ,\prec)$ be a $\mathbb{Z}$-graded 
 Leibniz-dendriform algebra and $\hat{r}\in \mathfrak{g}\hat{\otimes} \mathfrak{g}$. If $\hat{r}$ is a completed solution of the
LD-YBE in $(\mathfrak{g},\succ,\prec)$ and $\hat{r}+\hat{\tau}(\hat{r})$ is invariant, then the completed Leibniz-dendriform
  bialgebra $(\mathfrak{g}, \succ,\prec,\Delta_{\succ,\hat{r}},\Delta_{\prec,\hat{r}})$ induced by $\hat{r}$ is called a
  {\bf completed quasi-triangular Leibniz-dendriform
 bialgebra}. In particular, $(\mathfrak{g}, \succ,\prec,\Delta_{\succ,\hat{r}},\Delta_{\prec,\hat{r}})$
is called a {\bf completed triangular Leibniz-dendriform bialgebra}
if $\hat{r}$ is skew-symmetric, where $\Delta_{\succ,\hat{r}}$ and $\Delta_{\prec,\hat{r}}$
are given by Eqs.~(\ref{CBB1})-(\ref{CBB2}).
\end{defi}

For further details on Leibniz-dendriform bialgebras, we refer the reader to \cite{SG}.

\begin{thm} \label{LDB4} Let $(A, \rhd,\lhd)$ be a pre-perm algebra and $(B=\oplus_{i\in\mathbb{Z}}B_{i}, [ \ , \ ],
\nu)$ be a quadratic $\mathbb{Z}$-graded Lie algebra. Assume that $(A\otimes B, \succ,\prec)$ is the
induced $\mathbb{Z}$-graded Leibniz-dendriform algebra from $(A, \rhd,\lhd)$ 
by $(B=\oplus_{i\in\mathbb{Z}}B_{i}, [ \ , \ ],\nu)$. Let $\{y_{j}\}_{j\in\Omega}$ be a homogeneous basis of $B=\oplus_{i\in\mathbb{Z}}B_{i}$
and $\{z_{j}\}_{j\in\Omega}$ be its homogeneous dual basis with respect to $\nu$. 
 Suppose that $r=\sum_i u_i\otimes v_i\in A\otimes A$ and put
 \begin{align}\label{LDr} 
\hat{r}=r\bullet(\sum_{j\in\Omega}y_{j}\otimes z_j)=\sum_{i}\sum_{j\in\Omega}(u_{i}\otimes y_{j})\otimes(v_{i}\otimes z_{j})
\in(A\otimes B)\,\hat{\otimes}\,(A\otimes B)  
\end{align}
If $r$ is a solution of the PP-YBE in $(A,\rhd,\lhd)$
and $r+\tau(r)$ is invariant in $A$, then $\hat r$
is a completed solution of the LD-YBE in
$(A\otimes B,\succ,\prec)$ and
$\hat r+\hat\tau(\hat r)$ is invariant in $A\otimes B$.
In particular, if $r$ is a skew-symmetric solution
of the PP-YBE, then $\hat r$ is a completed
skew-symmetric solution of the LD-YBE.
Moreover, if $(B=\oplus_{i\in\mathbb{Z}}B_{i},  [ \ , \ ],\nu)$ is the quadratic $\mathbb{Z}$-graded 
Lie algebra given in Example~\ref{Lq2}, then 
  \begin{align*}
       \hat{r} = \sum_{m\in \mathbb{Z}} \sum_{i}\Big[ (u_{i} \otimes e_{m}) \otimes (v_{i} \otimes f_{-m} )
       +(u_{i} \otimes f_{m}) \otimes (v_{i} \otimes e_{-m} )
       +\frac{1}{2}(u_{i} \otimes h_{m}) \otimes (v_{i} \otimes h_{-m} )\Big]
   \end{align*}
    is a completed solution of the LD-YBE in $(A\otimes B, \succ,\prec)$ with $\hat{r}+\hat{\tau} (\hat{r})$
 invariant in $A\otimes B$ if and only if $r+\tau(r)$ is invariant in $A$ and 
    $r=\sum_{i}u_{i}
\otimes v_{i}\in A\otimes A$ is
     a solution of the PP-YBE in $(A,\rhd,\lhd)$. In particular, $r$ is skew-symmetric if and only if $\hat r$ is skew-symmetric.
\end{thm}

\begin{proof}
Since $\nu$ is invariant, for given $y_{q},  y_{p},g\in B,~(q, p\in\Omega)$, we have 
\begin{small}
\begin{align}&\label{Bg6}
\sum_{p}[g, y_{p}]\otimes z_{p}=\sum_{p}y_{p}\otimes[z_{p}, g]=\sum_{p}
[g, z_{p}]\otimes y_{p}=\sum_{p}z_{p}\otimes[y_{p}, g]=-\sum_{p}z_{p}\otimes[ g,y_{p}],
\\ &\label{Bg7}
\sum_{p,q}[y_{q}, y_{p}]\otimes z_{q}
\otimes z_{p}=\sum_{p,q}y_{q}\otimes[y_{p}, z_{q}]\otimes z_{p}=-\sum_{p,q}y_{q}\otimes
[z_{q}, y_{p}]\otimes z_{p}=-\sum_{p,q}y_{q}\otimes y_{p}\otimes[z_{p}, z_{q}].
	\end{align}
\end{small}
The proof of the above equations can also be found in \cite{HLi}.
By Eqs.~\eqref{Af1}- ~\eqref{Af2} and ~\eqref{Bg6}-\eqref{Bg7}, we obtain
\begin{small} \begin{align*}
&(L_{\star}(a\otimes y_k)\hat{\otimes} I-I\hat{\otimes}R_{\prec}(a\otimes y_k) )(\hat{r}+\hat{\tau}\hat{r})
\\=&\sum_{i}\sum_{j} (a\otimes y_k)\star(u_i\otimes y_j)\otimes (v_i\otimes z_j)-(u_i\otimes y_j)\otimes (v_i\otimes z_j)\prec (a\otimes y_k)
\\&+(a\otimes y_k)\star(v_i\otimes z_j)\otimes (u_i\otimes y_j)
-(v_i\otimes z_j)\otimes (u_i\otimes y_j)\prec (a\otimes y_k)
\\=&\sum_{j}\Big((L_{\cdot}-R_{\cdot})(a)\otimes I\Big)r\bullet([y_k, y_j]\otimes z_j)-(I\otimes R_{\lhd}(a))r\bullet(y_j\otimes[ z_j,y_k ])
\\&+\Big((L_{\cdot}-R_{\cdot})(a)\otimes I\Big)\tau(r)\bullet([y_k, z_j]\otimes y_j)-(I\otimes R_{\lhd}(a))\tau(r)\bullet(z_j\otimes[ y_j,y_k ])
\\=&\sum_{j}(\mathrm{ad}(a)\otimes I)(r+\tau(r))\bullet([y_k, y_j]\otimes z_j)
-(I\otimes R_{\lhd}(a))(r+\tau(r))\bullet([y_k, y_j]\otimes z_j),
\\
&(L_{\odot}(a\otimes y_k)\hat{\otimes} I-I\hat{\otimes}R_{\circ}(a\otimes y_k) )(\hat{r}+\hat{\tau}\hat{r})
\\=&\sum_{i}\sum_{j} (a\otimes y_k)\odot(u_i\otimes y_j)\otimes (v_i\otimes z_j)-(u_i\otimes y_j)\otimes (v_i\otimes z_j)\circ (a\otimes y_k)
\\&+(a\otimes y_k)\odot(v_i\otimes z_j)\otimes (u_i\otimes y_j)
-(v_i\otimes z_j)\otimes (u_i\otimes y_j)\circ (a\otimes y_k)
\\=&\sum_{j}(L_{\circledast}(a)\otimes I)r\bullet([y_k, y_j]\otimes z_j)-(I\otimes R_{\cdot}(a))r\bullet(y_j\otimes[ z_j,y_k ])
\\&+(L_{\circledast}(a)\otimes I)\tau(r)\bullet([y_k, z_j]\otimes y_j)-(I\otimes R_{\cdot}(a))\tau(r)\bullet(z_j\otimes[ y_j,y_k ])
\\=&\sum_{j}(L_{\circledast}(a)\otimes I)(r+\tau(r))\bullet([y_k, y_j]\otimes z_j)
-(I\otimes R_{\cdot}(a))(r+\tau(r))\bullet([y_k, y_j]\otimes z_j).\end{align*}
Thus, if $r+\tau(r)$ is invariant in $A$, then $\hat{r}+\hat{\tau}(\hat{r})$
 is invariant in $A\otimes B$. Note that
\begin{align*}D(\hat{r})=&\hat{r}_{23}\circ \hat{r}_{13}-\hat{r}_{12}\odot\hat{r}_{23}-\hat{r}_{12}\succ\hat{r}_{13}
\\=&\sum_{i,j}\sum_{p,q}\big(u_{j}\otimes u_{i}\otimes v_{i}\cdot v_{j}\big)
\bullet \big(y_{q}\otimes y_{p}\otimes [z_{p}, z_{q}]\big)
-\big(u_{i}\otimes v_{i}\circledast u_{j}\otimes v_{j}\big)\bullet
\big(y_{p}\otimes [z_{p},y_{q}]\otimes z_{q}\big)
\\&-\big(u_{i}\rhd u_{j}\otimes v_{i}\otimes v_{j}\big)
\bullet \big([y_{p}, y_{q}]\otimes z_{p}\otimes z_{q}\big)
\\=&\sum_{i,j}\sum_{p,q}\Big(
u_j\otimes u_i\otimes(v_i\cdot v_j)-u_i\otimes(v_i\circledast u_j)\otimes v_j+(u_i\rhd u_j)\otimes v_i\otimes v_j
\Big)\bullet\big(y_q\otimes y_p\otimes[z_p,z_q]\big)
\\=&-\sum_{p,q}P_{2}(r)\bullet \big(y_{q}\otimes y_{p}\otimes [z_{p}, z_{q}]\big)
\end{align*}
\end{small}
Assume that $r$ is a solution of the PP-YBE $P(r)=0$ and $r+\tau(r)$ is invariant in $A$.
Then Theorem~\ref{YLD} yields that $P_{2}(r)=0$,
where $P_{2}(r)=r_{12}\circledast r_{23}-r_{23}\cdot r_{13}-r_{12}\rhd r_{13}.$
It follows that $D(\hat{r})=0.$ In all,
$\hat{r}$ is a completed solution of the LD-YBE with $\hat{r}+\hat{\tau} (\hat{r})$
 invariant in $A\otimes B$.

Note that for all $y_p, y_q \in B$ with $p, q \in \Omega$,
\begin{small}\begin{align*}
\hat{\nu}\big(\sum_{j\in\Omega}y_{j}\otimes z_{j},\; y_{p}\otimes y_{q}\big)
=\nu(y_{q}, y_{p})=\nu(y_{p}, y_{q})
=\hat{\nu}\big(\sum_{j\in\Omega}z_{j}\otimes y_{j},\; y_{p}\otimes y_{q}\big).
\end{align*}\end{small}
It follows that
$\sum_{j\in\Omega}y_{j}\otimes z_{j}
=\sum_{j\in\Omega}z_{j}\otimes y_{j}$. Thus, $\hat{r}$
is skew-symmetric if $r$ is skew-symmetric. 

Let $(B=\oplus_{i\in\mathbb{Z}}B_{i},[ \ , \ ],\nu)$ be the
quadratic $\mathbb{Z}$-graded Lie algebra given in Example ~\ref{Lq2}, then 
$\{e_{m},f_{m},h_{m}\mid m\in \mathbb{Z}\}$ 
 is the dual basis of $\{f_{-m},e_{-m},\frac{1}{2}h_{-m}\mid m\in \mathbb{Z}\}$ with respect to $\nu$.  
 Since
\begin{align*}
\hat r+\hat\tau(\hat r)=(r+\tau(r))\bullet\Big(\sum_{j\in\Omega}y_j\otimes z_j\Big),
\end{align*}
the coefficient of $e_0\otimes f_0$ in
$\hat r+\hat\tau(\hat r)$ is $r+\tau(r)$.
Hence, if $\hat r$ is skew-symmetric, then so is $r$.
 The "if" part is obvious. On the other hand,
assume that $\hat{r}+\hat{\tau}(\hat{r})$
 is invariant in $A\otimes B$ and $\hat{r}$ is a completed solution of the LD-YBE in $(A\otimes B, \succ,\prec)$.
Equating the coefficients of \(h_{n+m}\otimes e_{-m}\) in the following expansions respectively,
{\small
\begin{align*}&
\big(L_{\odot}(a\otimes e_{n})\hat{\otimes} I- I\hat{\otimes}R_{\circ}(a\otimes e_{n})\big)\big(\hat{r}+\hat{\tau}(\hat{r})\big)=0,\\&
\big(L_{\star}(a\otimes e_{n})\hat{\otimes} I - I\hat{\otimes}R_{\prec}(a\otimes e_{n})\big)\big(\hat{r}+\hat{\tau}(\hat{r})\big)=0,
\end{align*}}  
yields that
{\small\begin{align*}&
\big(L_{\circledast}(a)\otimes I- I\otimes R_{\cdot}(a)\big)\big(r+\tau(r)\big)=0,\\&
\big(\mathrm{ad}(a)\otimes I- I\otimes R_{\lhd}(a)\big)\big(r+\tau(r)\big)=0.
\end{align*}}
Thus, $r+\tau(r)$ is invariant in $A$.
Let $e_0^*,f_0^*,h_0^*$ be the coordinate functionals corresponding
to $e_0,f_0,h_0$ in the basis $\{e_m,f_m,h_m\mid m\in\mathbb Z\}$.
In the expansion
\begin{align*}
 D(\hat r) =-\sum_{p,q}P_2(r)\bullet \bigl(y_q\otimes y_p\otimes[z_p,z_q]\bigr),
\end{align*}
the first two coordinate functionals select the unique pair with
$y_q=e_0$ and $y_p=f_0$. For this pair, $z_q=f_0$ and $z_p=e_0$,
so $[z_p,z_q]=h_0$. Hence
\begin{align*}
 \bigl((I_A\otimes e_0^*)\hat\otimes
       (I_A\otimes f_0^*)\hat\otimes
       (I_A\otimes h_0^*)\bigr)D(\hat r) =-P_2(r).\end{align*}
Since $D(\hat r)=0$, we obtain $P_2(r)=0$. By Theorem~\ref{YLD}, we know that
 $P(r)=0$.
\end{proof}

\begin{ex} 
Let $(A,\rhd,\lhd)$ be the $3$-dimensional pre-perm algebra with a basis $\{\varepsilon_1,\varepsilon_2,\varepsilon_3\}$ as
 given in Example~\ref{Ep1}, and let $(B,[ \ , \ ])$ be the quadratic $\mathbb Z$-graded Lie algebra given in Example~\ref{Lq2}. 
Then by Theorem~\ref{LDB4}, $\hat r=r\bullet C_B$ is a completed skew-symmetric solution of the LD-YBE in $(A\otimes B, \succ,\prec)$,
 where $C_B=\sum_{m\in\mathbb Z}\bigl(e_m\otimes f_{-m}+f_m\otimes e_{-m}
              +\tfrac12 h_m\otimes h_{-m}\bigr)$ and $r=\varepsilon_3\otimes\varepsilon_2-\varepsilon_2\otimes\varepsilon_3$. 
\end{ex}

\begin{thm}
Let $(A, \rhd,\lhd)$ be a pre-perm algebra and $(B=\oplus_{i\in\mathbb{Z}}B_{i}, [ \ , \ ],
\nu)$ be a quadratic $\mathbb{Z}$-graded Lie algebra. Assume that $(A\otimes B, \succ,\prec)$ is the
induced $\mathbb{Z}$-graded Leibniz-dendriform algebra from $(A, \rhd,\lhd)$ 
by $(B=\oplus_{i\in\mathbb{Z}}B_{i}, [ \ , \ ],\nu)$.
If $(A, \rhd,\lhd,\delta_{\rhd,r},\delta_{\lhd,r})$ is quasi-triangular,
 then $(A\otimes B, \succ,\prec,\Delta_{\succ,\hat{r}},\Delta_{\prec,\hat{r}})$ is also quasi-triangular.
 In particular, $(A\otimes B, \succ,\prec,\Delta_{\succ,\hat{r}},\Delta_{\prec,\hat{r}})$ is also triangular if 
 $(A, \rhd,\lhd,\delta_{\rhd,r},\delta_{\lhd,r})$ is triangular, where $r$ and $\hat{r}$ as given in Theorem~\ref{LDB4}.
\end{thm}

\begin{proof} Let $(A, \rhd,\lhd,\delta_{\rhd,r},\delta_{\lhd,r})$ be a
quasi-triangular pre-perm bialgebra. Assume that
 $r=\sum_{i}u_{i}\otimes v_{i}$ is a solution of the PP-YBE $P(r)=0$ in $(A, \rhd,\lhd)$ 
and $r+\tau(r)$ is invariant in $A$.
By Theorem~\ref{LDB4}, we know that $\hat{r}$ is a completed solution
 of the LD-YBE $D(\hat{r})=0$ in $(A\otimes B, \succ,\prec)$ and $\hat{r}+\hat{\tau}(\hat{r})$
 is invariant in $A\otimes B$.
It follows that $(A\otimes B, \succ,\prec,\Delta_{\succ,\hat{r}},\Delta_{\prec,\hat{r}})$ is a completed quasi-triangular
Leibniz-dendriform bialgebra, where
$\Delta_{\succ,\hat{r}},\Delta_{\prec,\hat{r}}$ are given by Eqs.~\eqref{CBB1}-\eqref{CBB2}. The proof is finished.
\end{proof}
 
In view of Theorems~\ref{LDB3} and ~\ref{LDB4}, from a solution of the PP-YBE with invariant symmetric part, 
 we can obtain two completed Leibniz-dendriform bialgebras via two methods. 
 It is natural to consider whether these two completed Leibniz-dendriform bialgebras coincide.

 \begin{thm} \label{Fy} With the notation of Theorem~\ref{LDB4}, assume that
$r$ is a solution of the PP-YBE and that $r+\tau(r)$ is invariant. Define the linear maps
 $\delta_{\rhd,r},\delta_{\lhd,r}:A\rightarrow A\otimes A$ by Eqs.~\eqref{CB1}-\eqref{CB2}, and
$\Delta_{\succ},\Delta_{\prec}: A\otimes B \rightarrow (A\otimes B ) \hat{\otimes} (A\otimes B )$ 
 by Eqs.~\eqref{PL1} and~\eqref{PL2} with $\eta=\eta_\nu$. Then, by Theorem~\ref{LDB3},
  the quintuple $(A\otimes B, \succ,\prec, \Delta_{\succ},\Delta_{\prec})$
 is a Leibniz-dendriform bialgebra. Moreover,
  this bialgebra coincides with the quasi-triangular Leibniz-dendriform bialgebra 
 $(A\otimes B, \succ,\prec, \Delta_{\succ,\hat{r}},\Delta_{\prec,\hat{r}})$, whose comultiplications are 
 given by Eqs.~\eqref{CBB1}-\eqref{CBB2}, where $\hat{r}$ is defined by Eq.~\eqref{LDr}.
 In other words, we have the following commutative diagram:
 \begin{equation*}
        \xymatrix@C=3cm{
            \txt{ solutions of the PP-YBE \\ with invariant symmetric parts} \ar[r]^-{Theorem~\ref{PPB} ~and~ Proposition~\ref{Qt2}}
             \ar[d]^-{Theorem ~\ref{LDB4}} & \txt{pre-perm bialgebras} \ar[d]^-{Theorem~\ref{LDB3}}\\
            \txt{solutions of the LD-YBE \\ with invariant symmetric parts} 
            \ar[r]^-{Theorem~\ref{QLD}} & \txt{Leibniz-dendriform bialgebras}}
    \end{equation*}
\end{thm}

\begin{proof} Put $C_B=\sum_j y_j\otimes z_j$, so that $\hat r=r\bullet C_B$.
By the definition of $\eta_\nu$ and the invariance of $\nu$,
	\begin{align*}\eta_\nu(x)=\sum_j[y_j,x]\otimes z_j=\sum_j y_j\otimes[x,z_j].
\end{align*}
Assume that $r$ is a solution of the PP-YBE with invariant symmetric parts. By Theorem~\ref{PPB} and~ Proposition~\ref{Qt2}, both
$(A,\rhd,\lhd,\delta_{\rhd,r},\delta_{\lhd,r})$ and $(A,\rhd,\lhd,\delta_{\rhd,\tau(r)},\delta_{\lhd,\tau(r)})$ are 
quasi-triangular pre-perm bialgebras. By the invariance of $r+\tau(r)$ and Eqs.~\eqref{CB1}-~\eqref{CB2}, we have
\begin{align*}
 \delta_{\rhd,r}+\delta_{\rhd,\tau(r)}=0,\qquad \delta_{\lhd,r}+\delta_{\lhd,\tau(r)}=0.
\end{align*}
Using Theorem~\ref{LDB3},
$(A\otimes B, \succ,\prec, \Delta_{\succ},\Delta_{\prec})$ is a Leibniz-dendriform bialgebra with 
$\Delta_{\succ},\Delta_{\prec}$ defined by Eqs.~\eqref{PL1} and ~\eqref{PL2}. Explicitly,
\begin{align*}
\Delta_{\succ}(a \otimes x)=&\delta_{\rhd,r}(a)\bullet \eta_{\nu}(x)=-\delta_{\rhd,\tau(r)}(a)\bullet \eta_{\nu}(x)
\\=&-\big(L_{\circledast}(a)\otimes I-I\otimes R_{\cdot}(a)\big)r\bullet \eta_{\nu}(x)
\\=&\sum_{i,j}\Big(\big((a\circledast u_i)\otimes v_i\big)\bullet \big([x,y_j]\otimes z_j\big)
-\big(u_i\otimes (v_i\cdot a)\big)\bullet \big(y_j\otimes [z_j,x]\big)\Big)
\\=&\sum_{i,j}\Big(\big((a\otimes x)\odot( u_i\otimes y_j)\big)\otimes v_i\otimes z_j
-u_i\otimes y_j\otimes \big( ( v_i\otimes z_j)\circ (a\otimes x)\big)\Big)
\\=&\big(L_{\odot}(a\otimes x)\hat{\otimes }I-I\hat{\otimes} R_{\circ}(a\otimes x)\big)\hat{r}
\\=&\Delta_{\succ,\hat{r}}(a \otimes x)
\end{align*}
Similarly, $\Delta_{\prec}(a \otimes x)=\Delta_{\prec,\hat{r}}(a \otimes x).$
By Theorems~\ref{LDB4} and~\ref{QLD}, $\hat r$ induces a completed
quasi-triangular Leibniz-dendriform bialgebra $(A\otimes B, \succ,\prec, \Delta_{\succ,\hat{r}},\Delta_{\prec,\hat{r}})$
with $\Delta_{\succ,\hat{r}},\Delta_{\prec,\hat{r}}$ given by Eqs.~\eqref{CBB1}-~\eqref{CBB2}. 
  Thus, the above diagram is commutative.
\end{proof}

\begin{center}{\textbf{Acknowledgments}}
\end{center}
Q. Sun is supported by the Natural Science
Foundation of Zhejiang Province of China (No. LY19A010001) and the Science
and Technology Planning Project of Zhejiang Province
(No. 2023C01130).

\begin{center} {\textbf{Statements and Declarations}}
\end{center}
 All datasets underlying the conclusions of the paper are available
to readers. No conflict of interest exists in the submission of this
manuscript.


\end {document}